%% file: main.tex
\documentclass[12pt]{amsart}
\usepackage{graphicx} 
\usepackage[utf8]{inputenc}
\usepackage[T1]{fontenc}
\usepackage{relsize}
\usepackage{graphicx}

\input{commands}

\title{Platform algebras for $\mathsf{SL}(3)$ foams}

\date{December 30, 2026}

\begin{document}
\begin{abstract} We introduce $\SL(3)$ platform web algebras, and show that, in the non-equivariant case, they are Morita equivalent to level three cyclotomic KLR algebras for the $A_n$ root system. The construction of the algebras uses two-dimensional defects in 3-space suitably interacting with $\SL(3)$ foams. These defects are the main novelty in the paper. They are two-dimensional half-planes and their singular counterparts, with strong regularity and additional Tait coloring conditions on their intersections with the foams. 
\end{abstract}

\author[R. Akhmechet]{Rostislav Akhmechet}
\address{Department of Mathematics, University of Southern California, Los Angeles CA 90089}
\email{\href{mailto:akhmeche@usc.edu}{akhmeche@usc.edu}}
\author[M. Khovanov]{Mikhail Khovanov}
\address{Department of Mathematics, Johns Hopkins University, Baltimore MD 21218}
\email{\href{mailto:khovanov@jhu.edu}{khovanov@jhu.edu}}

\maketitle

\tableofcontents

\section{Introduction}

In this paper we generalize $\SL(3)$ web 
algebras developed by Robert~\cite{Robert-thesis}  and Mackaay-Pan-Tubbenhauer~\cite{MPT} and introduce equivariant $\SL(3)$ platform web algebras and bimodules. They are defined via a subtle modification and extension of foam evaluation underlying the familiar $\SL(3)$ web algebras.
 We also consider an equivariant version of $\SL(2)$ web algebras for one platform. The non-equivariant version of $\SL(2)$ platform algebras was introduced in~\cite{Stroppel_algebras} and ~\cite{CK_platform} and studied extensively in a series of papers by Brundan and Stroppel beginning with  \cite{Brundan_Stroppel1}.

The theory of oriented $\SL(3)$ webs, introduced and developed by Kuperberg~\cite{Kup-spiders}, gives integral positive bases for intertwiners between tensor products of fundamental representations $V$ and $V^{\ast}$ of quantum $SL(3)$ and, more generally, bases with good properties for intertwiners between arbitrary tensor products of $U_q(\sl_3)$ representations. On the level of webs, a platform (or clasp) is used to describe
an irreducible quantum $\SL(3)$ representation, see~\cite{Kup-spiders}.  
$\SL(3)$ foams~\cite{Khsl3} and $\SL(3)$ web algebras~\cite{Robert-thesis,MPT} are one dimension up structurally versus $\SL(3)$ webs. 

Elements of $\SL(3)$ web algebras are represented by 
$\SL(3)$ foams bounding $\SL(3)$ webs. 
$\SL(3)$ web algebras are Morita equivalent to blocks of cyclotomic KLR algebras \cite{KL1, Rouquier} for $A_n$ root system for weights $3\omega_k$, see~\cite{MPT}. We  generalize this result and show that non-equivariant specializations of our $\SL(3)$  platform web algebras are Morita equivalent to blocks of cyclotomic $A_n$ KLR algebras for arbitrary level 3 weights $\omega_i+\omega_j+\omega_k$.

To construct  $\SL(3)$ platform  algebras, which sit one level higher above web spaces, we  introduce two-dimensional ``defects'', subspaces of $\R^3$ homeomorphic to a half-plane $\R_{\geq 0} \times \R$, which foams intersect in a very restrictive way (see an example in Figure~\ref{fig:ladder web ex}). 
To define multiplication in our $\SL(2)$ and $\SL(3)$ platform algebras, we need to generalize the half-plane defect to more general defects given by merging half-planes together, which are defects of the local form  $[0,\infty)\times$ \scalebox{1.7}{${\color{red}\Yup}$}. Furthermore,  to show associativity of multiplication we need defects 
\[
[0,\infty) \times 
\begin{tikzpicture}[thick,red,scale=.5, baseline={([yshift=-.5ex]current bounding box.center)}]
    \draw (0,.5) -- (0,0);
    \draw (0,0) -- (-.5,-.5);
    \draw (0,0) -- (1,-1);
    \draw (-.5,-.5) -- (-1,-1);
    \draw (-.5,-.5) -- (0,-1);
\end{tikzpicture}
\ \text{ and } \ 
[0,\infty) \times 
\begin{tikzpicture}[thick,red,scale=.5, baseline={([yshift=-.5ex]current bounding box.center)}]
    \draw (0,.5) -- (0,0);
    \draw (0,0) -- (-1,-1);
    \draw (0,0) -- (.5,-.5);
    \draw (.5,-.5) -- (1,-1);
    \draw (.5,-.5) -- (0,-1);
\end{tikzpicture},
\]
leading us to consider general defects given by products of $[0,\infty)$ with embedded binary trees. See \eqref{eq:trivalent intersection labels ex} for an example of how a foam may intersect these more general defects. To construct these algebras (in both the equivariant and the non-equivariant cases) and bimodules over them, we  extend equivariant $\SL(3)$ foam evaluation \cite{MV, AK} to foams intersecting these defects. 

In Section~\ref{sec:sl2 algebras}  we work out a warm-up case of (equivariant) $\SL(2)$ platform algebras using $\SL(2)$ foams with defects.  In Section \ref{sec:sl3 algebras} we define $\SL(3)$ platform algebras and bimodules and develop their basic properties. 
In both $\SL(2)$ and $\SL(3)$ cases, we work with one platform and one connected component of defects.

In Section~\ref{sec:Morita equivalence} we generalize a main result of Mackaay-Pan-Tubbenhauer~\cite{MPT} and show  Morita equivalence between $\SL(3)$ platform algebras and level 3 cyclotomic KLR algebras of type $A_n$ with arbitrary weights $\omega_i+\omega_j+\omega_k$.

\vspace{0.07in} 

\noindent
{\bf Acknowledgments:} The authors were supported in part by Simons Foundation Collaboration Grant ``New Structures in Low-Dimensional Topology'' MPS-LDT-00920756 and
SFI-MPS-LDT-00014760-01.

\vspace{0.07in}

\noindent
{\bf AI Disclosure:}  ChatGPT was used for edits, checks, and helping to create some of the figures, towards the end of the completion of this project.

\section{\texorpdfstring{$\SL(2)$}{SL(2)} platform algebras} 
\label{sec:sl2 algebras}

We begin by defining equivariant $\SL(2)$ algebras with one platform. This is largely a warm-up to the $\SL(3)$ setting. Several key notions, including the defect half-plane as well as generalized defects introduced in Section \ref{sec:generalized intersections}, will be crucial later.

\subsection{\texorpdfstring{$\SL(2)$}{SL(2)} \texorpdfstring{$H$}{H}-foams}
\label{sec:sl2 H foams}
Fix the half-plane $\plane := [0,\infty) \times \{0\} \times \R \subset \R^3$ positioned along the $x$ and $z$ axes. The intersection of $H$ with the $xy$-plane is the positive $x$-axis. We view $H$ as a defect surface in $\R^3$ which our surfaces (or, more generally, foams) will intersect in a prescribed way. We depict $H$ as a light red half-plane and the vertical boundary of $H$ (the $z$-axis) as a dark red line.

A \emph{closed $H$-surface} (or a closed $\SL(2)$ $H$-foam, to agree with later terminology) is a compact surface $F\subset \R^3$ with $\partial F=\varnothing$ which intersects $H$ transversely. The intersection $F\cap H$ is a disjoint union of (unoriented) arcs, and we require that each arc has no local maxima or minima with respect to the height function (projection to the $z$-axis). An arc in $F\cap H$ is \emph{outermost} if it touches the unbounded region of $H\setminus (F\cap H)$. An arc in $F\cap H$ is \emph{innermost} if the region between it and the vertical boundary of $H$ contains no other components of $F\cap H$. Components of $F$ may carry dots which float freely along the component.

\begin{definition}
    \label{def:canonical coloring sl2}
For an arc $z\in F\cap H$, define its \emph{canonical coloring} $\ell(z) \in \{0,1\}$ by declaring that every outermost arc has color $0$, and that colors alternate as we move from right to left, in the sense that if an arc $z_1$ is immediately to the left of an arc $z_2$ then $\ell(z_1) \neq \ell(z_2)$. See Figure \ref{fig:sl2 arc label ex} for an example.
\end{definition}

\begin{figure}
\centering
\subcaptionbox{An example of the canonical coloring of $F\cap H$. \label{fig:sl2 arc label ex}}[.3\linewidth]{\includestandalone{sl2_arc_label_ex}}
\subcaptionbox{The relation in Lemma \ref{lem:neck cutting sl2}. \label{fig:neck cutting sl2}}[.6\linewidth]{\includestandalone{neck_cutting_sl2}}
\vskip1em
\subcaptionbox{The $H$-surface in Lemma \ref{lem:sphere plane sl2}.
\label{fig:sphere sl2}}[.3\linewidth]
{\includestandalone{sphere_ex_sl2}
}
\subcaptionbox{The relation in Lemma \ref{lem:neck cutting plane sl2}.
\label{fig:sl2 neck cutting plane}}[.6\linewidth]
{ \includestandalone{neck_cutting_plane_sl2}
}
\caption{}\label{fig:sl2 foams}
\end{figure}

Denote the set of components of $F$ by $\comp(F)$. An \emph{admissible coloring} of $F$ is a function $c:\comp(F)\to \{0,1\}$ such that for every arc $z\subset F\cap H$, the color $c(F')$ of the component $F'\subset F$ containing $z$ equals $\ell(z)$, the color of $z$. The set of admissible colorings is denoted $\adm(F)$. Let $n(F)$ be the number of components of $F\cap H$, and let $F_i(c)$ be the union of components of $F$ which are colored $i$, for $i\in \{0,1\}$.

Define the graded rings 
\[
R_\alpha = \Z[\alpha_0, \alpha_1], \hskip2em \til{R}_\alpha = R_\alpha[(\alpha_0-\alpha_1)^{-1}]
\]
with each $\alpha_i$ in degree $2$. For $c\in \adm(F)$, define 
\begin{equation}
\label{eq:sl2 evaluation}
    \begin{aligned}
        \brak{F,c} &= (-1)^{\chi(F_1(c))/2} \dfrac{\alpha_0^{d_0(c)} \alpha_1^{d_1(c)} (\alpha_0-\alpha_1)^{n(F)}}{(\alpha_0-\alpha_1)^{\chi(F)/2}} \in \til{R}_\alpha \\
        \brak{F} &= \sum_{c\in \adm(F)} \brak{F,c},
    \end{aligned}
\end{equation}
where $d_i(c)$ is the number of dots on $F_i$.

\begin{proposition}
\label{prop:sl2 evaluation is polynomial}
    For an $H$-surface $F$, the evaluation $\brak{F}\in R_\alpha$.
\end{proposition}

\begin{proof}
Only $2$-sphere connected components of $F$ contribute to the denominator. For such a component $F'\subset F$, if $F'\cap H = \varnothing$ then its two admissible colorings contribute $\frac{\alpha_0^d - \alpha_1^d}{\alpha_0 - \alpha_1} \in R_\alpha$, where $d$ is the number of dots on $F'$. If $F'\cap H \neq \varnothing$ then $n(F') >0$, allowing us to cancel the term $\alpha_0 - \alpha_1$ in the denominator. 

\end{proof}

We record several results that will allow us to identify state spaces.
\begin{lemma}
    \label{lem:neck cutting sl2}
    The neck-cutting relation in Figure \ref{fig:neck cutting sl2} holds, where the depicted region is disjoint from $H$.
\end{lemma}
\begin{proof}
    The argument is the same as that of \cite[Lemma 2.6]{AK}. 
\end{proof}

\begin{lemma}
\label{lem:sphere plane sl2}
    Suppose that an $H$-surface $F$ contains a sphere component $\Sigma$ with $d$ dots which intersects $\plane$ in a single innermost arc colored $i$, as shown in Figure \ref{fig:sphere sl2}.
   Let $F'= F\setminus \Sigma$ be the $H$-surface obtained by deleting $\Sigma$. Then 
\[
\brak{F} = (-1)^{i} \alpha_i^d \brak{F'}.
\]
In particular, if $F= \Sigma$ and $d=0$, then $\brak{F} = (-1)^{i}$. 

\end{lemma}

\begin{lemma} 
\label{lem:neck cutting plane sl2}
The neck-cutting relation in Figure \ref{fig:sl2 neck cutting plane} holds, where on the left-hand side the blue interval is part of an innermost arc. 
\end{lemma}
\begin{proof}
    Denote by $F$ and $F'$ the left-hand and right-hand side $H$-surfaces, respectively, so that the desired equation reads $\brak{F} = (-1)^{i}\brak{F'}$. Let $z\subset F\cap H$ be the component containing the depicted blue interval, and let $z_1, z_2 \subset F'\cap H$ be the two components resulting from surgery. We have that $\ell(z) = \ell(z_1) = \ell(z_2)$, and we set $i= \ell(z)$.   There is an evident bijection $\adm(F) \xrightarrow{\sim} \adm(F')$ which we denote $c\mapsto c'$. We will show that $\brak{F,c} = (-1)^{i}\brak{F',c'}$ for each $c\in \adm(F)$. 

    We have $d_j(c) = d_j(c')$ for $j\in \{0,1\}$ and
   \[
\chi(F_1(c)) = 
\begin{cases}
    \chi(F'_1(c')) & \text{ if } i=0,\\
    \chi(F'_1(c')) -2 & \text{ if } i=1, 
\end{cases}
   \]
   so the signs differ by $(-1)^i$. Moreover, $n(F) = n(F')-1$ and $\chi(F) = \chi(F')-2$, showing that $\brak{F,c} = (-1)^i\brak{F', c'}$. 
\end{proof}

\subsection{State spaces}
\label{sec:sl2 state spaces}

Let $H_0 = [0,\infty) \times \{0\}$ denote the positive $x$-axis. A \emph{platform diagram} $C$ is a collection of disjoint simple closed curves in $\R^2$ which intersect $H_0$ transversely in its interior $(0,\infty) \times \{0\}$. An \emph{$H$-surface with boundary} is a smoothly and properly embedded compact surface $F\subset \R^2\times [0,1]$ which intersects 
\[
H_{[0,1]} := H_0 \times [0,1]
\]
transversely and such that each component of $F\cap H_{[0,1]}$ is an arc with no local maxima or minima relative to the height function. Each such arc is one of the types shown in \eqref{eq:three types of arcs}.
\begin{equation}
\label{eq:three types of arcs}
\begin{aligned}
\includestandalone{three_types_of_arcs_with_boundary}
\end{aligned}
\end{equation}
The rules in Definition \ref{def:canonical coloring sl2} extend to give a color in $\{0,1\}$ to each arc in $F\cap H_{[0,1]}$.  
Components of $F$ may carry dots. We view $F$ as a cobordism from the platform diagram $C_0 = F\cap (\R^2\times \{0\})$ to the platform diagram $C_1 = F\cap (\R^2\times \{1\})$ and write $F:C_0\to C_1$. We often refer to $F$ as simply a \emph{cobordism}. Given another cobordism $G:C_1\to C_2$, let $GF:C_0\to C_2$ be obtained by stacking $G$ on top of $F$ and rescaling the height. Let $\Hcob$ be the category whose objects are platform diagrams and whose morphisms are $R_\alpha$-linear combinations of cobordisms considered up to ambient isotopy which preserves $H$.

A closed cobordism $F:\varnothing \to \varnothing$ is equivalent to a closed $H$-surface by extending the top and bottom boundary rays of $H_{[0,1]}$. We will not distinguish between closed cobordisms and closed $H$-surfaces. 

Let $\Fr(C)$ be the free $R_\alpha$-module generated by all cobordisms $\varnothing \to C$. Define the bilinear pairing 
\[
\brak{-,-} : \Fr(C)\times \Fr(C) \to R_\alpha
\]
by $\brak{F,G} = \brak{\b{F}G}$, where $\b{F}$ is obtained by reflecting $F$ through a horizontal plane. Note that this pairing is symmetric. The \emph{state space}
\[
\brak{C}  := \Fr(C)/\ker(\brak{-,-})
\]
is defined to be the quotient of $\Fr(C)$ by the kernel
\[
\ker(\brak{-,-}) = \{ x\in \Fr(C) \mid \brak{x,y} =0 \text{ for all } y\in \Fr(C)\}
\]
of the pairing. For a basis element $F:\varnothing \to C$, let $[F]$ be its image in state space. Given a cobordism $G:C_0\to C_1$, there is an induced map $\brak{G}: \brak{C_0}\to \brak{C_1}$ given by $\brak{G}([F]) = [GF]$.

The degree of a cobordism $F:C_0\to C_1$ is
\begin{equation}
    \label{eq:degree sl2}
    \deg(F) = -\chi(F) + 2d(F) + p(F)
\end{equation}
where $d(F)$ is the number of dots on $F$ and $p(F) = \vert F \cap ( \{0\}\times \{0\} \times [0,1] )\vert$ is the number of intersection points of $F$ with the vertical boundary component of $H_{[0,1]}$. It is straightforward to verify that $\deg$ is additive and compatible with the evaluation $\brak{-}$, in the sense that 
\[
\deg(GF) = \deg(G) + \deg(F)\  \text{ and } \ \deg(F) = \deg(\brak{F}),
\]
where $G:C_1\to C_2$ is another cobordism, and the second equation applies if $F:\varnothing \to \varnothing$ is closed.

The state space construction assembles into a functor
\begin{equation}
\label{eq:sl2 functor} 
\brak{-} : \Hcob \to R_\alpha \gmod
\end{equation}
where $R_\alpha \gmod$ is the category of graded $R_\alpha$-modules and homogeneous homomorphisms between them. Let $\{k\}$ denote an upwards grading shift by $k$.

There are three types of circles in a platform diagram $C$:
\begin{itemize}
    \item Type I: circles which are disjoint from $H_0$,
    \item Type II: circles which intersect $H_0$ exactly once,
    \item Type III: circles which intersect $H_0$ at least twice.
\end{itemize}

\begin{lemma}
\label{lem:sl2 platform relations}
\begin{enumerate}
    \item  Let $C$ contain an innermost Type I circle $z$ and let $C'=C\setminus z$ be obtained by deleting $z$. Then there is a canonical isomorphism of state spaces $\brak{C} \cong \brak{C'}\{1\} \oplus \brak{C'}\{-1\}$ given by natural cobordisms between them.
    \item   Let $C$ contain an innermost Type II circle $z$ and let $C'=C\setminus z$ be obtained by deleting $z$. Then there is a canonical isomorphism of state spaces $\brak{C} \cong \brak{C'}$ given by natural cobordisms between them.
    \item  If $C$ contains a Type III circle then $\brak{C}=0$. 
\end{enumerate}
   These are illustrated below. 
        \[
\brak{
\begin{tikzpicture}
[scale=.8,x=8mm,y=8mm,baseline={([yshift=-.5ex]current bounding box.center)}]
\draw[very thick, red]  (0,0) -- (1,0);
\draw (-1,0) circle [radius=.5];
\end{tikzpicture}
}
\cong 
\brak{
\begin{tikzpicture}
[scale=.8,x=8mm,y=8mm,baseline={([yshift=-.5ex]current bounding box.center)}]
\draw[white] (-1,0) circle [radius=.5];
\draw[very thick, red]  (0,0) -- (1,0);
\end{tikzpicture}
}\{1\}
\oplus\brak{
\begin{tikzpicture}
[scale=.8,x=8mm,y=8mm,baseline={([yshift=-.5ex]current bounding box.center)}]
\draw[white] (-1,0) circle [radius=.5];
\draw[very thick, red]  (0,0) -- (1,0);
\end{tikzpicture}
}\{-1\}
    \]
       \[
\brak{
\begin{tikzpicture}
[scale=.8,x=8mm,y=8mm,baseline={([yshift=-.5ex]current bounding box.center)}]
\draw[very thick, red]  (0,0) -- (1,0);
\draw (0,0) circle [radius=.5];
\end{tikzpicture}
}
\cong 
\brak{
\begin{tikzpicture}
[scale=.8,x=8mm,y=8mm,baseline={([yshift=-.5ex]current bounding box.center)}]
\draw[white] (0,0) circle [radius=.5];
\draw[very thick, red]  (0,0) -- (1,0);
\end{tikzpicture}
}
    \]

        \[
\brak{
\begin{tikzpicture}
[scale=.8,x=8mm,y=8mm,baseline={([yshift=-.5ex]current bounding box.center)}]
\draw[very thick, red]  (0,0) -- (1,0);
\draw (.75,0) arc (0:-180:.25 and .5);
\draw (.75,0) --++ (0,.25);
\draw (.25,0) --++ (0,.25);
\end{tikzpicture}
}
\cong 
0
    \]
\end{lemma}

\begin{proof}
Item (1) is standard delooping; see for instance the proof of \cite[Lemma 2.6]{AK}.
For item (2), let $F: C' \to C$ and $G: C\to C'$ denote the cobordisms that are a cup and cap, respectively, on $z$ intersecting $H$ in one arc and the identity cobordism elsewhere. Let $i\in \{0,1\}$ be the color of the arc that is the intersection of the cap or cup with $H$, shown below.
    \begin{center}
        \includestandalone{cup_and_cap_plane}
    \end{center}
    It follows from Lemmas \ref{lem:sphere plane sl2} and \ref{lem:neck cutting plane sl2} that $\brak{F} : \brak{C'} \to \brak{C}$ and $(-1)^{i} \brak{G}: \brak{C} \to \brak{C'}$ are mutually inverse isomorphisms. 

For item (3), we may find an innermost bigon $B\subset \R^2$ with one side on $H_0$ and the other on $C$. We may assume this bigon is otherwise disjoint from $C$ by applying item (1) to remove any Type I circles contained in it. Let $\gamma\subset C$ be this second side. If $F, G:\varnothing \to C$ are cobordisms then we see that $\b{G}F$ has no admissible colorings  by examining the component of $\b{G}F$ which contains $\gamma$. See \eqref{eq:U face foam sl2} for an illustration, where the top straight line segment in bold red is part of $H_0$; the top curved part in bold green is $\gamma$; the vertical bold blue intervals are part of $F\cap H_{[0,1]}$; and the colors $i,j$  are distinct by definition.
    \begin{equation}
        \begin{aligned}
        \label{eq:U face foam sl2}
            \includestandalone{Uface_foam_sl2}
        \end{aligned}
    \end{equation}
\end{proof}

A \emph{standard basis foam} $F:\varnothing \to C$ is a disjoint union of cups. Each cup bounding a circle of $C$ disjoint from $H_0$ may carry up to one dot and does not intersect $H$. Each cup bounding a circle of $C$ which meets $H_0$ intersects $H$ in a single arc and carries no dots; this arc carries a canonical coloring as described above. The following is a straightforward consequence of Lemma \ref{lem:sl2 platform relations}. 

\begin{theorem}
    For a platform diagram $C$ with no Type III circles, standard basis foams form a homogeneous basis for $\brak{C}$, and $\brak{C}$ is a free graded $R_\alpha$-module of graded rank $(q+q^{-1})^k$ where $k$ is the number of Type $I$ circles. 
\end{theorem}

\subsection{Extending to more general defects}
\label{sec:generalized intersections}

We will need to generalize the class of surfaces (and later, foams) with defects in order to define multiplication for our algebras. In the multiplication, two platforms will merge into one, which will trace out a defect of the form  $[0,\infty)\times$ \scalebox{1.7}{${\color{red}\Yup}$}. To verify associativity, we will need three platforms merging in pairs giving defects 
\[
[0,\infty) \times 
\begin{tikzpicture}[thick,red,scale=.5, baseline={([yshift=-.5ex]current bounding box.center)}]
    \draw (0,.5) -- (0,0);
    \draw (0,0) -- (-.5,-.5);
    \draw (0,0) -- (1,-1);
    \draw (-.5,-.5) -- (-1,-1);
    \draw (-.5,-.5) -- (0,-1);
\end{tikzpicture}
\ \text{ and } \ 
[0,\infty) \times 
\begin{tikzpicture}[thick,red,scale=.5, baseline={([yshift=-.5ex]current bounding box.center)}]
    \draw (0,.5) -- (0,0);
    \draw (0,0) -- (-1,-1);
    \draw (0,0) -- (.5,-.5);
    \draw (.5,-.5) -- (1,-1);
    \draw (.5,-.5) -- (0,-1);
\end{tikzpicture}
\]
This need to extend from $H$ to more general defects motivates the following definitions.

\begin{figure}
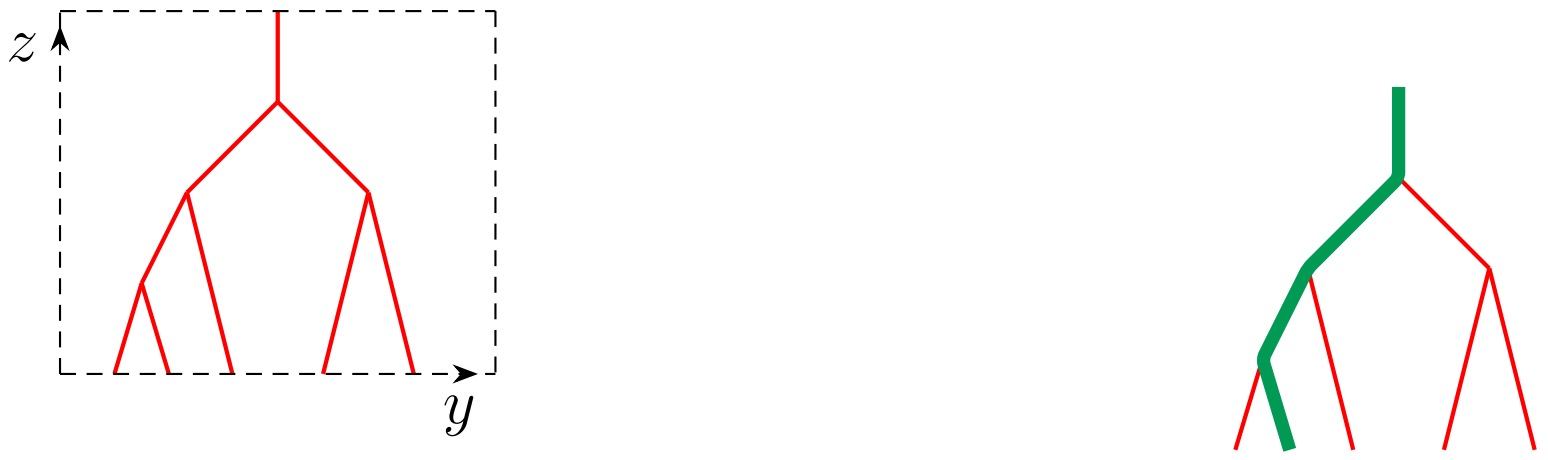

\centering 
\subcaptionbox{A downward binary shape $T$. \label{fig:binary shape ex}} [.45 \linewidth]
{\includestandalone{binary_shape_ex}}
\subcaptionbox{A flow on $T$, highlighted in bold green.\label{fig:flow ex}}[.45\linewidth]
{\includestandalone{flow_ex}
}
\caption{In (a), the boundary of $[-1,1]\times [-1,0]$ is drawn dashed and arrows labeled $y,z$ indicate how $[-1,1]\times [-1,0]$ lies in the $yz$-plane.}
\label{fig:binary shape examples}
\end{figure}

\begin{definition}
\label{def:downward binary shape}
    A \emph{downward binary shape} is a finite tree $T \subset [-1,1]\times [-1,0]$ embedded in a rectangle such that the following hold.

    \begin{itemize}
    \item Each vertex of $T$ has degree 3 or 1.
    \item Each degree $3$ vertex is in $(-1,1)\times (-1,0)$.
    \item Exactly one of the degree $1$ vertices $r_0$ (the \emph{root}) is at $(0,0)$.
    \item The remaining degree $1$ vertices are in $(-1,1)\times \{-1\}$. 
    \item The unique edge $e_0$ adjacent to $r_0$ is vertical.
    \item The shape flows monotonically downwards, meaning the height function is monotonically decreasing along every path from the root to a bottom leaf. 
\end{itemize}
We view $[-1,1]\times [-1,0]$ as lying in the $yz$-plane. An example is shown in Figure \ref{fig:binary shape ex}. 
\end{definition}

We can view its bottom leaves as extending to $-\infty$, in which case $T\subset [-1,1]\times(-\infty,0]$. For a downward binary tree $T$, let \[
H(T) = [0,\infty)\times  T \subset [0,\infty)\times [-1,1]\times [-1,0]\subset\R^3. 
\]
If viewing the bottom leaves as extending downward, then $H(T) \subset [0,\infty) \times [-1,1] \times (-\infty,0]$.
For an edge $e$ of $T$, let $H(e) =   [0,\infty) \times e $. Similarly, for an internal vertex $v$ of $T$, let $H(v) =  [0,\infty) \times v$. We think of $H(e)$ as an infinite half-strip and of $H(v)$ as a ray. 
We think of $H(T)$ as a configuration of infinite half-strips in $\R^3$, with three of them $H(e_1), H(e_2), H(e_3)$ meeting at the ray $H(v)$, whenever $v$ is a trivalent vertex of $T$ with incident edges $e_1, e_2, e_3$. 

Let $\mathcal{B}$ be the set of downward binary shapes. For $T \in \mathcal{B}$, let $\b{T}$ be the shape obtained by reflecting $T$ across a horizontal line. It can be called  an \emph{upward} binary shape. For $T_1, T_2\in \mathcal{B}$, let $\b{T}_2 T_1$ denote the tree obtained by gluing $\b{T}_2$ to $T_1$ along their roots; a tree $T$ obtained in this way will be called a \emph{binary shape}. For a binary shape $T$, let $H(T) = [0,\infty) \times T $. 
As above, we view the leaves of $T$ as extending to $\pm\infty$ (to $+\infty$ for the top leaves and to $-\infty$ for the bottom leaves), and we think of $H(T)$ as a configuration of infinite half-strips in $\R^3$. We will refer to $H(T)$ as an \emph{$H$-configuration} when reference to $T$ is not needed. We view $H(T)$ as a kind of \emph{foam} or \emph{defect} in $\R^3$, made of facets and seams along which the facets are glued together.

A \emph{flow on a (downward or not) binary shape $T$} is a connected subgraph of $T$ which contains the root vertex, its adjacent edge(s), and exactly two out of the three edges at each trivalent vertex that it contains; see Figure \ref{fig:flow ex}. This graph projects homeomorphically onto the second (height) coordinate for the planar embedding of $T$.   If $p$ is a flow, then $H(p) =  [0,\infty) \times p$ is homeomorphic to $H$ by projecting to the height coordinate. 
For a binary shape $T$, we consider surfaces $F\subset \R^3$ such that for each flow $p$ on $T$, the intersection $F\cap H(p)$ is transverse and each component (arc) of $F\cap H(p)$ has no local maxima or minima. Moreover, any intersection between $F$ and a ray $H(v)$, where $v$ is an internal vertex of $T$, is transverse and in the interior of $H(v)$.  We say $(F,T)$ is a \emph{(closed) binary $H$-surface}. When reference to $T$ is not needed, we write \emph{$H$-configuration} in place of $H(T)$.

\begin{figure}
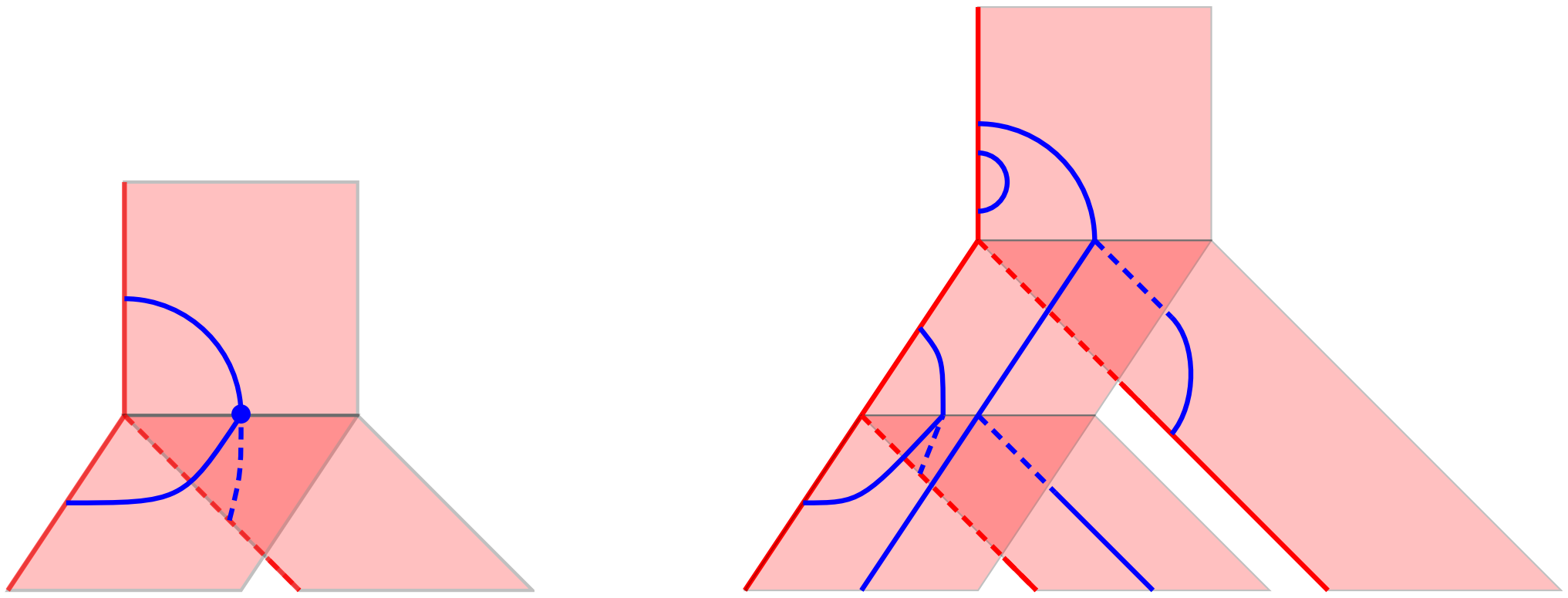

\centering
\subcaptionbox{A merge point \label{fig:sl2 merge point}}[.3\linewidth]{\includestandalone{trivalent_intersection_sl2}}
\subcaptionbox{An example of how a binary $H$-surface can intersect part of an $H$-configuration \label{fig:generalized sl2 intersection}}[.6\linewidth]
{\includestandalone{generalized_intersections_sl2}
}
\caption{Binary $H$-surfaces}\label{fig:generalized sl2 foam}
\end{figure}

We view $F\cap H(T)$ as a graph ($1$-dimensional CW complex), possibly with several connected components. A point in the intersection of $F$ with some ray, $F\cap H(v)$, is a trivalent vertex of $F\cap H(T)$ called a \emph{merge point}, shown in  Figure \ref{fig:sl2 merge point}. See also Figure \ref{fig:generalized sl2 intersection} for an example of how (part of) $F\cap H(T)$ may look. Note that some edges of $F\cap H(T)$ may be arcs lying entirely in some half-strip $H(e)$. The coloring rule in Definition \ref{def:canonical coloring sl2} extends to give a color $\ell(e)\in \{0,1\}$ to each edge of $F\cap H(T)$, by declaring that each outermost edge is colored $0$ and that colors alternate as we move from right to left. Note that the three edges incident to a merge point have the same color.

The degree of $(F,T)$ is defined to be
\begin{equation}
    \label{eq:degree of generalized surface sl2}
    \deg(F,T) = -\chi(F)  +2d(F) + p(F,T) - m(F,T)
\end{equation}
where $p(F,T) = \vert F\cap (\{0\} \times T)\vert$ is the number of boundary points of $F\cap H(T)$ which are on the vertical boundary of $H(T)$, and $m(F,T)$ is the number of merge points.

An admissible coloring of a binary $H$-surface $(F,T)$ is a function $c:\comp(F)\to \{0,1\}$ such that for each edge $e$ in $F\cap H(T)$, the color $c(F')$ of the component $F'$ containing $e$ equals the color $\ell(e)$ as discussed above. Let $\adm(F,T)$ denote the set of admissible colorings of $(F,T)$. 
Let $n(F,T)$   
be the number of connected components of $F \cap H(T)$. Define the evaluation
\[
\brak{(F,T)}:=\sum_{c\in \adm(F,T)} \brak{(F,T),c},
\]
where $\brak{(F,T),c}$ is defined exactly as in \eqref{eq:sl2 evaluation}. If the tree $T$ is just a vertical edge, then $H(T) = H$ and
\[
\brak{(F,T)} =\brak{F}.
\]

\begin{example}
  Let $F$ be a 2-sphere with $F\cap H(T)$ consisting of one component with a single merge point, as shown below. 
  \begin{center}
      \includestandalone{sphere_trivalent_intersection_sl2} 
  \end{center}
  All three edges are colored $0$, and $\adm(F,T)$ has one element $c$ with $c(F) = 0$. We have $n(F,T) =1$, so
  \[
\brak{(F,T)} = \brak{(F,T),c} =  \dfrac{\alpha_0-\alpha_1}{\alpha_0-\alpha_1} = 1.
  \]
\end{example}

\begin{proposition}
\label{prop:generalized sl2 eval is polynomial}
    For a closed binary $H$-surface $(F,T)$, its evaluation $\brak{(F,T)}\in R_\alpha$. 
\end{proposition}
\begin{proof}
    The argument is analogous to the proof of Proposition \ref{prop:sl2 evaluation is polynomial}. 
\end{proof}

We also consider binary surfaces with boundary. If $C\subset \R^2$ is a platform diagram, a \emph{binary $H$-surface with boundary $C$} consists of a downward binary shape $T\in \mathcal{B}$ together with a surface $F \subset \R^2\times (-\infty,0]$ with $\partial F= C$ and such that $F\cap H(T)$ is in good position as above, in the sense that for every flow $p$ on $T$, $F$ is an $H$-surface with boundary with respect to $H(p)\cong H$. We may also refer to $(F,T)$ as a \emph{binary cobordism} or simply \emph{cobordism}.

Let $\Fr'(C)$ be the free $R_\alpha$-module generated by all binary  cobordisms from $\varnothing$ to $C$. Let $\brak{C}'$ denote the quotient of $\Fr'(C)$ by the kernel of the symmetric bilinear pairing $\brak{-,-}'$ given by 
\[
\brak{(F_1,T_1),(F_2, T_2)}' = \brak{(\b{F_2} F_1, \b{T_2} T_1)}.
\]
For a binary  cobordism $(F,T) : \varnothing \to C$, let $[F,T] \in \brak{C}'$ denote its equivalence class. The degree \eqref{eq:degree of generalized surface sl2} descends to a grading on $\brak{C}'$. It is straightforward to verify that if $(F_1, T_1), (F_2, T_2) : \varnothing \to C$ are binary cobordisms, then
\begin{equation}
    \begin{aligned}
        \deg(\b{F_2} F_1, \b{T_2} T_1) &= \deg(F_1, T_1) + \deg(F_2, T_2), \ 
        \deg(F,T) = \deg(\brak{(F,T)}), 
    \end{aligned}
\end{equation}
where in the second equation $(F,T)$ is a closed binary $H$-surface. 
As before, we obtain a functor 
\begin{equation}
    \label{eq:generalized foam functor sl2}
    \brak{-}': \Hcob \to R_\alpha \gmod.
\end{equation}
The results of Section \ref{sec:sl2 H foams} and Section \ref{sec:sl2 state spaces} hold for the  functor $\brak{-}'$ as well. The state space $\brak{C}$, respectively $\brak{C}'$, is generated by dotted surfaces with boundary $C$ intersecting the lower half of $H$, respectively such surfaces intersecting more general binary defect shapes. We show in Theorem \ref{thm:two functors agree sl2} that the functors $\brak{-}$ from \eqref{eq:sl2 functor}  and $\brak{-}'$ are isomorphic, but the additional flexibility of binary $H$-surfaces will be needed to define our algebras and bimodules.  

\begin{definition}
\label{def:simple}
    Given a downward binary shape $T$, let $r_0= r_0(T)$ be the root vertex and let $e_0 = e_0(T)$ be the edge incident to the root. A binary $H$-surface $(F,T)$ is \emph{simple} if 
    \begin{itemize}
        \item $F\cap H(T) = F\cap H(e_0)$ (that is,  $F$ intersects $H(T)$ only in the top half-strip of $H(T)$), and
        \item each component of $F\cap H(T)$ is an interval with one endpoint on the horizontal ray  $[0,\infty) \times \{0,0\}$ (the top boundary ray of $H(T)$) and the other endpoint on $\{0,0\} \times (-\varepsilon,0]$ for some $\varepsilon >0$ (part of the vertical left boundary component of $H(e_0)$).
    \end{itemize}
\end{definition}
 
 In other words, each component of $F\cap H(T)$ lies entirely in $F\cap H(e_0)$ and is an arc of the form shown in the left-most picture in \eqref{eq:three types of arcs}.
 We will show that, in the state space, any binary $H$-surface can be represented by a linear combination of simple binary $H$-surfaces.

We use the \emph{shifted dot} decoration $\circled{i}$ for $i\in \{0,1\}$, introduced in \cite{KRFrobext}, which is the difference between a dot $\bullet$ and $\alpha_i$:
\begin{equation}
    \label{eq:shifted dot}
    \begin{aligned}
        \includestandalone{shifted_dot}
    \end{aligned}
\end{equation}
\begin{lemma}
\label{lem:sliding off of H sl2}
    The relations \eqref{eq:sliding arc off plane sl2} and \eqref{eq:sliding fork off plane sl2}  hold for the evaluation $\brak{-}$ of closed binary $H$-surfaces. In \eqref{eq:sliding arc off plane sl2}, $\{i,j\} = \{0,1\}$. 
\begin{equation}
    \label{eq:sliding arc off plane sl2}
    \begin{aligned}
    \includestandalone{innermost_arc_sl2}
    \end{aligned}
\end{equation}

    \begin{equation}
    \label{eq:sliding fork off plane sl2}
        \begin{aligned}
        \includestandalone{sliding_fork_off_plane_sl2}
        \end{aligned}
    \end{equation}
    \end{lemma}

\begin{remark}
    \label{rmk:sliding fork shorthand}
    Let us explain the meaning of \eqref{eq:sliding fork off plane sl2}. Suppose that in $F$ we see a region of the form shown in the left of \eqref{eq:sliding fork off plane foam}. We can push the part of $F\cap H(T)$ which is highlighted in green out of the page and off of $H(T)$. The resulting surface $F'$ is isotopic to $F$ (as surfaces in $\R^3$, forgetting the $H$-configurations) and intersects the top red strip as shown on the right of \eqref{eq:sliding fork off plane foam}. Relation \eqref{eq:sliding fork off plane sl2} says that $\brak{(F,T)} = \brak{(F',T)}$. For convenience, in \eqref{eq:sliding fork off plane foam} we drew the two lower half-strips as horizontal, although they are meant to be sloped downwards, as in \eqref{eq:sliding fork off plane sl2}. 

    \begin{equation}
        \label{eq:sliding fork off plane foam}
\begin{aligned}
\includestandalone{sliding_fork_foam}    
\end{aligned}  
\end{equation}
\end{remark}

\begin{proof}[Proof of Lemma \ref{lem:sliding off of H sl2}]
    Let $F$ and $F'$ be the left and right binary foams, respectively, in \eqref{eq:sliding arc off plane sl2}. There is a natural inclusion $\adm(F)\to \adm(F')$ denoted $c\mapsto c'$. Note that if $c''\in \adm(F')$ is not in the image of this map, meaning that $c''$ colors the facet containing the depicted disk by $j$, then $\brak{F', c''}=0$ due to the shifted dot $\circled{j}$. It then remains to show that $\brak{F,c} = (-1)^i\brak{F', c'}$ for each $c\in \adm(F)$. We have 
    \[
    \chi(F) = \chi(F'), \ \text{ and } \ \chi(F_1(c)) = \chi(F_1'(c')),
    \]
    so the sign and denominators match.
    The shifted dot on $F'$ contributes $\alpha_i-\alpha_j$ to the numerator of $\brak{F',c'}$, which together with the sign $(-1)^i$ is matched by the extra factor of $\alpha_0-\alpha_1$ in $\brak{F,c}$ coming from $n(F) = n(F') +1$. This completes the proof of \eqref{eq:sliding arc off plane sl2}. 

    For \eqref{eq:sliding fork off plane sl2}, let $F$ and $F'$ denote the foams on the left and right sides, respectively. There is a natural bijection $\adm(F) \rar{\sim} \adm(F')$ denoted $c\mapsto c'$.  We have $\chi(F) = \chi(F')$, $\chi(F_1(c)) = \chi(F_1'(c'))$, and $n(F) = n(F')$, showing that $\brak{F,c} = \brak{F',c'}$ for all $c\in \adm(F)$ and implying $\brak{F} = \brak{F'}$.
\end{proof}

Recall the functors $\brak{-}$ and $\brak{-}'$ from \eqref{eq:sl2 functor} and \eqref{eq:generalized foam functor sl2}, respectively. Let $T_0\in\mathcal{B}$ denote the downward binary shape
consisting of a single edge.

\begin{theorem}
    \label{thm:two functors agree sl2}
   Let $(F, T)$  be a binary $H$-surface with boundary $C$. Then its equivalence class $[F,T]$ in $\brak{C}'$  is equal to a linear combination of simple $H$-surfaces of the form $[F', T_0]$.
   Consequently, there is an isomorphism of functors $\brak{-}\cong \brak{-}'$. 
\end{theorem}

\begin{proof}
Start at a bottom-most half-strip $H(e)$ which intersects $F$.
By repeatedly applying \eqref{eq:sliding arc off plane sl2}, we may assume that $F\cap H(e)$ has no components with both endpoints on the vertical boundary of $H(e)$. Repeating this for each bottom-most half-strip
which intersects $F$, we may then apply
\eqref{eq:sliding fork off plane sl2} to reduce the number of
merge points. Continuing in this manner, we obtain a linear
combination of simple binary $H$-surfaces.

We may therefore assume that $(F,T)$ is simple. Let $(F,T_0)$ denote the  
simple binary $H$-surface obtained by deleting all but the root edge of $T$. Then $[F,T] = [F, T_0]$ in $\brak{C}'$. To see this, let $(G, T'):\varnothing\to C$ be a binary $H$-surface. We may assume $(G,T')$ simple by the above argument, and it follows that we have an equality of pairings
\[
\brak{(G, T'), (F, T)}' = \brak{(G, T'), (F, T_0)}'. 
\]

We now define an isomorphism $\varphi: \brak{C} \to \brak{C}'$. Given $[F] \in \brak{C}$, which is the equivalence class of some basis element  $F :\varnothing \to C$, let $\varphi([F]) = [F, T_0]$. To see that this is well-defined, suppose that $\brak{\b{G}F}=0$ for each $H$-surface $G:\varnothing\to C$. We want to show that 
\[
\brak{(\b{G'}F, \b{T}T_0)}=0
\]
for each binary $H$-surface $(G', T): \varnothing \to C$, which holds since we may assume that $(G', T)$ is simple. That $\varphi$ is degree-preserving is evident, and that it is a bijection follows from the earlier statements.

\end{proof}

\subsection{\texorpdfstring{$\SL(2)$}{SL(2)} platform algebras}
\begin{figure}
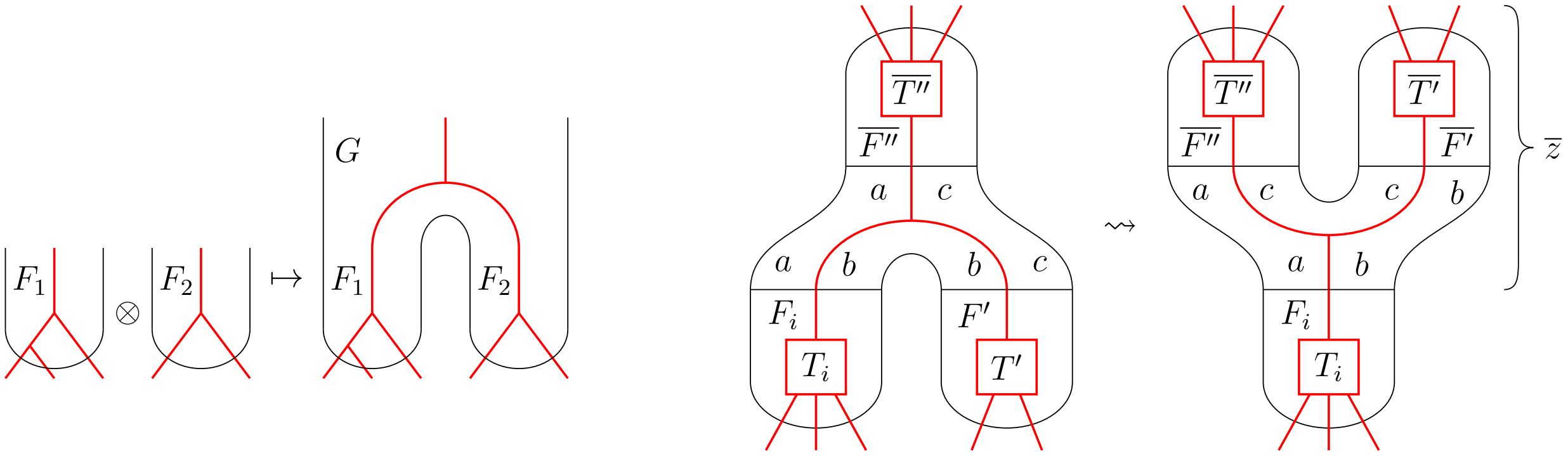

    \centering
    \subcaptionbox{Multiplication in $A^{m,r}$.
        \label{fig:multiplication schematic}}[.38\linewidth]{%
        \raisebox{.75cm}{%
            \includestandalone[mode=tex,scale=.85]{multiplication_schematic}}}
            \hfill
    \subcaptionbox{Multiplication is well-defined.
        \label{fig:rotation schematic}}[.52\linewidth]{%
        \includestandalone[mode=tex,scale=.85]{multiplication_well_defined}}
    \caption{Schematics of the definition of $A^{m,r}$.}
    \label{fig:platform schematics}
\end{figure}

For $m,r\geq 0$ with $m\equiv r \text{ mod } 2$, fix a collection of $m$ points in $(-\infty,0)\times \{0\}$ and $r$ points in $(0,\infty)\times \{0\} \subset H_0$. Let $B^{m,r}$ denote a set of representatives for isotopy classes of crossingless matchings (drawn in the lower half-plane $\R\times (-\infty,0]$) on $m+r$ points in which none of the $r$ points on the platform are matched to each other. The set $B^{m,r}$ is empty if $r>m$. For $a\in B^{m,r}$, let $\b{a}$ denote its reflection across the $x$-axis. Define 
\[
A^{m,r}:= \bigoplus_{a,b\in B^{m,r}} \brak{\b{b}a}'\{(m-r)/2\}.
\]
Multiplication $A^{m,r}\o_{R_\alpha} A^{m,r} \to A^{m,r}$ is defined on the direct summand
\[
\brak{\b{d}c}'\o_{R_\alpha} \brak{\b{b}a}'\to \brak{\b{d}a}'
\]
to be zero unless $b=c$. If $b=c$, let $(F_1, T_1): \varnothing \to \b{b}a$ and $(F_2, T_2) :\varnothing \to \b{d}b$ be cobordisms. Place $\b{d}b$ above $\b{b}a$ in the $xy$-plane and consider the minimal cobordism 
\[
G: \b{d}b\sqcup \b{b}a \to \b{d}a
\]
consisting of $(m+r)/2$ saddles $\b{b}\sqcup b\to \id$ glued to the identity cobordisms on $\b{d}$ and $a$. Along the saddle cobordisms we extend the two platforms to vertical half-strips $[0,\infty)\times \{i\} \times [0,1]$ for $i=-1,1$, which intersect $G$ in vertical intervals over the $r$ platform points. At the top of $G$, the two half-strips merge into one, so that the underlying downward binary shape is \scalebox{1.7}{${\color{red}\Yup}$}. The product $ (F_2, T_2) \cdot (F_1, T_1)$ is then obtained by stacking ($G, \scalebox{1.7}{${\color{red}\Yup}$})$ on top of $(F_2, T_2) \sqcup (F_1, T_1)$. See Figure \ref{fig:multiplication schematic} for a schematic.

\begin{example}
\label{ex:sl2 algebra example}
    Consider the case $m=r=1$. Then $B^{1, 1}$ consists of one element, 
    \[
a= \ \ \begin{tikzpicture}[baseline={([yshift=-.5ex]current bounding box.center)}]
\draw[very thick, red] (0,0) -- (1,0); 
\draw[] (-.5,0) arc (-180:0:.5 and .5);
\end{tikzpicture},
    \]
    and $A^{1, 1}  = \brak{\b{a}a}' \cong R_\alpha$ as graded $R_\alpha$-modules by item (2) of Lemma \ref{lem:sl2 platform relations} and Theorem \ref{thm:two functors agree sl2} (note that the degree shift is zero in this case). Let $1_a \in A^{1,1}$ be the element represented by the cup cobordism denoted $F$ in the proof of Lemma \ref{lem:sl2 platform relations}. The cobordism $(G, \scalebox{1.7}{${\color{red}\Yup}$})$ giving the multiplication is shown in \eqref{eq:multiplication foam example}.
    \begin{equation}
    \label{eq:multiplication foam example}
        \begin{aligned}
            \includestandalone{multiplication_cob_ex}
        \end{aligned}
    \end{equation}
     Relation \eqref{eq:sliding fork off plane sl2} implies that $1_a \cdot 1_a = 1_a$, showing that $A^{1,1} \cong R_\alpha$ as graded $R_\alpha$-algebras. 
\end{example}

We assume each $a\in B^{m,r}$ is in \emph{good position}, meaning that the portion of $a$ that lies in the quadrant $[0,\infty) \times (-\infty,0]$ consists of $r$ quarter-circles.
Let $1_a \in \brak{\b{a}a}'$ be represented by $(F,T_0)$ where the cobordism $F:\varnothing \to \b{a} a$ is traced out by rotating $a$ by $\pi$ around the $x$-axis and $T_0$ is a single vertical edge. 
This cobordism intersects $H= H(T_0)$ in $r$ arcs, and one may verify that $1_a$ has degree $0$ in $A^{m,r}$.  For $a,b\in B^{m,r}$, let ${_b}(A^{m,r})_a = \brak{\b{b}a}'\{(m-r)/2\} \subset A^{m,r}$.

\begin{theorem}
\label{thm:sl2 algebra}
   The above multiplication is well-defined, and $A^{m,r}$ is an associative, unital, graded $R_\alpha$-algebra. 
\end{theorem}

\begin{proof}

To show that multiplication is well-defined, consider $x= \sum_i \gamma_i (F_i, T_i) \in \Fr(\b{b}a)'$, with each $\gamma_i\in R_\alpha$, and a basis element $y=(F', T') \in \Fr(\b{c}b)'$. Suppose $[x]=0$ in the state space. We must show that $x\cdot  y$ satisfies $\brak{(F'', T''), x\cdot y}'=0$ for all basis foams $(F'', T'')\in \Fr(\b{c}a)'$. By rotating $(F',T')$, we see that $\brak{(F'', T''), x\cdot y}' = \brak{z,x }'$ for a suitable $z\in \Fr(\b{b}a)'$, as shown in Figure \ref{fig:rotation schematic}, and $\brak{z,x }' = 0$ by assumption.

For associativity, let $a_i\in B^{m,r}$ for $i=1,2,3,4$  and consider basis foams $(F_i, T_i)\in \brak{\b{a}_{i+1}a_i}'$ for $i=1,2,3$. We examine the two $H$-surfaces $(F, T)$ and $(F', T')$ obtained by stacking the two configurations in \eqref{eq:associativity} on top of $(F_3, T_3) \sqcup (F_2, T_2) \sqcup (F_1, T_1)$ (there may be more parallel blue lines, and saddles are not depicted). The underlying surfaces (forgetting $H$-configurations) of $F$ and $F'$ are isotopic by rearranging the heights of saddles.
Parallel vertical blue lines in the middle red region on the left diagram in \eqref{eq:associativity} become parallel blue lines in the matching region on the right diagram. For any $H$-cobordism $(F'', T''): \varnothing \to \b{a_4}a_1$, there is a natural identification $\adm(\b{F''}F, \b{T''}T) \cong \adm(\b{F''}F', \b{T''}T')$, denoted $c\leftrightarrow c'$. It is straightforward to see that $n(\b{F''}F, \b{T''}T) = n(\b{F''}F', \b{T''}T')$, so $[F, T]=[F', T']$ in $\brak{\b{a_4}a_1}'$.
    \begin{equation}
        \label{eq:associativity}
        \begin{aligned}
            \includestandalone{associativity}
        \end{aligned}
    \end{equation}

The cobordism inducing multiplication consists of $(m+r)/2$ saddles with $r$ merge points and hence increases the degree by  $(m+r)/2 - r = (m-r)/2$ according to \eqref{eq:degree of generalized surface sl2}. The degree shift $(m-r)/2$ in $A^{m,r}$ then ensures that the multiplication is degree preserving.

We will show $1_a \cdot x = x$ and $y\cdot 1_a = y$ for any $x\in {_a} (A^{m,r})_b$ and any $y\in {_b}(A^{m,r})_a$, from which it follows that the unit element is 
\[
1 := \sum_{a\in B^{m,r}} 1_a.
\]
We may assume that $x$ is represented by a simple $H$-surface $(F,T_0):\varnothing \to \b{a}b$ by Theorem \ref{thm:two functors agree sl2}. In particular, $F\cap H(T_0)$ consists of $r$ arcs, each with one boundary point on $H_0$ and the other on the vertical side of $H$. In the product $1_a \cdot x$, each such arc is paired with an arc of $1_a$ via a merge point. We may apply the relation \eqref{eq:sliding fork off plane sl2} to slide each such merge point and arc pair into the topmost half-plane. The result is a simple $(F', T):\varnothing \to \b{a}b$ where $T=$ \scalebox{1.7}{${\color{red}\Yup}$}, shown schematically below.
    \[
    (F',T)=\ \ 
        \begin{tikzpicture}[yscale=.8,scale=.8,baseline={([yshift=-.5ex]current bounding box.center)}]
            \draw (0,0) arc (0:-180: 1 and 1.25);
            \draw[very thick, red] (-1,0) -- (-1,-1.75);
          \draw[very thick, red] (-1,-1.75) --++ (-.75,-.75);
    \draw[very thick, red] (-1,-1.75) --++ (.75,-.75);

    \node[left] at (-1,-.5) {$F$};
        \end{tikzpicture}
    \]
    Then $[F, T_0] = [F', T]$ in $\brak{\b{a}b}'$, as argued in the proof of Theorem \ref{thm:two functors agree sl2}. The case $y\cdot 1_a= y$ is analogous.

\end{proof}

\begin{remark}
    $A^{m,r}$ is a symmetric Frobenius algebra over the ground ring $R_{\alpha}$. A natural  nondegenerate trace map $\varepsilon_{m,r}:A^{m,r}\longrightarrow R_{\alpha}$ is given as follows. The map $\varepsilon_{m,r}$ is  zero on $\brak{\overline{b}a}'$ for $b\not= a$. On  $\brak{\overline{a}a}'$, the trace is a tensor power of the trace map on the algebra $A_{\alpha}$ assigned to a contractible circle disjoint from the platform. It is then straightforward to check that $\varepsilon_{m,r}$ is a symmetric Frobenius $R_{\alpha}$-valued trace.  
\end{remark}

After setting variables $\alpha_0,\alpha_1$ to 0, thus reducing the ground ring $R_{\alpha}$ to $\Z$, the resulting algebra $A^{m,r}\otimes_{R_{\alpha}}\Z$ is isomorphic to the single-platform algebra considered in~\cite{CK_platform} and~\cite{Stroppel_algebras}, \cite{Brundan_Stroppel1}. It is straightforward to define the equivariant analogue of the non-unital idempotented algebras in~\cite{Brundan_Stroppel1} (for a single platform) by sending the number of points on and off the platform to infinity in a balanced way.

\subsection{Bimodules}

Let $m,n,k,r$ be nonnegative integers of the same parity.
A \emph{flat $(n,m)$-tangle} is a compact $1$-manifold $T$
properly embedded in $[-1,0]\times [0,1]$ with boundary
consisting of $n$ points in $(-1,0)\times\{1\}$ and $m$ points
in $(-1,0)\times\{0\}$. Let $\id_m$ denote the identity tangle
on $m$ points.

For a flat $(n,m)$-tangle $T$ and matchings $a\in B^{m,r}$ and
$b\in B^{n,r}$, place $T$ above $a$ and $\b{b}$ above $T$.
We join the corresponding platform points of $a$ and $\b{b}$
by $r$ vertical intervals and collapse the two platforms into
one. Denote the resulting platform diagram by $\b{b}Ta$; see \eqref{eq:closing tangle ex} for an example with $n=m=3$ and $r=1$.

\begin{equation}
    \label{eq:closing tangle ex}
    \begin{aligned}
        \includestandalone{closing_tangle_ex}
    \end{aligned}
\end{equation}

Define
\[
A^r(T) := \bigoplus_{a\in B^{m,r},\, b\in B^{n,r}}
\brak{\b{b}Ta}'\{(m-r)/2\}.
\]
This is a graded
$(A^{n,r},A^{m,r})$-bimodule with left and right actions given
by the same saddles and merges of platforms as in the definition
of multiplication. Note that $A^r(\id_m)\cong A^{m,r}$ as graded
$(A^{m,r},A^{m,r})$-bimodules.

\begin{proposition}
\label{prop:composition of flat tangles}
Let $T_1$ be a flat $(n,m)$-tangle and let $T_2$ be a flat
$(k,n)$-tangle. Then there is a canonical isomorphism of graded
$(A^{k,r},A^{m,r})$-bimodules
\[
A^r(T_2)\o_{A^{n,r}} A^r(T_1) \cong A^r(T_2T_1),
\]
where $T_2T_1$ is obtained by stacking $T_2$ on top of $T_1$.
\end{proposition}

\begin{proof}
    The same argument as in \cite[Theorem 1]{Kh_functor_valued} applies, also see~\cite{CK_platform,Stroppel_algebras}. 
\end{proof}

Let $\Tan$ be the (weak) $2$-category whose
objects are nonnegative integers,
$1$-morphisms from $m$ to $n$ are flat $(n,m)$-tangles, and
$2$-morphisms are cobordisms with corners in
$[-1,0]\times [0,1]^2$. These cobordisms are considered up to ambient isotopy fixing the
boundary of $[-1,0]\times [0,1]^2$ pointwise.
Let $\gBimod$ denote the $2$-category whose objects are $\Z$-graded
$R_\alpha$-algebras, $1$-morphisms are graded bimodules, and
$2$-morphisms are homogeneous maps of graded bimodules. Our results imply the following.

\begin{proposition}
    The above construction assembles into a $2$-functor
\[
A^r:\Tan\to\gBimod,
\]
where $r\geq 0$ specifies the number of platform points. (Recall that the construction is trivial and results in zero algebras and bimodules if $n+r$ is odd.)
\end{proposition}

\begin{corollary}
    For a flat $(n,m)$-tangle $T$, the functors of tensor product with the bimodules $A^r(T)$ and $A^r(\overline{T})$ are biadjoint up to grading shifts. More precisely, the functor of tensoring with  $A^r(\overline{T})\{(m-n)/2\}$ is left adjoint to tensoring with $A^r(T)$, while the functor of tensoring
    with $A^r(\overline{T})\{(n-m)/2\}$ is right adjoint to tensoring with $A^r(T)$.
\end{corollary}

The above construction extends to yield a chain complex $C(D)$ of graded bimodules assigned to any oriented $(n,m)$-tangle diagram $D$, with crossings, projective as left and right graded modules over the corresponding platform algebras. This complex is defined by forming the usual cube of resolutions and applying $A^r$ termwise. The complex $C(D)$ is an invariant of the tangle represented by $D$, up to chain homotopy equivalence. Tangle cobordisms in $4$-space induce chain maps which are well-defined up to chain homotopy and an overall sign. These are standard constructions and arguments, following~\cite{Kh_functor_valued,BN_tangles, Kh_cobordisms}. The sign can be removed by following the constructions and arguments of \cite{Blanchet, CMW, Caprau, ETW, Sano} adapted to this case. (Note that adapting Blanchet's framework~\cite{Blanchet} would require working with $\mathsf{GL}(2)$ webs and foams.)

\section{\texorpdfstring{$\SL(3)$}{SL(3)} platform algebras}
\label{sec:sl3 algebras}

\subsection{\texorpdfstring{$\SL(3)$}{SL(3)} webs and foams}

We recall the definitions of  $\SL(3)$ webs and foams from  \cite{Kup-spiders,Khsl3}.

\begin{definition}
    An $\SL(3)$ web is a trivalent graph $w\subset \R^2$ which may contain closed loops without vertices. Each edge and loop of $w$ is oriented, and each trivalent vertex must be a source or sink as shown in Figure \ref{fig:web trivalent vertex}. 
\end{definition}

\begin{definition}
\label{def:oriented sl3 foam}
A (closed) \emph{$\SL(3)$ foam} $F$ is a $2$-dimensional CW complex satisfying the below properties. 
\begin{itemize}
    \item  Start with an orientable surface $F'$ with connected components $F_1, \ldots, F_k$ and a partition of the boundary components of $F'$ into triples. Then $F$ is obtained by identifying the three circles in each triple. The image of the three circles in each triple becomes a single circle in $F$, called a \emph{singular} or \emph{seam} circle. Images of the surfaces $F_i$ are called \emph{facets}. Three facets meet at each singular circle. 
    \item Facets are oriented such that any two of the three facets meeting at a singular circle are incompatibly oriented, as shown in Figure \ref{fig:facet orientation}. This induces an orientation on each singular circle as shown in Figure \ref{fig:induced orientation}. 
    \item There is a fixed PL embedding  $F \subset \R^3$. Together with the above orientations, this gives a cyclic ordering of the three facets meeting at a singular circle via the left-hand rule, shown in Figure \ref{fig:cyclic ordering}.
    \item Each facet may carry some number of dots, which are allowed to float freely along the facet but may not cross singular circles. 
\end{itemize}
\end{definition}

\begin{figure}
\centering
\subcaptionbox{Orientations of the edges meeting at a trivalent vertex of an $\SL(3)$ web \label{fig:web trivalent vertex}}[1\linewidth]{\includestandalone{web_trivalent_vertex}}
\vskip1em
\subcaptionbox{Orientations of three facets meeting at a singular circle.
\label{fig:facet orientation}}[.45\linewidth]
{\includestandalone[scale=.7]{facet_orientation}
}
\subcaptionbox{ The induced orientation of a singular circle.
\label{fig:induced orientation}}[.45\linewidth]
{\includestandalone[scale=.7]{induced_orientation}
}
\vskip1em
\subcaptionbox{ The induced cyclic ordering.
\label{fig:cyclic ordering}}[.45\linewidth]
{\includestandalone[scale=.7]{cyclic_ordering}
}
\subcaptionbox{A positive $(i,j)$-circle. \label{fig:ij circle}}[.45\linewidth]{\includestandalone[scale=.7]{ij_circle}}
\caption{Conventions for $\SL(3)$ webs and foams.}\label{fig:orientation conventions}
\end{figure}

We will often write \emph{foam} rather than \emph{$\SL(3)$ foam}. The set of facets of a foam $F$ is denoted $f(F)$. A \emph{coloring} of $F$ is a function $c:f(F) \to \{0,1,2\}$ such that along each singular circle the colors $c(f_i)$, $0\le i\le 2$, of the three facets $f_0,f_1,f_2$ are distinct. The set of colorings of $F$ is denoted $\col(F)$.

\begin{definition}
\label{def:surfaces and positive circles}
    Fix a foam $F$ and a $c\in \col(F)$. We have the following definitions associated with $(F,c)$.
\begin{itemize}
    \item For $0\leq i < j \leq 2$, the \emph{bicolored surface} $F_{ij}(c)$ consists of all facets colored $i$ or $j$. Each $F_{ij}(c)$ is a closed, orientable surface embedded in $\R^3$. 
    \item For $0\leq i \leq 2$, let $F_i(c)$ be the surface consisting of all facets of $F$ which are colored $i$. Let $\b{F}_i(c)$ be the closed surface obtained by gluing disks along boundary components of $F_i(c)$ (abstractly, not necessarily in $\R^3$). 
    \item For $0\leq i < j \leq 2$, a singular circle $Z$ of $F$ is \emph{positive} with respect to $(i,j)$ if the cyclic ordering of the colors of the three facets meeting at $Z$ is $(i\ k\ j)$. See Figure \ref{fig:ij circle}. Let $\theta^+_{ij}(c)$ denote the number of positive circles with respect to $(i,j)$.
\end{itemize}
\end{definition}

Define the graded rings 
\[
R_\alpha = \Z[\alpha_0, \alpha_1, \alpha_2], \hskip2em \til{R}_\alpha = R_\alpha[(\alpha_0-\alpha_1)^{-1}, (\alpha_0-\alpha_2)^{-1},(\alpha_1-\alpha_2)^{-1} ]
\]
with each $\alpha_i$ in degree $2$. 
We now recall the evaluations $\brak{F,c}$ and $\brak{F}$ from \cite[Section 4.1]{AK}. For a foam $F$, $c\in \col(F)$, and $0\leq i \leq 2$, let $d_i(c)$ denote the number of dots on facets colored $i$. Define 
\begin{align}
    P(F,c) &= \prod_{i=0}^2 \alpha_i^{d_i(c)}, \label{eq:sl3 numerator}\\
    Q(F,c) &= \prod_{0\leq i < j \leq 2} (\alpha_i - \alpha_j)^{\chi(F_{ij}(c))/2}, \label{eq:sl3 denominator}\\
    s(F,c) &= \sum_{i=0}^2 (i+1) \chi(\b{F}_i(c))/2 + \sum_{0\leq i < j \leq 2} \theta^+_{ij}(c). \label{eq:sl3 sign}
\end{align}
Set 
\begin{align}
    \brak{F,c} & = (-1)^{s(F,c)} \frac{P(F,c)}{Q(F,c)},\\
    \brak{F} & = \sum_{c\in \col(F)} \brak{F,c}. \label{eq:oriented pre foam eval}
\end{align}

Note that in \cite[Section 4]{AK}, the set of colors is denoted $\{1,2,3\}$, leading to a slight change in the above formulas and notation. Each $\brak{F,c}$ lies in $\til{R}_\alpha$, while $\brak{F}\in R_\alpha$ \cite[Corollary 4.16]{AK}. In fact, $\brak{F}$ lies in $R_{\alpha}^{S_3}$, the subring of \emph{symmetric} polynomials. Our generalized evaluation in Section \ref{sec:ladder webs and foams} will be non-symmetric in general, which is why we work with $R_\alpha$ above. By \cite[Theorem 4.26]{AK} the evaluation $\brak{F}$ agrees with the evaluation of $F$ as defined by Mackaay and Vaz \cite{MV}. 

Let us now set $\alpha_0=\alpha_1=\alpha_2=0$ and work over the ground field $\C$, as in~\cite{MPT}. 
The latter paper has an additional parameter $c$ such that specializing $c\in\C\setminus\{0\}$ gives the Lee-Gornik $\SL(3)$ theory  and $c=0$ produces the original theory in~\cite{Khsl3}. (Equivalently, one can first downsize to symmetric functions $e_1,e_2,e_3$ in $\alpha_0,\alpha_1, \alpha_2$ and then set $e_1=e_2=0$ and $c=e_3$ to recover $c$.) 
Then the evaluation $\brak{F}$ in \eqref{eq:oriented pre foam eval} takes values in $\C$. This evaluation matches the one in~\cite[Section 2.2]{MPT} when $c=0$ and the induced orientation on seams in their Equation $(\Theta)$ is reversed. We believe \cite[Equation $(\Theta)$]{MPT} has a sign misprint, since it's  the opposite of the relation in~\cite{MV} and clashes with relation \cite[Equation (RD)]{MPT}. Reversing the sign makes all relations in~\cite{MPT} consistent.

\subsection{\texorpdfstring{$H$}{H}-ladder webs and \texorpdfstring{$H$}{H}-foams}
\label{sec:ladder webs and foams}

Recall that  $\plane := [0,\infty) \times \{0\} \times \R \subset \R^3$ denotes a fixed vertical half-plane whose intersection with the $xy$-plane is the positive $x$-axis.

\begin{definition}
\label{def:special sl3 coloring}
 An \emph{$H$-ladder web} is an $\SL(3)$ web with boundary $\Gamma\subset H$ whose underlying $1$-dimensional CW complex is obtained by adding horizontal intervals to some number of disjoint properly embedded arcs in $H$ with no local maxima or minima. Horizontal edges are disjoint from $\partial H$.
 
Every non-horizontal edge of $\Gamma$ will be called \emph{vertical}. Moreover, a vertical edge which has both boundary points in $\partial H$ will be called an \emph{arc}. Every vertical edge is either upwards or downwards oriented.

An \emph{$H$-foam} is a foam $F\subset \R^3$ which intersects $H$ generically and such that $F\cap H$ is an $H$-ladder web. The orientation of edges in $F\cap H$ is induced by the orientations of facets of $F$ and a fixed orientation of $H$.
\end{definition}

\begin{figure}
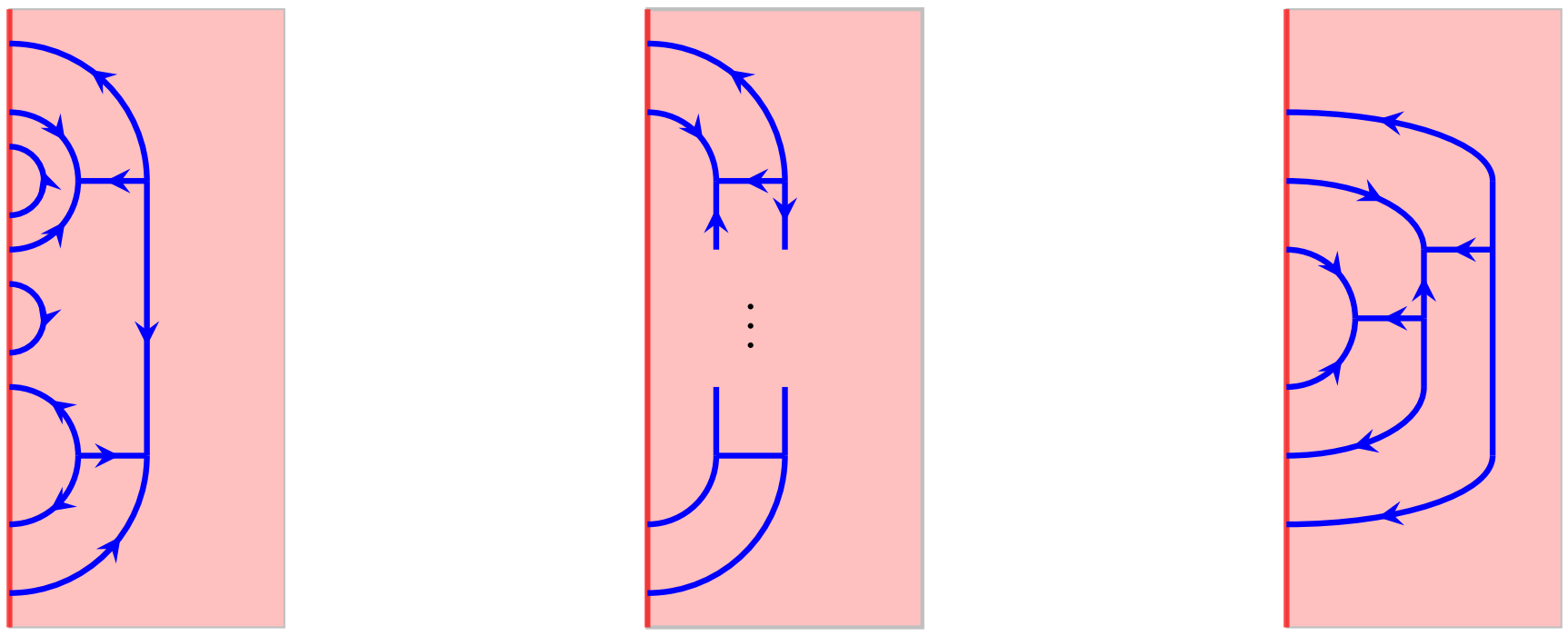

    \centering
    \includestandalone{ladder_web_ex}
         \hskip6em
         \includestandalone{simple_ladder}
                  \hskip6em
         \includestandalone{ladder_web_ex2}
    \caption{Examples of $H$-ladder webs. To clarify, the second picture is obtained from adding some number of horizontal edges to two nested arcs (orientations in the bottom half depend on the parity of the number of horizontal edges and are omitted). }
    \label{fig:ladder web ex}
\end{figure}

Examples of  $H$-ladder webs are shown in Figure \ref{fig:ladder web ex}.  Let $\Gamma$ be an $H$-ladder web. Define a label (color) $\ell(e)\in \{0,1,2\}$ for each edge $e$ of $\Gamma$ by setting $\ell(e) = 0 $ for each upward vertical edge, $\ell(e) = 1$ for each downward vertical edge, and $\ell(e) = 2$ for each horizontal edge. 
Labels $\ell(e)$, over all edges of $\Gamma$, define a Tait coloring of $\Gamma$ which we call \emph{the special coloring} of $\Gamma$ and denote $\ell(\Gamma)$. See \eqref{eq:ladder web labeled examples} for some examples.

\begin{equation}
\label{eq:ladder web labeled examples}
    \begin{aligned}
        \includestandalone{ladder_web_ex_labeled2}
        \hskip6em
          \includestandalone{ladder_web_ex_labeled}
    \end{aligned}
\end{equation}

\begin{lemma}\label{lemma_special}
   Near every horizontal edge in an $H$-ladder web, the special coloring has the following form, where $\{i,j\}=\{0,1\}$.
\end{lemma}

\begin{equation*}
    \begin{aligned}
        \begin{tikzpicture}[thick,decoration={
    markings,
    mark=at position 0.5 with {\arrow{stealth}}}
    ] 
         \draw[ fill = red, opacity=0.25] (0,0) rectangle (2,2);
\draw[very thick, blue]  (.5,1) -- (.5,0);
\draw[very thick, blue]  (.5,1) -- (.5,2);
\draw[very thick, blue]  (1.5,2) -- (1.5,1);
\draw[very thick, blue]  (1.5,0) -- (1.5,1);

\draw[very thick, blue]  (.5,1) -- (1.5,1);
\node[left] at (.5,1.5) {$\mathsmaller{i}$};
\node[left] at (.5,.5) {$\mathsmaller{j}$};
\node[right] at (1.5,.5) {$\mathsmaller{i}$};
\node[right] at (1.5,1.5) {$\mathsmaller{j}$};

\node[above] at (1,1) {$\mathsmaller{2}$};
        \end{tikzpicture}
    \end{aligned}
\end{equation*}
\begin{proof}
This is immediate from the definition.     
\end{proof}

\begin{definition}
    Let $F$ be an $H$-foam. 
An \emph{admissible coloring of $F$} is a coloring $c$ of the underlying foam such that for each edge $e$ in $F\cap H$, $c(e) = \ell(e)$, where $c(e)$ is the color of the facet containing $e$. 
The set of admissible colorings of $F$ is denoted $\adm(F)$.  In other words, the coloring $c$ induces \emph{the special coloring} of the $H$-ladder web $F\cap H$ in $H$. 
\end{definition}

For $c\in \adm(F)$, each component of $F_{ij}(c) \cap H$ is topologically an interval, which follows from Lemma~\ref{lemma_special}.  Let 
$n_{ij}(F,c)$
be the number of components of $F_{ij}(c)\cap H$. 
We extend the evaluation $\brak{-}$ to $H$-foams as follows. Define 
\begin{align}
\til{Q}(F,c) &= \prod_{0\leq i<j\leq 2} (\alpha_i - \alpha_j)^{n_{ij}(F,c)}, \\
\brak{F,c} &= (-1)^{s(F,c)} \dfrac{P(F,c)}{Q(F,c)} \cdot \til{Q}(F,c),  \label{eq:coloring evaluation}\\
\brak{F} &= \sum_{c\in \adm(F)} \brak{F,c},
\end{align}
where $P(F,c)$, $Q(F,c)$ and $s(F,c)$ are as in \eqref{eq:sl3 numerator}, \eqref{eq:sl3 denominator}, and \eqref{eq:sl3 sign}. Note that these three depend only on $c$ and the underlying foam, while $\til{Q}(F,c)$ depends on the intersection of $F$ with $H$. 

While each $\brak{F,c} \in \til{R}_\alpha$, the following says that denominators do not appear in $\brak{F}$. 
\begin{proposition}
\label{prop:sl3 eval is polynomial}
    For an $H$-foam $F$, its evaluation $\brak{F} \in R_\alpha$. 
\end{proposition}
\begin{proof}
    The argument is similar to those of \cite[Theorem 4.15]{AK}, also see earlier papers on foam evaluation~\cite{RW_foam_evaluation, KRfoameval}. Let $\{i,j,k\}=\{0,1,2\}$ and set $R_{ij} = R_\alpha[(\alpha_i-\alpha_k)^{-1}, (\alpha_j-\alpha_k)^{-1}]$. It suffices to show $\brak{F}\in R_{ij}$ for each $0\leq i \neq j \leq 2$ (that is, no denominators of the form $(\alpha_i-\alpha_j)^k$ for $k>0$ appear). Contributions of positive powers of $\alpha_i-\alpha_j$ to the denominator of $\brak{F,c}$ come from components of $F_{ij}(c)$ which are $2$-spheres. For such a $2$-sphere component that is disjoint from $H$, its contribution can be canceled by the numerator of $\brak{F}$ via Kempe moves (\cite[Definition 3.3]{AK}) as in the proof of \cite[Theorem 4.15]{AK}. Suppose such a $2$-sphere component $\Sigma$ intersects $H$. Then we cannot perform Kempe moves on $\Sigma$. However, a single component of $\Sigma \cap H$ contributes $+1$ to $n_{ij}(F,c)$ for each $c\in \adm(F)$, allowing us to cancel this contribution as well. 
\end{proof}

We now record several relations satisfied by $\brak{-}$.

\begin{lemma}
\label{lem:usual sl3 relations}
    The relations (82) --- (85) in \cite[Lemma 4.17]{AK} and the relation in \cite[Lemma 4.18]{AK} hold for $\brak{-}$, where the depicted regions are disjoint from $H$. 
\end{lemma}
\begin{proof}
        The arguments in Propositions 2.33, 2.22, 2.23,
2.24, and 2.30 of \cite{KRfoameval} apply, except we must keep track of the sign. The neck-cutting relation \cite[Equation (83)]{AK} was explicitly verified in the proof of \cite[Lemma 4.17]{AK}, and the same argument works in the present setting without changes. We leave the remaining relations to the reader. 
\end{proof}

\begin{lemma}
\label{lem:removing dots sl3}
    Suppose that a facet $f$ of an $H$-foam $F$ intersects $H$ and carries $d$ dots. Let $i\in \{0,1,2\}$ be the color of an edge in $F\cap H$ which is contained in $f$, and let $F'$ be the foam obtained by removing those $d$ dots from $F$. Then  
    \[
\brak{F} = \alpha_i^d \brak{F'}
    \]
\end{lemma}

\begin{proof}
    There is an evident bijection $\adm(F)\rar{\sim} \adm(F')$, denoted $c\mapsto c'$. We have 
    \[
s(F,c) = s(F',c'), \ \ P(F,c) = \alpha_i^d P(F',c'), \ \ Q(F,c) = Q(F',c'), \ \ \til{Q}(F,c) = \til{Q}(F',c'),
    \]
    which shows $\brak{F,c} = \alpha_i^d \brak{F',c'}$ for each $c\in \adm(F)$. 
\end{proof}

\begin{lemma}
\label{lem:sphere plane}
    Suppose that an $H$-foam $F$ contains a sphere component $\Sigma$ with $d$ dots which intersects $\plane$ in a single innermost arc colored $i\in \{0,1\}$, as shown below. 
    \begin{center}
        \includestandalone{sphere_ex}
    \end{center}
   Let $F'= F\setminus \Sigma$ be the foam obtained by deleting $\Sigma$. Then 
\[
\brak{F} = (-1)^{i+1} \alpha_i^d \brak{F'}.
\]
In particular, if $F= \Sigma$ and $d=0$, then $\brak{F} = (-1)^{i+1}$. 
\end{lemma}
\begin{proof}
    There is a natural bijection $\adm(F) \rar{\sim} \adm(F')$, denoted $c\mapsto c'$. We may assume $d=0$ by Lemma \ref{lem:removing dots sl3}. We will show that $\brak{F,c} = (-1)^{i+1} \brak{F', c'}$ for each $c\in \adm(F)$. As usual, we let $j,k$ denote the complementary colors, so that $\{i,j,k\} = \{0,1,2\}$.
    We have 
    \begin{align*}
        s(F,c) &= s(F',c') + (i+1),  & P(F,c) &= P(F',c'), \\
        Q(F,c) &= \pm (\alpha_i-\alpha_j)(\alpha_i-\alpha_k) 
        Q(F',c'), & \til{Q}(F,c) &= \pm (\alpha_i-\alpha_j)(\alpha_i-\alpha_k) 
        \til{Q}(F',c'),
    \end{align*}
    where the signs in the bottom two equations are equal. This implies $\brak{F,c} = (-1)^{i+1} \brak{F', c'}$ and completes the proof. 
\end{proof}

\begin{lemma} 
\label{lem:neck cutting plane}
The following neck-cutting relation holds, where on the left-hand side the blue interval is part of an innermost vertical edge. 
    \begin{center}
        \includestandalone{neck_cutting_plane}
    \end{center}
\end{lemma}
\begin{proof}
    Denote by $F$ and $F'$ the left-hand and right-hand side foams, respectively, so that the desired equation reads $\brak{F} = (-1)^{i+1}\brak{F'}$. Let $z\subset F\cap H$ be the vertical edge containing the depicted blue interval, and let $z_1, z_2 \subset F'\cap H$ be the two vertical edges resulting from surgery. We have  $\ell(z) = \ell(z_1) = \ell(z_2)$, and set $i= \ell(z)$.   There is an evident bijection $\adm(F) \xrightarrow{\sim} \adm(F')$ which we denote $c\mapsto c'$. We will show that $\brak{F,c} = (-1)^{i+1}\brak{F',c'}$ for each $c\in \adm(F)$. 
    
    We have 
      \begin{align*}
    s(F,c) &= s(F',c')-(i+1),  & P(F,c) & =  P(F', c'), \\ 
 Q(F',c') &= \pm  (\alpha_i - \alpha_j)(\alpha_i-\alpha_k) Q(F,c),  & \til{Q}(F',c') &=  \pm (\alpha_i - \alpha_j)(\alpha_i-\alpha_k)\til{Q}(F,c).
    \end{align*}
    The signs in the bottom two equations are equal. Putting this all together completes the proof. 
\end{proof}

\begin{lemma}
\label{lem:sliding H foam}
Let $F$ be the $H$-foam shown in \eqref{eq:sliding H foam} on the left. The light red indicates part of $H$, as usual, while the gray is a part of a facet of $F$. The $H$-foam $F'$ on the right is obtained from $F$ by moving part of the gray facet through $H$. The intersection of these foams with $H$ is drawn in blue. We have $\brak{F}= \brak{F'}$. 
\begin{equation}
\label{eq:sliding H foam}
\begin{aligned}
    \includegraphics[scale=.8]{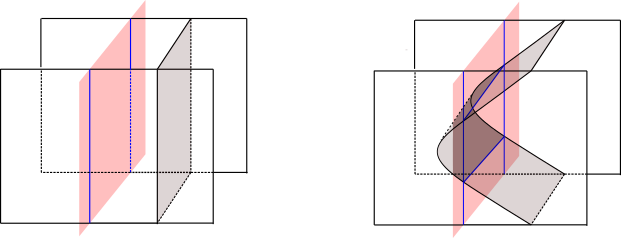}
    \end{aligned}
\end{equation}
\end{lemma}

\begin{proof}
    The underlying foams of $F$ and $F'$ are isotopic. There is a natural bijection $\adm(F)\rar{\sim} \adm(F')$, $c\mapsto c'$, shown in \eqref{eq:sliding H foam colors}.
Note that the two blue vertical intervals in the left side of \eqref{eq:sliding H foam} are necessarily oppositely oriented due to the orientation conventions for foams in Figure \ref{fig:facet orientation}, so their labels ($i$ and $j$ below, with $\{i,j\} = \{0,1\}$) are distinct.
\begin{figure}[htbp]
\begin{equation}
\label{eq:sliding H foam colors}
\begin{aligned}
\begin{tikzpicture}
            \node at (0,0)  {\includegraphics[scale=.8]{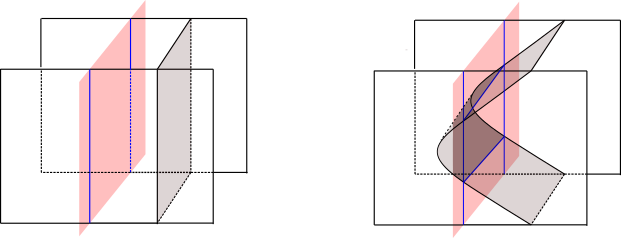}};    
\node at (-6,.5) {$i$};
\node at (-5,1.5) {$j$};
\node at (-2.7,1.5) {$2$};
\node at (-2,1.5) {$i$};
\node at (-2.25,.5) {$j$};
\begin{scope}[shift={(7.9,0)}]
\node at (-6,.5) {$i$};
\node at (-5,1.5) {$j$};
\node at (-3.1,1.5) {$2$};
\node at (-2,1.5) {$i$};
\node at (-2.25,.5) {$j$};
\end{scope}
   \end{tikzpicture}
   \end{aligned}
   \end{equation}
    \end{figure}
    
    We see that $
s(F,c) = s(F',c')$, $P(F,c) = P(F',c')$, and $Q(F,c) = Q(F',c')$.
    It remains to show that $\til{Q}(F,c) = \til{Q}(F',c')$ for each $c\in \adm(F)$. The parts of $F\cap H$ and $F'\cap H$ in the depicted regions are shown below.
    \[
\includestandalone{sliding_H_intersection}
    \]
    Notice that $F_{ab}(c)\cap H$ and $F'_{ab}(c')\cap H$ are isotopic in $H$ for any $0\leq a < b \leq 2$, so that $n_{ab}(F,c) = n_{ab}(F',c')$. For instance, $(i,2)$-bicolored lines on the right and left are  isotopic, where on the left the $(i,2)$-line reduces to the $i$-line as shown below.
    \[
    \includestandalone{sliding_H_intersection_lines}
    \]
    Likewise for $(j,2)$-lines and $(i,j)$-lines. 
\end{proof}

\begin{lemma}
The relation \eqref{eq:square intersecting H foam} holds.

\begin{equation}
\label{eq:square intersecting H foam}
    \begin{aligned}
        \includestandalone{square_intersecting_H_foam}
    \end{aligned}
\end{equation}

\end{lemma}
\begin{proof}
    Let $F$ denote the foam on the left-hand side.  Applying the ``square neck-cutting'' relation \cite[Equation (85)]{AK} away from $H$ yields $\brak{F} = -\brak{F_1} - \brak{F_2}$ for certain foams $F_1, F_2$. One of the two resulting summands, say $F_2$, evaluates to zero since it has no admissible colorings (see the proof of the $\Uface$ case of Lemma \ref{lem:U or Y} below). Lemma \ref{lem:sliding H foam} implies that $-\brak{F_1}$ is exactly the evaluation of the foam on the right-hand side.
\end{proof}

\subsection{State spaces}
\label{sec:sl3 state spaces}
Let $H_0 = [0,\infty) \times \{0\} \times \{0\} \subset \R^3$ be the non-negative part of the $x$-axis. Note that $H_0 = H\cap (\R^2\times \{0\})$. A \emph{platform web} is a web $w \subset \R^2 \times \{0\}$ which intersects $H_0$ generically in the interior of its edges. Note that we used the symbol $\Gamma$ earlier for a web, and we will reserve that notation for ``vertical webs,'' meaning webs in $H$ obtained as intersections with foams. We use symbols like $w, u, v$ for ``horizontal webs'' lying in the $xy$-plane.

Set $H_{[0,1]} := [0,\infty) \times \{0\} \times [0,1]$. An \emph{$H$-ladder web with boundary} is an $\SL(3)$ web $\Gamma \subset H_{[0,1]}$ whose underlying $1$-dimensional CW complex is obtained by adding horizontal intervals in the interior of $H_{[0,1]}$ to some number of disjoint properly embedded arcs in $H_{[0,1]}$ with no local maxima or minima. Note that each such arc is one of the types shown in \eqref{eq:three types of arcs}.

Edges of $\Gamma$ are oriented, as usual in $\SL(3)$ webs, with each vertex an \emph{in} or an \emph{out} vertex. We will often omit orientations, as we did in the above pictures. Each edge in $\Gamma$ is either vertical or horizontal and inherits a coloring by an element of $\{0,1,2\}$ according to the rules in Definition \ref{def:special sl3 coloring}.

We consider \emph{$H$-foams with boundary}, which are $\SL(3)$ foams embedded in $\R^2\times [0,1]$ that have boundary in $\R^2\times \{0,1\}$ and intersect $H_{[0,1]}$ in an $H$-ladder web with boundary. We view such a foam $F$ as a cobordism from the platform web $w_0 = F\cap (\R^2\times\{0\})$ to the platform web $w_1 = F\cap (\R^2\times \{1\})$, and we will often write \emph{foam cobordism} rather than \emph{$H$-foam with boundary}. A \emph{closed foam} is a foam cobordism from $\varnothing$ to $\varnothing$. We may naturally view it as an $H$-foam by extending the top and bottom boundary rays of $H_{[0,1]}$. We will not distinguish between $H$-foams and foam cobordisms $\varnothing \to \varnothing$.

Let $\Hfoam$ denote the category of foam cobordisms. Define the degree $\deg(F)$ of a foam cobordism $F$ to be 
\begin{align}
    \label{eq:degree of H foam}
    \begin{aligned}
    \deg(F^{un}) &=  2(d(F)- \chi(F) ) + \chi(\partial F),\\ 
    \deg(F) &= \deg(F^{un}) + 2p(F),
    \end{aligned}
\end{align}
where $\deg(F^{un})$ is the degree of the underlying foam as in \cite[Section 3.3]{Khsl3}, $d(F)$ is the number of dots on $F$, and $p(F) = \vert F \cap ( \{0\}\times \{0\} \times [0,1] )\vert$ is the number of intersection points of $F$ with the vertical boundary component of $H_{[0,1]}$. 

\begin{lemma}
    If $F: w_0 \to w_1$ and $G:w_1\to w_2$ are foam cobordisms, then
    \[
\deg(GF) =\deg(G) +\deg(F).
    \]
    Moreover, if $F$ is a closed foam, then $\deg(F) = \deg(\brak{F})$. 
\end{lemma}
\begin{proof}
    Additivity under composition follows from $\deg(F^{un})$ and $p(F)$
    each being additive under composition. For the second statement, we have 
    \[
    \deg\left(\dfrac{P(F,c)}{Q(F,c)}\right) = \deg(F^{un})
    \] 
    for each $c\in \adm(F)$. 
    Every $p\in F \cap ( \{0\}\times \{0\} \times [0,1] )$ is in exactly two bicolored surfaces, contributing $4$ to the degree. But each component of $F_{ij}(c)\cap H$ has two boundary points, so the total contribution is $2p(F)$. 
\end{proof}

If $w$ is a platform web, then a \emph{foam with boundary $w$} is a foam cobordism $\varnothing \to w$. 
Denote by $\Fr(w)$ the free $R_\alpha$-module generated by all foams with boundary $w$. Define the bilinear pairing 
\[
\brak{-,-} : \Fr(w) \times \Fr(w) \to R_\alpha
\]
by $\brak{F,G} = \brak{\b{F}G}$, where $\b{F}$ is the foam obtained by reflecting $F$ through $\R^2\times \{0\}$ and reversing orientations, and $\overline{F}G$ is the closed foam obtained by gluing $\b{F}$ and $G$ along their common boundary $w$. Note that this pairing is symmetric.

The \emph{state space} of $w$, denoted $\brak{w}$, is the quotient of $\Fr(w)$ by the kernel 
\[
\ker(\brak{-,-}):= \{ x\in \Fr(w) \mid \brak{y,x} =0 \text{ for all } y\in \Fr(w)\}
\]
of $\brak{-,-}$. For an $H$-foam $F$ with boundary $w$, let $[F] \in \brak{w}$ denote its equivalence class in the state space. This construction assembles into a functor
\begin{equation}
    \label{eq:foam functor}
    \brak{-}: \Hfoam \to R_\alpha \gmod,
\end{equation}
where $R_\alpha \gmod$ is the category of $\Z$-graded $R_\alpha$-modules. 
In the remainder of this subsection, we develop methods to determine the state space $\brak{w}$, culminating in Theorem \ref{thm:determining the state space}. We will often omit orientations of webs to simplify the pictures. 

\begin{lemma}
\label{lem:sl3 web relations}
     The usual categorified $\SL(3)$ web relations hold for regions that are disjoint from $H_0$: 
   \[
   \brak{
        \begin{tikzpicture}[baseline={([yshift=-.5ex]current bounding box.center)}]
\draw (0,0) circle  (.3);
\draw[-{Stealth[scale=1]}] (0,.3) -- (-.1,.3);
\end{tikzpicture}
}
\cong 
\brak{\varnothing}\{2\} \oplus \brak{\varnothing} \oplus \brak{\varnothing}\{-2\}
    \]
    \[
    \brak{
\begin{tikzpicture}[baseline={([yshift=-.5ex]current bounding box.center)}]

\draw (-1,0) -- (-.4,0);
\draw (.4,0) -- (1,0);
\draw (0,0) ellipse (.4 and .3);
\draw[-{Stealth[scale=1]}] (0,.3) -- (-.1,.3);
\draw[-{Stealth[scale=1]}] (0,-.3) -- (-.1,-.3);

\draw[-{Stealth[scale=1]}] (-.7,0) -- (-.6,0);
\draw[-{Stealth[scale=1]}] (.65,0) -- (.75,0);
\end{tikzpicture}
}
\cong
\brak{
\begin{tikzpicture}[baseline={([yshift=-.5ex]current bounding box.center)}]
\draw (-.7,0) -- (.7,0);

\draw[-{Stealth[scale=1]}] (0,0) -- (.1,0);
\end{tikzpicture}
}
\{1\}
\oplus
\brak{
\begin{tikzpicture}[baseline={([yshift=-.5ex]current bounding box.center)}]
\draw (-.7,0) -- (.7,0);
\draw[-{Stealth[scale=1]}] (0,0) -- (.1,0);
\end{tikzpicture}
}
\{-1\}
    \]
    \[
    \brak{
    \begin{tikzpicture}[scale=.8,baseline={([yshift=-.5ex]current bounding box.center)}]
\draw (-.3,.3) -- (.3,.3) -- (.3,-.3) -- (-.3,-.3) -- (-.3,.3);

\draw (-.7,.7) -- (-.3,.3);
\draw (.7,.7) -- (.3,.3);
\draw (.7,-.7) -- (.3,-.3);
\draw (-.7,-.7) -- (-.3,-.3);
\draw[-{Stealth[scale=1]}] (0,.3) -- (-.1,.3);
\draw[-{Stealth[scale=1]}] (0,-.3) -- (.1,-.3);

\draw[-{Stealth[scale=1]}] (-.3,0) -- (-.3,.1);
\draw[-{Stealth[scale=1]}] (.3,0) -- (.3,-.1);

\draw[-{Stealth[scale=1]}] (-.5,.5) -- (-.4,.4);

\draw[-{Stealth[scale=1]}] (-.5,-.5) -- (-.6,-.6);

\draw[-{Stealth[scale=1]}] (.5,.5) -- (.6,.6);

\draw[-{Stealth[scale=1]}] (.5,-.5) -- (.4,-.4);
\end{tikzpicture}
}
\cong
\brak{
\begin{tikzpicture}[scale=.8,baseline={([yshift=-.5ex]current bounding box.center)}]
\draw (-.7,.7) .. controls (-.2,0) .. (-.7,-.7);
\draw (.7,.7) .. controls (.2,0) .. (.7,-.7);

\draw[-{Stealth[scale=1]}] (-.328,0) -- (-.328,-.1);

\draw[-{Stealth[scale=1]}] (.328,0) -- (.328,.1);
\end{tikzpicture}
}
\oplus
\brak{
\begin{tikzpicture}[scale=.8,baseline={([yshift=-.5ex]current bounding box.center)}]
\draw (-.7,.7) .. controls (0,.2) .. (.7,.7);
\draw (-.7,-.7) .. controls (0,-.2) .. (.7,-.7);

\draw[-{Stealth[scale=1]}] (0,-.328) -- (-.1,-.328);

\draw[-{Stealth[scale=1]}] (0,.328) -- (.1,.328);
\end{tikzpicture}
}
\]
where $\{k\}$ denotes an upward grading shift by $k$. Each isomorphism and its inverse is induced by a matrix of foams.
\end{lemma}

\begin{proof}
  These follow from the relations in Lemma \ref{lem:usual sl3 relations} as in  Propositions 7, 8, and 9 of \cite{Khsl3}.
\end{proof}

\begin{lemma}
\label{lem:removing circle intersecting once}
    Suppose that $w$ contains an innermost loop $z$ that intersects $H_0$ exactly once. Let $w' = w \setminus z$ be obtained by deleting $z$. Then there is a canonical isomorphism of state spaces $\brak{w} \cong \brak{w'}$ given by natural foam cobordisms between them. 
    \[
\brak{
\begin{tikzpicture}
[scale=.8,x=8mm,y=8mm,baseline={([yshift=-.5ex]current bounding box.center)}]
\draw[very thick, red]  (0,0) -- (1,0);
\draw (0,0) circle [radius=.5];
\end{tikzpicture}
}
\cong 
\brak{
\begin{tikzpicture}
[scale=.8,x=8mm,y=8mm,baseline={([yshift=-.5ex]current bounding box.center)}]
\draw[white] (0,0) circle [radius=.5];
\draw[very thick, red]  (0,0) -- (1,0);
\end{tikzpicture}
}
    \]
\end{lemma}

\begin{proof}
    Let $F: w' \to w$ and $G: w\to w'$ denote the cobordisms that are a cup and cap, respectively, on $z$ intersecting $H$ in one arc and the identity cobordism elsewhere. Let $i\in \{0,1\}$ be the color of the arc that is the intersection of the cap or cup with $H$, shown below ($i$ is determined by the orientation of $z$).
    \begin{center}
        \includestandalone{cup_and_cap_plane}
    \end{center}
    It follows from Lemmas \ref{lem:sphere plane} and \ref{lem:neck cutting plane} that $\brak{F} : \brak{w'} \to \brak{w}$ and $(-1)^{i+1} \brak{G}: \brak{w} \to \brak{w'}$ are mutually inverse isomorphisms. 
\end{proof}

\begin{figure}
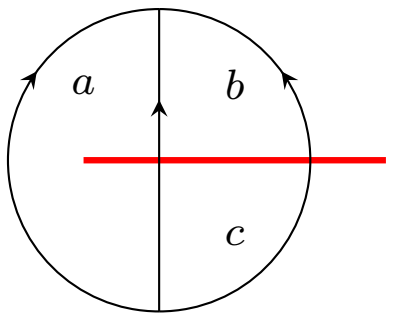

    \centering
    \includestandalone{regions_ex}
    \caption{This web has two faces, $a$ and $b\cup c$, and two partial faces, $b$ and $c$.}
    \label{fig:regions ex}
\end{figure}

\begin{definition}
\label{def:regions}
    A \emph{face} of a web $w \subset \R^2$ is a bounded connected component of $\R^2\setminus w$. If the boundary of a face $R$ of $w$ intersects $H_0$ in at least two points, then we call a connected component of $R\setminus H_0$ a \emph{partial face}. See Figure \ref{fig:regions ex}.  

    We call a partial face a $\Uface$, $\Yface$, or $\Hface$, if exactly one of its sides lies on $H_0$ and it has two, three, or four sides, respectively, as shown in \eqref{eq:UYH faces}.
\begin{equation}
    \label{eq:UYH faces}
    \begin{aligned}
        \includestandalone{UYH_faces}
    \end{aligned}
\end{equation}
For example, the web in Figure \ref{fig:regions ex} has two $\Yface$ partial faces, labeled by $b$ and $c$. We will often omit orientations of edges of $w$. 
    
\end{definition}

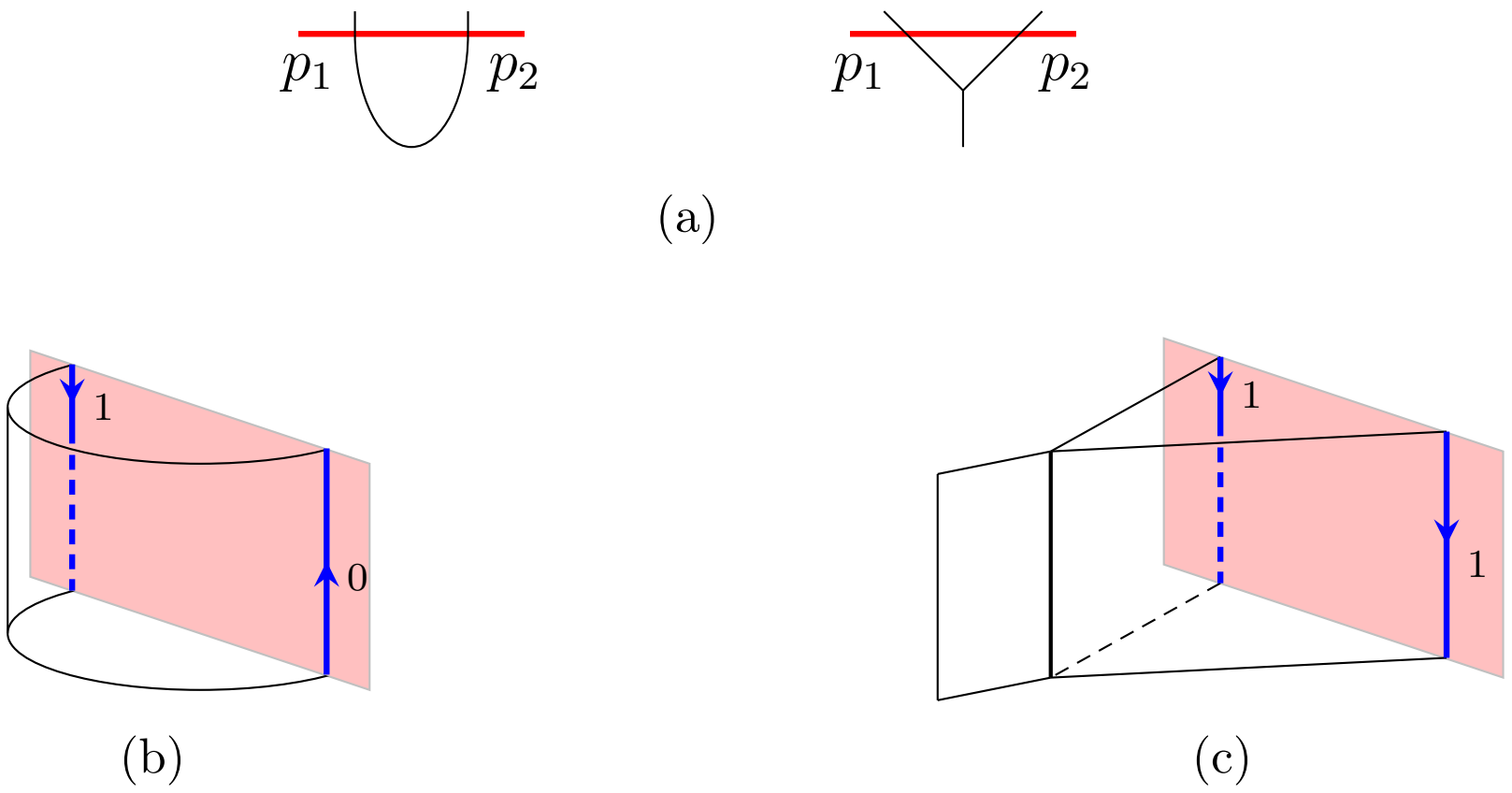
\begin{figure}
\centering 
\subcaptionbox{\label{fig:intersection of face with H_0}} [1 \linewidth]
{
 \begin{center}
    \begin{tikzpicture}[scale=.8]
\draw[very thick, red]  (0,0) -- (2,0);
\draw (.5,0) arc (180:360:.5 and 1);
\draw (.5,0) --++ (0,.2);
\draw (1.5,0) --++ (0,.2);

\node[below left] at (.5,0) {$p_1$};
\node[below right] at (1.5,0) {$p_2$};

\end{tikzpicture}
\hskip4em
 \begin{tikzpicture}[scale=.8]
\draw[very thick, red]  (0,0) -- (2,0);
\draw (1,-.5) --++ (-.7,.7);
\draw (1,-.5) --++ (.7,.7);
\draw (1,-.5) --++ (0,-.5);

\node[below left] at (.5,0) {$p_1$};
\node[below right] at (1.5,0) {$p_2$};
\end{tikzpicture}
    \end{center}
    }
    \vskip1em
\subcaptionbox{\label{fig:U face orientations}}[.45\linewidth]
{\includestandalone{Uface_foam}
}
\subcaptionbox{\label{fig:Y face orientations}}[.45\linewidth]
{\includestandalone{Yface_foam}
}
\caption{Schematics for the proof of Lemma \ref{lem:U or Y}. }
\label{fig:proof of U or Y}
\end{figure}

\begin{lemma}
\label{lem:U or Y}
    If some partial face of $w$ is a $\Uface$ or $\Yface$, then $\brak{w} =0$.
\[
\brak{
    \begin{tikzpicture}
[scale=.8,x=8mm,y=8mm,baseline={([yshift=-.5ex]current bounding box.center)}]
\draw[very thick, red]  (0,0) -- (2,0);
\draw (.5,0) arc (180:360:.5 and 1);
\draw (.5,0) --++ (0,.2);
\draw (1.5,0) --++ (0,.2);
\end{tikzpicture}
}
=
\brak{
    \begin{tikzpicture}
[scale=.8,x=8mm,y=8mm,baseline={([yshift=-.5ex]current bounding box.center)}]
\draw[very thick, red]  (0,0) -- (2,0);
\draw (1,-.5) --++ (-.7,.7);
\draw (1,-.5) --++ (.7,.7);
\draw (1,-.5) --++ (0,-.5);
\end{tikzpicture}
}
=
0
\]
\end{lemma}
\begin{proof}
    The key point is that the labeling and orientation conventions imply that $\b{G}F$ has no admissible colorings, for any basis elements $F, G\in \Fr(w)$. 
    
     In each case, let $p_1, p_2$ denote the two intersection points of $w$ with $H_0$ as shown in Figure \ref{fig:intersection of face with H_0}.
    For a $\Uface$ partial face, note that in any basis foam $F\in \Fr(w)$, the points $p_1$ and $p_2$ lie in distinct vertical edges $e_1$ and $e_2$ in $F\cap H$ by the ladder condition on $F\cap H$. Then $e_1$ and $e_2$ are oppositely oriented, which implies that $\ell(e_1) \neq \ell(e_2)$; see Figure \ref{fig:U face orientations} (if the orientations are opposite those shown in Figure \ref{fig:U face orientations} then the labels $0,1$ are swapped). Therefore, for any basis foam $G\in \Fr(w)$, $\b{G}F$ has no admissible colorings, showing that $F$ is zero in $\brak{w}$.

    The $\Yface$ partial face case is similar. In any basis foam $F\in \Fr(w)$, the two edges in $F\cap H$ containing the boundary points $p_1,p_2$ of the $\Yface$ partial face have the same orientation. This implies that $\ell(e_1) = \ell(e_2)$, contradicting the admissible coloring condition on the 3 facets of $F$ containing the 3 edges of the web $w$ near its vertex adjacent to $p_1,p_2$; see Figure \ref{fig:Y face orientations} (for the opposite orientations, both labels are $0$). Therefore, $\b{G}F$ has no admissible colorings for any $G\in \Fr(w)$, so $F$ is zero in $\brak{w}$.  
\end{proof}

\begin{lemma}
    \label{lem:sliding H}
    Suppose $w'$ is obtained from $w$ by sliding an $\Hface$ partial face across $H_0$, as shown below.
    \[
\includestandalone{sliding_H}
    \]
    Then there is a canonical isomorphism of state spaces $\brak{w} \cong \brak{w'}$ given by natural foam cobordisms between them. 
\end{lemma}

\begin{proof}
    There are evident isotopies from $w$ to $w'$ and from $w'$ to $w$ supported in the depicted region. Let $F:w\to w'$ and $G:w'\to w$ be the cobordisms traced out by these isotopies. It follows from Lemma \ref{lem:sliding H foam} that $\brak{F} :\brak{w} \to \brak{w'}$ and $\brak{G} :\brak{w'} \to \brak{w}$ are mutually inverse isomorphisms. 
\end{proof}

\begin{corollary}
\label{cor:remove platform square}
    There is an isomorphism of state spaces 
    \[
\brak{
    \begin{tikzpicture}
[scale=.8,x=8mm,y=8mm,baseline={([yshift=-.5ex]current bounding box.center)}]
\draw[very thick, red]  (0,0) -- (2,0);
\draw (.5,-1) -- (.5,1);
\draw (1.5,-1) -- (1.5,1);
\draw (.5,-.75) -- (1.5,-.75);
\draw (.5,.75) -- (1.5,.75);
\end{tikzpicture}
}
\cong
\brak{
    \begin{tikzpicture}
[scale=.8,x=8mm,y=8mm,baseline={([yshift=-.5ex]current bounding box.center)}]
\draw[very thick, red]  (0,0) -- (2,0);
\draw (.5,-1) -- (.5,1);
\draw (1.5,-1) -- (1.5,1);

\end{tikzpicture}
}.
\]
\end{corollary}

\begin{proof}
\[
        \brak{
    \begin{tikzpicture}
[scale=.8,x=8mm,y=8mm,baseline={([yshift=-.5ex]current bounding box.center)}]
\draw[very thick, red]  (0,0) -- (2,0);
\draw (.5,-1) -- (.5,1);
\draw (1.5,-1) -- (1.5,1);
\draw (.5,-.75) -- (1.5,-.75);
\draw (.5,.75) -- (1.5,.75);
\end{tikzpicture}
}
\cong
\brak{
    \begin{tikzpicture}
[scale=.8,x=8mm,y=8mm,baseline={([yshift=-.5ex]current bounding box.center)}]
\draw[very thick, red]  (0,0) -- (2,0);
\draw (.5,-1) -- (.5,1);
\draw (1.5,-1) -- (1.5,1);
\draw (.5,.25) -- (1.5,.25);
\draw (.5,.75) -- (1.5,.75);
\end{tikzpicture}
}
\cong
\brak{
    \begin{tikzpicture}
[scale=.8,x=8mm,y=8mm,baseline={([yshift=-.5ex]current bounding box.center)}]
\draw[very thick, red]  (0,0) -- (2,0);
\draw (1.5,1) -- (1.5,-1);
\draw (.5,1) -- (.5,-1);
\end{tikzpicture}
}
\oplus
\brak{
    \begin{tikzpicture}
[scale=.8,x=8mm,y=8mm,baseline={([yshift=-.5ex]current bounding box.center)}]
\draw[very thick, red]  (0,0) -- (2,0);
\draw (1.5,1) arc (0:-180:.5 and .25);
\draw (1.5,0) arc (0:180:.5 and .25);
\draw (1.5,0) -- (1.5,-1);
\draw (.5,0) -- (.5,-1);
\end{tikzpicture}
}
\cong
\brak{
    \begin{tikzpicture}
[scale=.8,x=8mm,y=8mm,baseline={([yshift=-.5ex]current bounding box.center)}]
\draw[very thick, red]  (0,0) -- (2,0);
\draw (1.5,1) -- (1.5,-1);
\draw (.5,1) -- (.5,-1);
\end{tikzpicture}
}
\]
The first isomorphism is due to Lemma \ref{lem:sliding H}, the second is due to Lemma \ref{lem:sl3 web relations}, and the third is due to Lemma \ref{lem:U or Y}.
\end{proof}

\begin{remark}
    \label{rem:removing platform square}
    It is straightforward to see that the isomorphism in the proof of Corollary \ref{cor:remove platform square} is induced by the foam
  \begin{center}
      \includestandalone{removing_platform_square_foam}
  \end{center}
Its inverse is induced by $-\b{F}$, where $\b{F}$ is the reflection of $F$ through a horizontal plane.

\end{remark}

We will soon show in Theorem \ref{thm:determining the state space} that the state space can be recursively computed using the above results. We first show two examples.

\begin{example}
  Consider the web $w$ shown in \eqref{eq:web ex}. We can simplify the left square and then use Lemma \ref{lem:U or Y} to obtain $\brak{w} \cong \brak{w'}$, where $w'$ consists of two circles, each intersecting $H_0$ exactly once. Then $\brak{w}\cong R_\alpha$ by Lemma \ref{lem:removing circle intersecting once}.
  \begin{equation}
  \label{eq:web ex}
    \begin{aligned}
        \includestandalone{web_ex}
    \end{aligned}
\end{equation}
\end{example}

\begin{example}
    Consider the web $w$ shown in \eqref{eq:web ex2}. Unlike the previous example,  here none of the simplifications in Lemma \ref{lem:sl3 web relations} can be applied. We can apply Lemma \ref{lem:sliding H} to move the highlighted thick green edge to the other side of the platform. Then we apply the square relation in Lemma \ref{lem:sl3 web relations} and  conclude that $\brak{w} = 0$ since both resulting direct summands are trivial by Lemma \ref{lem:U or Y}. 

    \begin{equation}
    \label{eq:web ex2}
    \begin{aligned}
        \includestandalone{hexagon_ex}
    \end{aligned}
\end{equation}
\end{example}

\begin{theorem}
\label{thm:determining the state space}
    For any platform web $w$, the state space $\brak{w}$ is a free graded $R_\alpha$-module. Its graded rank can be recursively computed using Lemmas \ref{lem:sl3 web relations}, \ref{lem:removing circle intersecting once}, \ref{lem:U or Y}, and \ref{lem:sliding H}. 
\end{theorem}

\begin{proof}
   We induct on the number of vertices of $w$. We may assume that $w$ is connected, since we can apply the below argument to an innermost connected component. If $w$ is a circle then $w$ intersects $H_0$ in $0$, $1$, or $\geq 2$ points, in which case we are done by Lemmas \ref{lem:sl3 web relations}, \ref{lem:removing circle intersecting once}, and \ref{lem:U or Y}, respectively. Suppose then that $w$ is not a loop. By \cite[Lemma 3.21]{AK}, at least two faces of $w$ are each either a bigon or a square. At least one of these faces $R$ does not contain the boundary point $(0,0)$ of $H_0$. If $R$ is disjoint from $H_0$ then we are done by induction and Lemma \ref{lem:sl3 web relations}. Suppose then that $R$  intersects $H_0$, and consider possibilities for how $H_0$ divides $R$ into partial faces. If $R$ is a bigon then $\brak{w}=0$ by Lemma \ref{lem:U or Y}. Finally, if $R$ is a square then either $\brak{w}=0$ by Lemma \ref{lem:U or Y}, or otherwise we can apply Lemma \ref{lem:sliding H} (potentially several times) to slide $R$ off of $H_0$ and then reduce using Lemma \ref{lem:sl3 web relations}. 
\end{proof}
 
 The graded rank $\grank(\brak{w})\in \Z_+[q,q^{-1}]$ is a polynomial invariant of platform $\SL(3)$ webs that generically intersect the distinguished red line $H_0$. The invariant satisfies the Kuperberg skein relations for $\SL(3)$ webs away from the line (with the conventions in \cite[Section 2]{Khsl3}), the $\Hface$-sliding invariance (Lemma \ref{lem:sliding H}), the vanishing relations (Lemma \ref{lem:U or Y}) and the invariance under addition of an innermost circle intersecting $H_0$ once (Lemma \ref{lem:removing circle intersecting once}). Let $\cut(w)$ be the web given by cutting $w$ along the red line and viewing it as a web from a clasp projector to itself~\cite{Kup-spiders}. The web $\cut(w)$ defines an $\SL(3)$ intertwiner $I(w)$ from the irreducible representation $V_{\lambda}$ to itself. Here,  $\lambda=n_1 \omega_1+n_2\omega_2$ is the highest weight, with $\omega_1,\omega_2$ the fundamental weights for $\SL(3)$ and $n_1,n_2$ the numbers of pluses and minuses in the intersection sequence for $w\cap H_0$.  

 \begin{proposition}
\label{prop:cut open web}
     We have 
     \[
     I(w) = \grank(\brak{w})\id_{V_{\lambda}}.
     \]
That is, the graded rank is the multiple of the identity intertwiner for $V_{\lambda}$ which gives the intertwiner $I(w)$.
 \end{proposition}

Given a platform web $w$, each $p\in w\cap H_0$ is marked $+$ or $-$ depending on orientations:
\[
\begin{tikzpicture}[decoration={
    markings,
    mark=at position 0.8 with {\arrow{stealth}}}
    ] 
    \draw[very thick, red]  (0,0) -- (2,0);
    \draw[postaction ={decorate}] (1,-.5) -- (1,.5); 
    \node[above right]  at (1,0) {$+$};

    \begin{scope}[shift={(4,0)}]
          \draw[very thick, red]  (0,0) -- (2,0);
    \draw[postaction ={decorate}] (1,.5) -- (1,-.5); 
    \node[above right]  at (1,0) {$-$};
    \end{scope}
\end{tikzpicture}
\]
Color $p\in w\cap H_0$ by $0$ (resp. $1$) if $p$ is marked $+$ (resp. $-$).
By a \emph{Tait coloring of $w$}, we mean an edge coloring by elements of $\{0,1,2\}$ such that 
\begin{itemize}
    \item all three colors appear at each trivalent vertex of $w$, and
    \item if $p\in w\cap H_0$, then the color of the edge containing $p$ agrees with the color of $p$ as defined above.
\end{itemize} 
The following is a straightforward consequence of Theorem \ref{thm:determining the state space}.

\begin{proposition}
    The decategorified invariant at $q=1$, $\mathsf{rank}(\brak{w})$, is the number of Tait colorings of $w$.  
\end{proposition}

A \emph{cut path} for a platform web $w$ is a smoothly and properly embedded interval $\mu \subset \R^2$ satisfying
\begin{itemize}
    \item one endpoint of $\mu$ is the origin (the endpoint of $H_0$),
    \item the other endpoint of $\mu$ is on $H_0$ to the right of all points of $w\cap H_0$,
    \item $\mu$ is otherwise disjoint from $H_0$, and
    \item $\mu$ intersects $w$ transversely in the interior of the edges of $w$.
\end{itemize} 
An example, drawn in dashed green, is shown in \eqref{eq:cut path ex closed web}.
\begin{equation}
    \label{eq:cut path ex closed web}
    \begin{aligned}
        \includestandalone{hexagon_ex_cut_path}
    \end{aligned}
\end{equation}

\begin{lemma}
    \label{lem:convex always pairs to zero}
    Let $w$ be a platform web intersecting $H_0$ in $n$ points. If there is a cut path which intersects $w$ in fewer than $n$ points, then $\brak{w}=0$.
\end{lemma}

\begin{proof}
    This follows from Proposition \ref{prop:cut open web} and results of~\cite{Kup-spiders}, since $I(w) = 0$ in this case. 
\end{proof}

\subsection{Binary \texorpdfstring{$H$}{H}-foams}

\begin{figure}
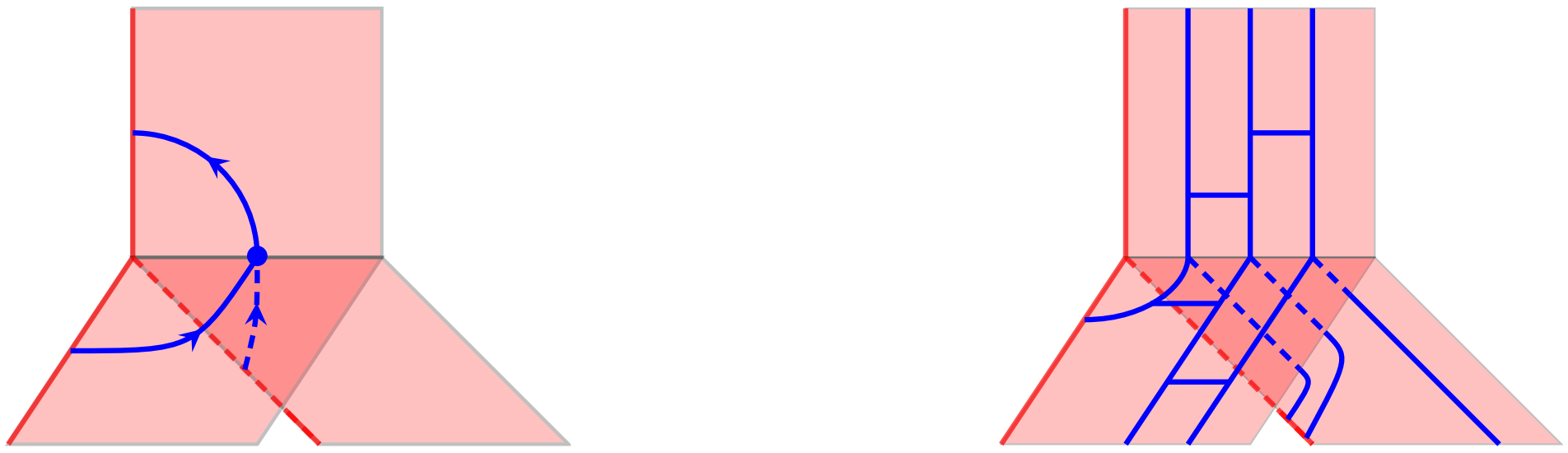

    \centering
    \includestandalone{trivalent_intersection}
    \hskip8em
     \includestandalone{trivalent_intersection2}
    \caption{Some examples of how a binary $H$-foam can intersect an $H$-configuration (we omit orientations in the right figure).}
    \label{fig:trivalent intersection}
\end{figure}

Recall the notions of binary shapes from Section \ref{sec:generalized intersections}. For $T$ a binary shape, we consider foams intersecting $H(T)$ with the requirement that $F\cap H(p)$ is an $H$-ladder web in $H(p)$, for each flow $p$ on $T$. For every internal vertex $v$ of $T$, we require that $F$ intersects the ray $H(v)$ transversely, in the interior of $H(v)$ and away from the seams of $F$. In this case, we say $F$ is a binary $H$-foam (which includes  $T$ as part of its data). See Figure \ref{fig:trivalent intersection} for some examples of how $F$ can intersect $H(T)$.

We view $F\cap H(T)$ as an oriented graph ($1$-dimensional CW complex), possibly with several connected components. Note that there are two types of trivalent vertices in $F\cap H(T)$. The first type consists of vertices which lie in the interior of some half-strip, arising from the intersection of a seam of $F$ with $H(T)$. The second type consists of vertices lying on some ray $H(v)$ for an internal vertex $v$ of $T$; we call these \emph{merge points}, and one is shown in the left picture in Figure \ref{fig:trivalent intersection} as a thick blue dot ${\color{blue} \bullet}$.  The rules in Definition \ref{def:special sl3 coloring} extend to give a color  $\ell(e)\in \{0,1,2\}$ for each edge $e$ of $F\cap H(T)$. Note that the three edges incident to a merge point have the same color.  See \eqref{eq:trivalent intersection labels ex} for an example.
\begin{equation}
    \label{eq:trivalent intersection labels ex}
    \begin{aligned}
        \includestandalone{trivalent_intersection_labels_ex}
    \end{aligned}
\end{equation}

The degree of $(F,T)$ is defined to be
\begin{equation}
    \label{eq:degree of generalized foam}
    \deg(F,T) = \deg(F^{un}) + 2(p(F,T) - m(F,T))
\end{equation}
where $\deg(F^{un})$ is the degree of the underlying foam as in \eqref{eq:degree of H foam}, $p(F,T) = \vert F\cap (\{0\} \times T)\vert$ is the number of boundary points of $F\cap H(T)$ which are on the vertical boundary of $H(T)$, and $m(F,T)$ is the number of merge points.

An admissible coloring of a binary $H$-foam $(F,T)$ is a coloring $c$ of the underlying foam of $F$ such that for each edge $e$ in $F\cap H(T)$, the color $c(f)$ of the facet containing $e$ equals the color $\ell(e)$ as discussed above. Let $\adm(F,T)$ denote the set of admissible colorings of $(F,T)$. 

For $0\leq i < j \leq 2$, let $F_{ij}(c)$ be the union of facets colored $i$ or $j$ as before, and define  
\[
n_{ij}((F,T),c)
\]
to be the number of connected components of $F_{ij}(c) \cap H(T)$. Define the evaluation
\[
\brak{(F,T)}:=\sum_{c\in \adm(F,T)} \brak{(F,T),c},
\]
where $\brak{(F,T),c}$ is defined exactly as in \eqref{eq:coloring evaluation}. If the tree $T$ is just a vertical edge, then $H(T) = H$, the defect half-plane as defined earlier, and 
\[
\brak{(F,T)} =\brak{F}.
\]

\begin{example}
  Let $F$ be a 2-sphere with $F\cap H(T)$ consisting of a single component with one merge point and three edges adjacent to it, as shown below. 
  \begin{center}
\includestandalone{sphere_trivalent_intersection} 
  \end{center}
 Each of the three edges of $F\cap H(T)$ is labeled $0$, and $\adm(F,T)$ consists of a single coloring $c$ with $c(F) = 0$. We have $n_{01}((F,T),c) = n_{02}((F,T),c) = 1$ and $n_{12}((F,T),c) = 0$, so
  \[
\brak{(F,T)} = \brak{(F,T),c} = (-1) \dfrac{(\alpha_0-\alpha_1)(\alpha_0-\alpha_2)}{(\alpha_0-\alpha_1)(\alpha_0-\alpha_2)} = -1.
  \]
\end{example}

\begin{proposition}
\label{prop:generalized sl3 eval is polynomial}
    For a closed binary $H$-foam $(F,T)$, its evaluation $\brak{(F,T)}\in R_\alpha$. 
\end{proposition}
\begin{proof}
    The argument is analogous to the proof of Proposition \ref{prop:sl3 eval is polynomial}. 
\end{proof}

We also consider foams with boundary. If $w\subset \R^2$ is a platform web, a \emph{binary $H$-foam with boundary $w$} consists of a downward binary shape $T\in \mathcal{B}$ together with a foam $F$ with $\partial F = w$ and such that $F\cap H(T)$ is in good position as above, in the sense that $F\cap H(p)$ is an $H$-ladder web with boundary for every flow $p$ on $T$. We may also refer to $(F,T)$ as a \emph{binary foam cobordism} or simply \emph{foam cobordism}.

Let $\Fr'(w)$ be the free $R_\alpha$-module generated by all binary foam cobordisms with boundary $w$. Let $\brak{w}'$ denote the quotient of $\Fr'(w)$ by the kernel of the symmetric bilinear pairing $\brak{-,-}'$ given by 
\[
\brak{(F_1,T_1),(F_2, T_2)}' = \brak{(\b{F_2} F_1, \b{T_2} T_1)}.
\]
For a binary foam cobordism $(F,T) : \varnothing \to w$, let $[F,T] \in \brak{w}'$ denote its equivalence class. The degree \eqref{eq:degree of generalized foam} descends to a grading on $\brak{w}'$. It is straightforward to verify that if $(F_1, T_1), (F_2, T_2) : \varnothing \to w$ are binary $H$-foam cobordisms, then
\begin{equation}
    \begin{aligned}
        \deg(\b{F_2} F_1, \b{T_2} T_1) &= \deg(F_1, T_1) + \deg(F_2, T_2), \ 
        \deg(F,T) = \deg(\brak{(F,T)}),
    \end{aligned}
\end{equation}
where in the second equation $(F,T)$ is a closed binary $H$-foam. 
As before, we obtain a functor 
\begin{equation}
    \label{eq:generalized foam functor}
    \brak{-}': \Hfoam \to R_\alpha \gmod.
\end{equation}
The results of Section \ref{sec:ladder webs and foams} and Section \ref{sec:sl3 state spaces} hold for the generalized functor $\brak{-}'$. 
We show in Theorem \ref{thm:two functors agree} that the two functors are isomorphic, but the additional flexibility of binary $H$-foams will be needed to define our algebras and bimodules.

By analogy with Definition \ref{def:simple}, we say a binary $H$-foam $(F,T)$ is \emph{simple} if each component of $F\cap H(T)$ lies entirely in the top half-strip $H(e_0)$ of $H(T)$ and is an arc of the form shown in the left-most picture in \eqref{eq:three types of arcs}.
 We will show that, in the state space, any binary $H$-foam can be represented by a linear combination of simple foams. The shifted dot decoration $\circled{i} = \bullet - \alpha_i$ for $i=0,1,2$ is as in \eqref{eq:shifted dot}.

\begin{lemma}
\label{lem:sliding off of H}
    The relations \eqref{eq:sliding arc off plane}, \eqref{eq:sliding fork off plane}, \eqref{eq:sliding H off plane}, and \eqref{eq:sliding H through merge} hold for the evaluation $\brak{-}$ of closed binary $H$-foams. In \eqref{eq:sliding arc off plane},  $\{i,j,k\} = \{0,1,2\}$.
\begin{equation}
    \label{eq:sliding arc off plane}
    \begin{aligned}
    \includestandalone{innermost_arc}
    \end{aligned}
\end{equation}

    \begin{equation}
    \label{eq:sliding fork off plane}
        \begin{aligned}
        \includestandalone{sliding_fork_off_plane}
        \end{aligned}
    \end{equation}

     \begin{equation}
    \label{eq:sliding H off plane}
        \begin{aligned}
        \includestandalone{sliding_H_off_plane}
        \end{aligned}
    \end{equation}

    \begin{equation}
        \label{eq:sliding H through merge}
        \begin{aligned}
            \includestandalone{sliding_H_through_merge}
        \end{aligned}
    \end{equation}
\end{lemma}

\begin{remark}
\label{rmk:sliding fork shorthand sl3}
We use the same shorthand in relation \eqref{eq:sliding fork off plane} as we did in relation \eqref{eq:sliding fork off plane sl2}, which is explained in Remark \ref{rmk:sliding fork shorthand}. Let us explain  \eqref{eq:sliding H off plane} and \eqref{eq:sliding H through merge}. For \eqref{eq:sliding H off plane}, part of a foam $F$, shown in \eqref{eq:sliding H foam shorthand sl3}, intersects $H(T)$ in the configuration shown in the left of \eqref{eq:sliding H off plane}. We can push part of $F$ and the highlighted green portion off of the depicted red strip to obtain a foam $F'$, which is isotopic to $F$ as foams in $\R^3$, that now intersects $H(T)$ as shown on the right of \eqref{eq:sliding H off plane}. The relation then reads $\brak{(F,T)} = \brak{(F', T)}$. 
   \begin{equation}
       \label{eq:sliding H foam shorthand sl3}
       \begin{aligned}
           \includestandalone{sliding_H_foam}
       \end{aligned}
   \end{equation}

For \eqref{eq:sliding H through merge}, part of a foam  $F$ is shown in \eqref{eq:sliding H through merge foam}; it intersects $H(T)$ in the configuration shown in the left of \eqref{eq:sliding H through merge}. As in \eqref{eq:sliding fork off plane foam}, we drew the two lower half-strips as horizontal, although they are meant to be sloped downwards. We push the depicted green part, near where the horizontal facet of $F$ intersects $H(T)$, down through the seam where three red sheets meet to obtain a foam $(F', T)$. The foam $F'$ intersects $H(T)$ in the configuration shown in the right of \eqref{eq:sliding H through merge}, and the equation reads $\brak{(F,T)} = \brak{(F', T)}$.
   \begin{equation}
   \label{eq:sliding H through merge foam}
       \begin{aligned}
           \includestandalone{sliding_H_through_merge_foam}
       \end{aligned}
   \end{equation}
\end{remark}

\begin{proof}[Proof of Lemma \ref{lem:sliding off of H}]
    In each case, let $F$ (resp. $F'$) denote the binary $H$-foam on the left-hand (resp. right-hand) side of the equation. 
    
    For \eqref{eq:sliding arc off plane}, there is a natural map $\adm(F) \to \adm(F')$, denoted $c\mapsto c'$. The shifted dots on $F'$ imply that $\brak{F', d} = 0$ if $d\in \adm(F')$ is not in the image of $\adm(F) \to \adm(F')$.  
    Moreover, $\brak{F,c} = (-1)^{i} \brak{F',c'}$ for $c\in \adm(F)$, which completes the proof. To see this, observe that the depicted facet of $F$ must be colored by $i$, so the depicted arc contributes a factor of $(-1)^{i} (\alpha_i - \alpha_j)(\alpha_i-\alpha_k)$ to the evaluation. On the other hand, the shifted dots on $F'$ contribute a factor of $(\alpha_i - \alpha_j)(\alpha_i-\alpha_k)$. 

In each of  \eqref{eq:sliding fork off plane}, \eqref{eq:sliding H off plane}, and \eqref{eq:sliding H through merge}, the foams $F$ and $F'$ are isotopic (forgetting $H(T)$), and there is a natural bijection $\adm(F)\rar{\sim} \adm(F')$ denoted $c\mapsto c'$. It suffices to show that 
\[
n_{ij}((F,T),c) = n_{ij}((F',T), c')
\]
for $0\leq i  < j \leq 2$ in each case, which is easily verified. 

\end{proof}

Let $T_0 \in \mathcal{B}$ denote the downward binary shape consisting of a single edge. 

\begin{theorem}
\label{thm:two functors agree}
   Let $(F, T)$  be a binary $H$-foam with boundary $w$. Then its equivalence class $[F,T]$ in $\brak{w}'$  is equal to a linear combination of simple $H$-foams of the form $[F', T_0]$.
   Consequently, there is an isomorphism of functors $\brak{-}\cong \brak{-}'$. 
\end{theorem}
\begin{proof}

The argument is similar to the proof of Theorem \ref{thm:two functors agree sl2}, so we omit some details. 
Use \eqref{eq:sliding arc off plane}, \eqref{eq:sliding fork off plane}, \eqref{eq:sliding H off plane} to obtain the first statement. The isomorphism is established as in Theorem \ref{thm:two functors agree sl2}.
\end{proof}

\begin{remark}
    The proof of Theorem \ref{thm:two functors agree} shows that any closed binary $H$-foam can be written as a linear combination of closed $H$-foams which are disjoint from $H$. This implies Propositions \ref{prop:sl3 eval is polynomial} and \ref{prop:generalized sl3 eval is polynomial} since the evaluation of a closed $\SL(3)$ foam \eqref{eq:oriented pre foam eval} is a polynomial.
\end{remark}

\subsection{Webs with boundary}
\label{sec:webs with boundary}

A \emph{sign string} is an element of $\{-,+\}^n$ for some $n\geq 0$. Let $\vert S \vert$ denote the length of a sign string $S$. Given a pair of sign strings $S=(s_1, \ldots, s_n)$ and $P= (p_1, \ldots, p_m)$, fix once and for all a collection of $n$ oriented points in  $(-\infty,0) \times \{0\}$ (the negative $x$-axis) and $m$ oriented points in $(0,\infty) \times \{0\}$ (the positive $x$-axis, the interior of the platform $H_0$). A point is oriented upward (resp. downward) if the corresponding entry is $+$ (resp. $-$).

A \emph{web with boundary $(S,P)$} is a finite oriented graph $w$, which may contain closed oriented loops with no vertices, that is embedded in the lower half-plane $\R\times (-\infty,0] $ subject to the following. 
    \begin{itemize} 
        \item Every degree-one vertex (called a boundary point) of $w$ is in ($\R \times \{0\})\setminus \{(0,0)\}$ (the $x$-axis with origin deleted). Exactly $\vert S \vert$ of these are in $(-\infty,0) \times \{0\}$ and are the points corresponding to $S$ fixed above, and the remaining $\vert P \vert $  are in $(0,\infty) \times \{0\}$ and are the $P$-points fixed above. The orientations at boundary points must agree with the above orientations. The set of boundary points is denoted $\partial w$. All other points of $w$ lie in the interior of $\R\times (-\infty,0]$.
        \item Every other vertex of $w$, called an internal vertex, has degree three and is either a source or a sink, as shown in Figure \ref{fig:web trivalent vertex}.
    \end{itemize}
When we do not need to specify $S$ or $P$, we will simply write \emph{web with boundary}.

\begin{definition}
    \label{def:convex web with boundary}
A \emph{cut path} for a web with boundary $w$ is a smoothly and properly embedded interval $\mu \subset \R\times (-\infty,0]$ satisfying
\begin{itemize}
    \item one endpoint of $\mu$ is at the origin (the endpoint of $H_0$),
    \item the other endpoint of $\mu$ is to the right of all boundary points of $w$, and 
    \item $\mu$ intersects $w$ transversely in the interior of the edges of $w$.
\end{itemize} 
Let $m$ be the number of endpoints of $w$ which lie on the red platform $H_0$. Following \cite{Kup-spiders}, we say $w$ is \emph{non-convex} if every cut path intersects $w$ in at least $m$ points. Otherwise, $w$ is \emph{convex}. 
\end{definition}

A convex web with $S= (+,+)$ and $P=(+, -, +)$ as well as a cut path for it, drawn in dashed green, is shown in \eqref{eq:cut path ex}.
\begin{equation}
\label{eq:cut path ex}
    \begin{aligned}
        \includestandalone{cut_path_ex}
    \end{aligned}
\end{equation}  

\begin{figure}
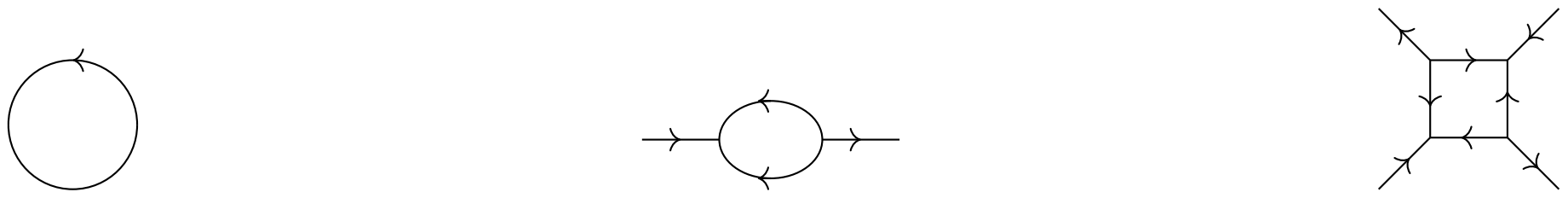

\centering 
\subcaptionbox{A circle. \label{fig:circle}}[.32\linewidth]
{\includestandalone{circle}
}
\subcaptionbox{A bigon face. \label{fig:bigon}}[.32\linewidth]
{\includestandalone{bigon}
}
\subcaptionbox{A square face. \label{fig:square}}[.32\linewidth]
{\includestandalone{square}}
\caption{Elliptic faces in a web.}
\label{fig:elliptic faces}
\end{figure}

\begin{definition}
\label{def:inner and outer faces}
A \emph{face} of a web with boundary $w$ is a bounded connected component of $(\R\times (-\infty,0]) \setminus w$. A face is either \emph{outer} or \emph{inner}, depending on if it intersects the $x$-axis $\R\times \{0\}$ or not (in that order).  An inner face of $w$ is  \emph{elliptic} if it is a circle, a bigon, or a square (see Figure \ref{fig:elliptic faces}). 
\end{definition}

\begin{definition}
    A web with boundary $w$ is \emph{non-elliptic} if it is non-convex and it does not contain an elliptic face.
\end{definition} 

The following is immediate. 
\begin{lemma}
\label{lem:non elliptic implies to U or Y}
    If $w$ is non-elliptic, then no outer face of $w$ whose boundary side lies on $H_0$ is a $\Uface$ or a $\Yface$:
    \begin{center}
     \begin{tikzpicture}[scale=.8]

\draw[very thick, red]  (0,0) -- (2,0);
\draw (.5,0) arc (180:360:.5 and 1);

\begin{scope}[shift={(4,0)}]
\draw[very thick, red]  (0,0) -- (2,0);
\draw (1,-.7) --++ (-.7,.7);
\draw (1,-.7) --++ (.7,.7);
\draw (1,-.7) --++ (0,-.5);
\end{scope}
\end{tikzpicture}
    \end{center}
\end{lemma}

If $u$ and $w$ are webs with the same boundary, let $\b{u}w$ be the closed web obtained by reflecting $u$ across the $x$-axis, reversing all orientations, and gluing it to $w$. If $w$ is convex, then Lemma \ref{lem:convex always pairs to zero} implies that $\brak{\b{u}w}=0$ for any web $u$ with $\partial u = \partial w$. 

\begin{proposition}
\label{prop:non elliptic web gives nonzero state space}
If $w$ is a non-elliptic web with boundary, then the state space $\brak{\b{w} w}$ is nonzero. 
\end{proposition}

\begin{figure}
\centering 
\subcaptionbox{Simplifying a $\Yface$ face away from the platform. \label{fig:Y face removal}}[1\linewidth]
{
 \begin{center}
 \[
     \brak{
        \begin{tikzpicture}[scale=.8,x=8mm,y=8mm,baseline={([yshift=-.5ex]current bounding box.center)}]
            \draw[densely dashed] (0,0) -- (2,0);
            \draw (1,-.7) --++ (-.7,.7);
\draw (1,-.7) --++ (.7,.7);
\draw (1,-.7) --++ (0,-.5);

\draw (1,.7) --++(-.7,-.7);
\draw (1,.7) --++ (.7,-.7);
\draw (1,.7) --++( 0,.5);
        \end{tikzpicture}
        }
        \cong
        \brak{
        \begin{tikzpicture}[scale=.8,x=8mm,y=8mm,baseline={([yshift=-.5ex]current bounding box.center)}]
            \draw[densely dashed] (0,0) -- (2,0);
            \draw (1,-1.2) -- (1,1.2);
        \end{tikzpicture}
        }
        \{1\}
        \oplus
         \brak{
        \begin{tikzpicture}[scale=.8,x=8mm,y=8mm,baseline={([yshift=-.5ex]current bounding box.center)}]
            \draw[densely dashed] (0,0) -- (2,0);
            \draw (1,-1.2) -- (1,1.2);
        \end{tikzpicture}
        }
        \{-1\}
        \]
    \end{center}
    }
    \vskip1em
\subcaptionbox{Simplifying an $\Hface$ face  away from the platform; only the \uwave{underlined} summand is kept.  \label{fig:H face removal}}[1\linewidth]
{
\begin{center}
     \[
     \brak{
        \begin{tikzpicture}[scale=.8,x=8mm,y=8mm,baseline={([yshift=-.5ex]current bounding box.center)}]
            \draw[densely dashed] (0,0) -- (2,0);
            \draw (.5,-1) -- (.5,1);
            \draw (1.5,-1) -- (1.5,1);
            \draw (.5,.5) -- (1.5,.5);
            \draw (.5,-.5) -- (1.5,-.5);
        \end{tikzpicture}
        }
        \cong
        \uwave{
         \brak{
        \begin{tikzpicture}[scale=.8,x=8mm,y=8mm,baseline={([yshift=-.5ex]current bounding box.center)}]
            \draw[densely dashed] (0,0) -- (2,0);
            \draw (.5,-1) -- (.5,1);
            \draw (1.5,-1) -- (1.5,1);
        \end{tikzpicture}
        }
        }
        \oplus
        \brak{
        \begin{tikzpicture}[scale=.8,x=8mm,y=8mm,baseline={([yshift=-.5ex]current bounding box.center)}]
            \draw[densely dashed] (0,0) -- (2,0);
            \draw (1.5,-1) arc (0:180: .5 and .5);
            \draw (1.5,1) arc (0:-180:.5 and .5);
        \end{tikzpicture}
        }
        \]
\end{center}
}
\caption{Schematics for the proof of Proposition \ref{prop:non elliptic web gives nonzero state space}. Dashed horizontal lines indicate portions of the $x$-axis which are disjoint from the platform $H_0$.}
\label{fig:non elliptic web gives nonzero state space}
\end{figure}
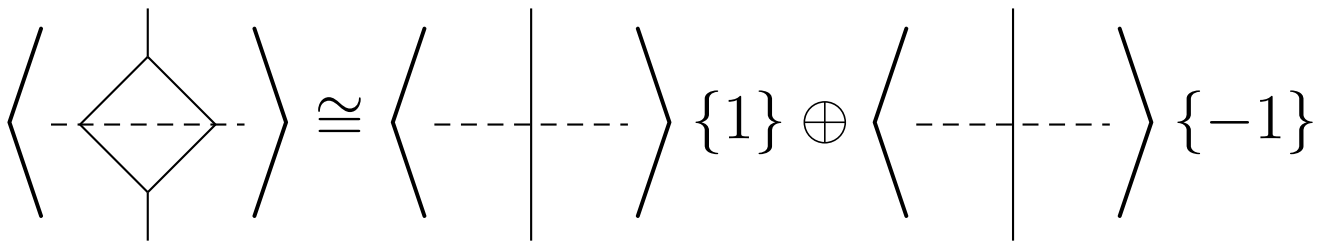

\begin{proof}
An executive summary of the strategy is to keep simplifying $\brak{\b{w}w}$ near the $x$-axis into direct summands which are still symmetric, of the form $\brak{\b{u}u}$ (up to grading shifts) for non-elliptic $u$ with fewer trivalent vertices. One of the two summands that  occurs when decomposing a square intersecting the $x$-axis away from the platform is  discarded, see Figure~\ref{fig:H face removal}. At the end of this we find a direct summand of the form $\brak{\b{v}v}$ where $v$ contains no trivalent vertices, so that $\brak{\b{v}v}$ is nonzero.

    If $w$ consists of arcs with no vertices then $\b{w}w$ is a disjoint union of circles, each intersecting the platform at most once. Lemmas \ref{lem:sl3 web relations} and \ref{lem:removing circle intersecting once} imply that $\brak{\b{w}w}$ is nonzero. Suppose then that $w$ has at least one vertex. We may assume that $w$ is connected. It follows from \cite[Lemma 3.4]{AKZ} that  $w$ has at least two outer faces such that each one is either a $\Yface$ or an $\Hface$. At least one of these two outer faces must have its boundary side either entirely disjoint from $H_0$ or lying entirely within $H_0$. By the non-elliptic condition, we conclude that $w$ has an outer face which is
    \begin{itemize}
        \item a $\Yface$ face, entirely disjoint from $H_0$, or \item  an $\Hface$ face, entirely disjoint from $H_0$, or
        \item an $\Hface$ face, with its boundary side contained in $H_0$.
    \end{itemize}
    In the first case, we see that $\b{w}w$ contains a bigon which is disjoint from $H_0$. By Lemma \ref{lem:sl3 web relations}, we can write 
    \[
    \brak{\b{w}w} \cong \brak{\b{u} u}\{1\} \oplus \brak{\b{u}u}\{-1\},
    \]
    where $u$ is the web with boundary obtained by deleting this $\Yface$ face. See Figure \ref{fig:Y face removal}.
    In the second case, we see that $\b{w}w$ contains a square (which is disjoint from $H_0$). Then by Lemma \ref{lem:sl3 web relations}, $\brak{\b{w}w}$ contains a direct summand of the form  $\brak{\b{u}u}$, where $u$ is the web with boundary obtained by deleting this $\Hface$ face. This is shown in Figure \ref{fig:H face removal}, with the direct summand  $\brak{\b{u}u}$ \uwave{underlined}. 
    In the third case, apply Corollary \ref{cor:remove platform square} to write $\brak{\b{w}w} \cong \brak{\b{u}u}$, where $u$ is the web with boundary obtained by deleting the $\Hface$ face.

    In each case, the simplified web $u$ is non-elliptic. We continue this until we find a direct summand of $\brak{\b{w}w}$ of the form $\brak{\b{v}v}$ where $v$ has no trivalent vertices, completing the proof.
\end{proof}

\begin{remark}
    By Lemma \ref{lem:convex always pairs to zero}, a convex web with boundary $w$ satisfies $\brak{\b{u}w} = 0$ for any web $u$ with $\partial u = \partial w$.
    The web $w$ in \eqref{eq:cut path ex} is one such example, and $\b{w}w$ is the web shown in \eqref{eq:web ex2}.
\end{remark}

Every web with boundary determines a pair of sign strings $(S,P)$ by reading off the orientations of its boundary points. For a fixed $(S,P)$, let $B^{S,P}$ denote a set of representatives for isotopy classes of non-elliptic webs $w\subset \R\times (-\infty,0]$ in the lower-half plane such that $\partial w$ is $(S, P)$. It is well-known that $B^{S,P}$ is finite. Its cardinality is the dimension of 
\begin{equation}
\label{eq:cardinality of B}
\operatorname{Inv}(V^{\o S} \o V_{P}) \cong \Hom(V_{P}^*, V^{\o S}),
\end{equation}
where $V$ is the defining $\SL(3)$ representation, $V^+:= V$, $V^-:=V^*$, $V^{\o S} := V^{s_1} \o \cdots \o V^{s_n}$, and $V_{P}$ is the irreducible representation of highest weight $n_1 \omega_1 + n_2 \omega_2$ with $n_1, n_2$ the number of pluses and minuses in $P$ \cite{Kup-spiders}.

\subsection{\texorpdfstring{$\SL(3)$}{SL(3)} platform algebras}

\label{sec:sl3 platform algebras}

Fix a pair of sign strings $(S, P)$. Consider the free graded $R_\alpha$-module
\[
A^{S,P}:= \bigoplus_{u,v\in B^{S,P}} \brak{\b{v}u}'\{\vert S\vert-\vert P\vert \}.
\]
Note that we use the generalized state space $\brak{-}'$.  
Define the multiplication on $A^{S,P}$ as follows. First, multiplication on the direct summand 
\[
\brak{\b{v} w}' \o_{R_\alpha} \brak{\b{x} y}'
\]
of $A^{S,P} \o_{R_\alpha} A^{S,P}$ is zero unless $w= x$. Next, suppose $w=x$, and consider basis foams $(F_1, T_1)\in \Fr(\b{v}x)'$ and $(F_2, T_2) \in \Fr(\b{x}y)'$. Place $\b{v}{x}$ above $\b{x}y$ and consider the foam cobordism 
\begin{equation}
\label{eq:multiplication foam sl3}
G: \b{v}x \sqcup \b{x}y\to \b{v}y
\end{equation}
obtained from gluing the evident foam cobordism $x\sqcup \b{x} \to \id_{(S,P)}$ to the identity cobordisms on $\b{v}$ and $y$. 
Above the two platforms, we take vertical half-planes which intersect this foam in (oriented) vertical intervals over $P$. Near the top of $G$, these two half-planes merge into one. Multiplication $(F_1, T_1) \cdot (F_2, T_2)$ is given by stacking $G$ on top of $(F_1, T_1)\sqcup (F_2, T_2)$, as illustrated in the schematic Figure \ref{fig:multiplication schematic}.

\begin{example}
\label{ex:sl3 algebra example}
    We pause to present a simple example. Let $S= -$ and $P= +$. Then $B^{S, P}$ consists of one element, 
    \[
w= \ \ \begin{tikzpicture}[decoration={
    markings,
    mark=at position 0.5 with {\arrow[scale=1.5]{stealth}}},baseline={([yshift=-.5ex]current bounding box.center)}]
\draw[very thick, red] (0,0) -- (1,0); 
\draw[postaction={decorate}] (-.5,0) arc (-180:0:.5 and .5);
\end{tikzpicture},
    \]
    and $A^{S, P}  = \brak{\b{w}w}' \cong R_\alpha$ as graded $R_\alpha$-modules by Lemma \ref{lem:removing circle intersecting once} and Theorem \ref{thm:two functors agree} (note that the degree shift $\vert S\vert - \vert P\vert$ is zero). Let $1_w \in A^{S,P}$ be the element represented by the cup foam denoted $F$ in the proof of Lemma \ref{lem:removing circle intersecting once}. The foam $G$ from \eqref{eq:multiplication foam sl3} giving the multiplication is shown in \eqref{eq:multiplication foam example}, with orientations omitted. 
     Relation \eqref{eq:sliding fork off plane} implies that $1_w \cdot 1_w = 1_w$, showing that $A^{S,P} \cong R_\alpha$ as graded $R_\alpha$-algebras. 
\end{example}

We may put each $w\in B^{S,P}$ into \emph{good position}, meaning that the portion of $w$ that lies in the quadrant $[0,\infty) \times (-\infty,0]$ consists of $\vert P\vert$ quarter-circles, as shown in \eqref{eq:web in good position}, with these quarter-circles drawn bold.

\begin{equation}
    \label{eq:web in good position}
    \begin{aligned}
        \includestandalone{web_in_good_position}
    \end{aligned}
\end{equation}
Let $1_w \in \brak{\b{w}w}'$ be represented by the foam cobordism $\varnothing \to \b{w} w$ traced out by rotating $w$ by $\pi$ around the $x$-axis.\footnote{Note that the notation $1_w$ is consistent with that of Example \ref{ex:sl3 algebra example}.} This foam intersects $H$ in $\vert P\vert $ arcs, and one may verify that after applying the degree shift $\vert S\vert-\vert P\vert$, $1_w$ has degree $0$ in $A^{S,P}$, using the degree formula \eqref{eq:degree of generalized foam}.

\begin{theorem}
   Multiplication is well-defined, and $A^{S,P}$ is an associative, unital, graded $R_\alpha$-algebra.
\end{theorem}
\begin{proof}
The argument is nearly identical to the proof of Theorem \ref{thm:sl2 algebra}. We use \eqref{eq:sliding fork off plane} and Theorem \ref{thm:two functors agree} in place of \eqref{eq:sliding fork off plane sl2} and Theorem \ref{thm:two functors agree sl2}. 
The foam inducing multiplication increases degree by $\vert S \vert - \vert P \vert$, so the degree shifts ensure that multiplication preserves degree.

\end{proof}

\begin{remark}
    Taking $P=\varnothing$ and setting each $\alpha_i=0$ recovers the $\SL(3)$ web algebra $K^S$ studied in \cite{MPT, Robert-thesis} (note that \cite{MPT} also extends the ground ring from $\Z$ to $\C$). 
\end{remark}

Let $P'$ be obtained from $P$ by swapping a consecutive pair of opposite signs, 
\[
P = (p_1, \ldots, \pm , \mp , \ldots, p_m), \ \ P' = (p_1, \ldots, \mp, \pm, \ldots, p_m).
\]
Define $\sigma : B^{S,P} \to B^{S, P'}$ as follows. For $w\in B^{S,P}$, let $f= f_w$ denote the outer face of $w$ between the two swapped endpoints. Say $w$ is type $(i)$  if $f$ is not an $\Hface$, and $w$ is type $(ii)$  if $f$ is an $\Hface$.
Let $w^{\Hface}$ be given by stacking the web in \eqref{eq:adding H} on top of $w$, where the $\Hface$ occurs in the positions of the swap (the depicted orientation is if $+,-$ in $P$ is changed to $-, +$ in $P'$; reverse the orientation in the other case).
\begin{equation}
    \label{eq:adding H}
    \begin{aligned}
        \includestandalone{adding_H}
    \end{aligned}
\end{equation}
The resulting web $w^\Hface$ has boundary $(S, P')$ and is still non-convex. If $w$ is type $(i)$  then $w^\Hface$ is non-elliptic, and we set 
 $\sigma(w) = w^\Hface$ in this case. If $w$ is type $(ii)$  then $w^\Hface$ contains a square, and we define $\sigma(w)$ to be $w^\Hface$ with the square replaced by two vertical lines, as shown below.
\begin{center}
\includestandalone{removing_square}
\end{center}
Then $\sigma$ is a bijection, and its inverse is given by the same procedure. 

The theorem below implies that changing the order of signs on a platform does not change the isomorphism class of the platform algebra, as a graded $R_{\alpha}$-algebra. 

\begin{theorem}
\label{thm:switching platform points}
    For any $a,b\in B^{S,P}$, there is an isomorphism of $R_\alpha$-modules 
    \[
\brak{\b{b} a} \cong \langle\b{\sigma(b)} \sigma(a)\rangle.
    \]
    These assemble into an isomorphism of graded $R_\alpha$-algebras $A^{S,P} \cong A^{S, P'}$.
\end{theorem}

\begin{proof}
    We will define a foam $F_{a,b}:
\b{b} a \to \b{\sigma(b)} \sigma(a)$ depending on the types of $a$ and $b$. Recall the foam $F$ from Remark \ref{rem:removing platform square}, and  let $\b{F}$ denote its horizontal reflection. Let $G:w\to w'$ denote the foam inducing the isomorphism in Lemma \ref{lem:sliding H}, with $\b{G}$ its horizontal reflection. Define $F_{a,b}$ according to the table \eqref{eq:table for Fab}. In each case, $F_{a,b}$ induces an isomorphism.

\begin{equation}
\label{eq:table for Fab}
\begingroup
\renewcommand{\arraystretch}{1.5}
    \begin{tabular}{c|c|c|c|c}
        Type of $(a,b)$ &  $(i,i)$ &  $(i,ii)$ &  $(ii,i)$ &  $(ii,ii)$\\ \hline
        $F_{a,b}$ & $\b{F}$ &  $-\b{G}$ & $G$ & $-F$ \\
    \end{tabular}
    \endgroup
\end{equation}

Fix $a,b,c\in B^{S,P}$   and let $a'=\sigma(a), b'=\sigma(b), c'=\sigma(c)$. We will show that the diagram
\[
\begin{tikzcd}
    \brak{\b{c} b} \o \brak{\b{b}a} \ar[r] \ar[d, "F_{b,c} \o F_{a,b} "'] & \brak{\b{c} a} \ar[d, "F_{a,c}"]\\
    \brak{\b{c'} b'} \o \brak{\b{b'} a'} \ar[r] & \brak{\b{c'} a'}
\end{tikzcd}
\]
commutes, where horizontal maps are multiplication and $\o$ denotes $\o_{R_\alpha}$. There are eight cases to check depending on the types of $a,b$, and $c$. In each case, applying relations \eqref{eq:square intersecting H foam} and \eqref{eq:sliding H through merge} shows that the diagram commutes up to a sign. We list the number of applications of each of these two relations in each case. Comparing with the signs in $F_{a,b}$, $F_{b,c}$, and $F_{a,c}$ shows that the overall sign is $+1$ as needed. 

\begin{center}
\begingroup
\renewcommand{\arraystretch}{1.2}
\setlength{\tabcolsep}{4.3pt}
    \begin{tabular}{c|c|c|c|c|c|c|c|c}
        Type of $(a,b,c)$ &  $(i,i,i)$ &  $(ii,i,i)$ &  $(i,ii,i)$ &   $(i,i, ii)$ & $(ii,ii,i)$ & $(ii, i, ii)$ & $(i,ii,ii)$ & $(ii,ii,ii)$ \\ \hline
        No. of \eqref{eq:square intersecting H foam} & 0 & 0 & 1 & 0  &   1 &  0  &  1 & 1  \\ \hline
        No. of \eqref{eq:sliding H through merge} &  1 &  1 & 1 & 1 & 1  &  1  & 1  & 1 \\
    \end{tabular}
    \endgroup
\end{center}

\end{proof}

\subsection{Bimodules}
\label{sec_bimodules}

Given sign sequences $R$ and $S$, an \emph{$(R\text{-}S)$-web} is an $\SL(3)$ web with boundary $w\subset [-1,0]\times [0,1]$  such that all boundary points of $w$ lie in $(-1,0) \times \{0,1\}$, those in $(-1,0)\times \{1\}$ equal $R$, and those in $(-1,0)\times \{0\}$ equal $S$. Note that we use a different notation $(R\text{-}S)$ to distinguish from webs with boundary $(S,P)$. Let $\id_S = S\times [0,1]$ be the \emph{identity web on $S$}. 

If $w_0$ and $w_1$ are $(R\text{-}S)$-webs, then a \emph{cobordism} from $w_0$ to $w_1$ is an $\SL(3)$ foam $F\subset [-1,0] \times [0,1]^2$ with corners. The boundary of $F$ decomposes into four pieces:
\begin{itemize}
    \item $\partial F \cap \left([-1,0] \times [0,1] \times \{i\} \right)= w_i \times \{i\}$, for $i=0,1$,
    \item $\partial F \cap \left([-1,0] \times \{1\} \times [0,1]\right) = R\times [0,1]$,
    \item $\partial F \cap \left([-1,0] \times \{0\} \times [0,1]\right) = S\times [0,1]$.
\end{itemize}
We consider web cobordisms up to ambient isotopy of $ [-1,0] \times [0,1]^2$ fixing $ \partial([-1,0] \times [0,1]^2)$ pointwise. Let $\Web$ be the (weak) $2$-category whose objects are sign sequences, $1$-morphisms from $S$ to $R$ are $(R\text{-}S)$-webs, and $2$-morphisms are cobordisms as above.

Fix a sequence $P$ of oriented points on the platform $H_0$. For an $(R\text{-}S$)-web $w$, $a\in B^{S, P}$, and $b\in B^{R,P}$, consider the web $\b{b}wa$. Note this is not quite a closed platform web, but we close it by adding $\vert P\vert$ vertical lines and collapse the two platforms into one.  See \eqref{eq:closing web ex}, where $P = (-)$, $R=(+, +, -)$, $S = (-,-)$, and one such vertical line (drawn dashed) is added. 

\begin{equation}
    \label{eq:closing web ex}
    \begin{aligned}
        \includestandalone{closing_web_ex}
    \end{aligned}
\end{equation}

Define
\[
A^P(w) := \bigoplus_{a\in B^{S, P}, b\in B^{R,P}} \brak{\b{b}wa}' \{\vert S \vert - \vert P \vert\}.
\]
This is a graded $(A^{R,P}, A^{S, P})$-bimodule via natural foam cobordisms analogous to the multiplication in the platform algebra. For $a\in B^{S, P}$ and $b\in B^{R, P}$, we have projective left $A^{R, P}$- and right $A^{S, P}$-modules 
\begin{align*}
A^P(w)_a &:= A^P(w) \cdot 1_a = \bigoplus_{b'\in B^{R, P}} \brak{\b{b'}w a}'\{\vert S \vert - \vert P \vert\}, \\
_bA^P(w) &:= 1_b\cdot A^P(w) = \bigoplus_{a'\in B^{S, P}} \brak{\b{b}w a'}'\{\vert S \vert - \vert P \vert\}, 
\end{align*}
respectively.
We also set $_b A^P(w)_a := 1_b \cdot A^P(w) \cdot 1_a = \brak{\b{b}wa}'\{\vert S \vert -\vert P\vert\}$, which is an $R_\alpha$-submodule. For any web $w$ with boundary $(R, P)$, 
\[
\bigoplus_{b\in B^{R, P}} \brak{\b{b}w}'\{\vert R \vert -\vert P\vert\}   \ \text{ and } \ \bigoplus_{a\in B^{R, P}} \brak{\b{w}a}'\{\vert R \vert -\vert P\vert\} 
\]
are left and right $A^{R, P}$-modules, respectively.

    The following gluing formula extends \cite[Lemma 2.2.16]{Robert-thesis} to the platform setting.

\begin{proposition}
    \label{prop:composition of webs}
    Let $w_1$ be an $(R\text{-}S)$ web and let $w_2$ be a $(Q\text{-} R)$ web. Then there is a canonical isomorphism of graded $(A^{Q, P}, A^{S, P})$-bimodules 
    \[
A^P(w_2) \o_{A^{R,P}} A^P(w_1) \cong A^P(w_2 w_1).
    \]
\end{proposition}
\begin{proof}
    The argument is similar to that of \cite[Theorem 1]{Kh_functor_valued}. Consider the map $\psi: A^P(w_2) \o_{R_\alpha} A^P(w_1) \to A^P(w_2 w_1)$ defined on the summand
    \[
{_c}A^P(w_2){_b} \o_{R_\alpha} {_b}A^P(w_1){_a}
    \]
    and induced by the cobordism $\b{c}w_2 b \sqcup \b{b} w_1 a \to \b{c} w_2 w_1 a$ obtained by horizontally gluing the natural foam (with corners) $b \b{b} \to \id_{R, P}$ to $\id_{\b{c} w_2}$ and $\id_{w_1 a}$. Set $\psi$ to be zero on all other summands. This descends to a bimodule homomorphism $\psi : A^P(w_2) \o_{A^{R,P}} A^P(w_1) \to A^P(w_2 w_1)$ because of far-commutativity of the relevant cobordisms.  

    To show $\psi$ is an isomorphism, it suffices to show that its restriction 
    \[
{_c}A^P(w_2) \o_{A^{R,P}} A^P(w_1){_a} \to {_c} A^P(w_2 w_1) _a
    \]
    is an isomorphism for each $a\in B^{S,P}, c\in B^{Q, P}$.
    View $w_1 a$ and $\b{w_2}c$ as webs with boundary $(R, P)$. Apply Lemma \ref{lem:sl3 web relations} to express each as a linear combination of webs with boundary $(R, P)$ which have no elliptic inner faces. Since the cobordisms involved in these simplifications occur away from the common boundary of $w_1$ and $w_2$, it suffices to show that for any webs $d, e$ with boundary $(R, P)$ and with no elliptic inner faces, the map
    \[
\bigoplus_{f\in B^{R,P}} \brak{\b{e} f  }'\{\vert R \vert -\vert P\vert\} \o_{A^{R,P}}  \bigoplus_{f\in B^{R,P}} \brak{\b{f}d}'\{\vert S \vert -\vert P\vert\}
\to 
\brak{\b{e}d}'\{\vert S \vert -\vert P\vert\},
    \]
    defined analogously to $\psi$, is an isomorphism.
If $e$ or $d$ are convex, then Lemma \ref{lem:convex always pairs to zero} implies that both sides above are zero. When $e$ and $d$ are both non-convex, the above map is just multiplication
    \[
{_e} A^{R, P} \o_{A^{R,P}} A^{R, P}_d \to {_e} A^{R,P}_d,
    \]
    which is an isomorphism since it is obtained by multiplying the canonical isomorphism $A^{R, P} \o_{A^{R,P}} A^{R, P} \cong A^{R,P}$ on the left and right by the idempotents $1_e$ and $1_d$.  
\end{proof}

Recall that $\gBimod$ denotes the $2$-category whose objects are $\Z$-graded $R_\alpha$-algebras, $1$-morphisms are graded bimodules, and $2$-morphisms are homogeneous maps of graded bimodules. Our results imply the following.

\begin{proposition}
The above bimodule construction assembles into a $2$-functor
\begin{equation}
    A^P :\Web \to \gBimod,
\end{equation}
where $P$ determines the platform points. 
\end{proposition}

\begin{corollary}
    For an $(R-S)$-web $w$, the functors of tensor product  with the bimodules $A(w)$ and $A(\b{w})$ are biadjoint up to grading shifts. More precisely, the functor of tensoring with $A(\b{w})\{\vert S\vert-\vert R\vert\}$ is left adjoint to tensoring with $A(w)$, while the functor of tensoring with $A(\b{w})\{\vert R\vert-\vert S\vert\}$ is right adjoint to tensoring with $A(w)$.
\end{corollary}

As usual, we define a chain complex $C(D)$ of bimodules assigned to a diagram $D$ of an oriented tangle $T$ by applying $A^P$ to its cube of resolutions, following \cite{Khsl3}. The chain homotopy type of $C(D)$ is an invariant of $T$, and tangle cobordisms induce functorial maps on homology without sign ambiguity, which follows by extending \cite{Clark} to equivariant platform algebras in a straightforward way.

\section{Morita equivalence with level 3 KLR algebras}
\label{sec:Morita equivalence} 

In this section we generalize \cite[Theorem 5.16 and Proposition 5.18]{MPT} to arbitrary level 3 weights.

\subsection{The decategorified version}
\label{sec:decategorified version}
We use the notation $\U_q(\gl_n)$ and $\U_q(\sl_n)$ for the quantum groups as given in \cite[Definitions 2.11, 2.12]{MPT}.
Let us establish some notation, following \cite[Section 2.3]{MPT}. Set 
\begin{align*}
    \Lambda(n,d) &= \{ \lambda \in \Z_{\geq 0}^n \mid \sum \lambda_i= d\}, \\
        \Lambda^+(n,d) &= \{\lambda\in \Lambda(n,d) \mid \lambda_1\geq \lambda_2 \geq \cdots \geq \lambda_n\geq 0\}.
\end{align*}
Also consider $\Lambda(n,d)_3 \subset \Lambda(n,d)$, consisting of sequences whose entries are between $0$ and $3$, and $\Lambda(n,d)_{1,2} \subset \Lambda(n,d)$, consisting of sequences whose entries are $1$ or $2$.

Let $V$ be the defining $n$-dimensional representation of $\U_q(\gl_n)$. The \emph{$q$-Schur algebra} $S_q(n,d)$ is the image of the representation 
\[
\psi_{n,d} : \U_q(\gl_n) \to \End(V^{\o d}).
\]
Equivalently, $S_q(n,d)$ has a presentation as in \cite[Lemma 2.16]{MPT}, with generators $1_\lambda$ for $\lambda\in \Lambda(n,d)$ and $E_{\pm r}$, $1\leq r \leq n-1$, and relations that we need not recall here.

Let $V_\lambda$ be the irreducible $\U_q(\gl_n)$-module with highest weight $\lambda \in \Lambda^+(n,d)$. It is well-known (see \cite[Lemma 2.10]{MSVSchur}) that 
\begin{equation}
    \label{eq:highest weight rep as quotient of Schur}
    V_\lambda \cong \frac{S_q(n,d)1_\lambda}{(\mu  > \lambda)},
\end{equation}
where $(\mu > \lambda)$ is the left ideal generated by $x1_\mu y 1_\lambda$ for $x,y\in S_q(n,d)$ and $\mu > \lambda$.

In this section, we will identify strings $S \in \{-,+\}^n$ with elements of $\{1,2\}^n$, where 
\[
+\leftrightarrow 1 \text{ and } -\leftrightarrow 2.
\]
We also consider \emph{enhanced} sign strings, which are elements of $\{0,1,2,3\}^n$. Diagrammatically, $0$ and $3$ correspond to strands of thickness $0$ and $3$, which will be erased from the pictures but play an important role. Given an enhanced sign string $S$, let $\widehat{S}$ be the sign string obtained by deleting all $0$'s and $3$'s and keeping the linear ordering on the remaining entries.

\begin{remark}
    In \cite{MPT}, an enhanced sign string (of length $n$) is an element of $\{\circ, -, +, \times\}^n$. The correspondence
    \[
\circ \leftrightarrow 0,\ \ + \leftrightarrow 1, \ \ - \leftrightarrow 2,\ \ \times \leftrightarrow 3
    \]
    is used to translate between their notion of enhanced sign strings of length $n$ and $\{0,1,2,3\}^n$. We choose to use only this latter set.
\end{remark}

For sign strings $S$ and $P$, let $W^{S,P}$ be generated over $\Q(q)$ by all platform webs with boundary $(S,P)$, modulo isotopy, the $\SL(3)$ web relations \eqref{eq:sl3 web relations}

  \begin{equation}
    \label{eq:sl3 web relations}
    \begin{gathered}
        \begin{tikzpicture}[baseline={([yshift=-.5ex]current bounding box.center)}]
            \draw (0,0) circle (.3);
            \draw[-{Stealth[scale=1]}] (0,.3) -- (-.1,.3);
        \end{tikzpicture}
        = q^2 + 1 + q^{-2}
        \hskip4em
        \begin{tikzpicture}[baseline={([yshift=-.5ex]current bounding box.center)}]
            \draw (-1,0) -- (-.4,0);
            \draw (.4,0) -- (1,0);
            \draw (0,0) ellipse (.4 and .3);
            \draw[-{Stealth[scale=1]}] (0,.3) -- (-.1,.3);
            \draw[-{Stealth[scale=1]}] (0,-.3) -- (-.1,-.3);
            \draw[-{Stealth[scale=1]}] (-.7,0) -- (-.6,0);
            \draw[-{Stealth[scale=1]}] (.65,0) -- (.75,0);
        \end{tikzpicture}
        =
        (q+q^{-1})
        \begin{tikzpicture}[baseline={([yshift=-.5ex]current bounding box.center)}]
            \draw (-.7,0) -- (.7,0);
            \draw[-{Stealth[scale=1]}] (0,0) -- (.1,0);
        \end{tikzpicture}
        \\[1ex]
        \begin{tikzpicture}[scale=.8,baseline={([yshift=-.5ex]current bounding box.center)}]
            \draw (-.3,.3) -- (.3,.3) -- (.3,-.3) -- (-.3,-.3) -- (-.3,.3);
            \draw (-.7,.7) -- (-.3,.3);
            \draw (.7,.7) -- (.3,.3);
            \draw (.7,-.7) -- (.3,-.3);
            \draw (-.7,-.7) -- (-.3,-.3);
            \draw[-{Stealth[scale=1]}] (0,.3) -- (-.1,.3);
            \draw[-{Stealth[scale=1]}] (0,-.3) -- (.1,-.3);
            \draw[-{Stealth[scale=1]}] (-.3,0) -- (-.3,.1);
            \draw[-{Stealth[scale=1]}] (.3,0) -- (.3,-.1);
            \draw[-{Stealth[scale=1]}] (-.5,.5) -- (-.4,.4);
            \draw[-{Stealth[scale=1]}] (-.5,-.5) -- (-.6,-.6);
            \draw[-{Stealth[scale=1]}] (.5,.5) -- (.6,.6);
            \draw[-{Stealth[scale=1]}] (.5,-.5) -- (.4,-.4);
        \end{tikzpicture}
        =
        \begin{tikzpicture}[scale=.8,baseline={([yshift=-.5ex]current bounding box.center)}]
            \draw (-.7,.7) .. controls (-.2,0) .. (-.7,-.7);
            \draw (.7,.7) .. controls (.2,0) .. (.7,-.7);
            \draw[-{Stealth[scale=1]}] (-.328,0) -- (-.328,-.1);
            \draw[-{Stealth[scale=1]}] (.328,0) -- (.328,.1);
        \end{tikzpicture}
        \ +\
        \begin{tikzpicture}[scale=.8,baseline={([yshift=-.5ex]current bounding box.center)}]
            \draw (-.7,.7) .. controls (0,.2) .. (.7,.7);
            \draw (-.7,-.7) .. controls (0,-.2) .. (.7,-.7);
            \draw[-{Stealth[scale=1]}] (0,-.328) -- (-.1,-.328);
            \draw[-{Stealth[scale=1]}] (0,.328) -- (.1,.328);
        \end{tikzpicture},
    \end{gathered}
\end{equation}
and setting any convex web (Definition \ref{def:convex web with boundary}) equal to $0$. Note that $B^{S,P}$ forms a basis for $W^{S,P}$. For an enhanced sign string $S$ and a (non-enhanced) sign string $P$, define 
\begin{equation}
\label{eq:web space for enhanced sign string}
B^{S, P}:= B^{\widehat{S},P}, \ \ \ W^{S,P}:= W^{\widehat{S},P}.
\end{equation}

Fix integers $1\leq i \leq j \leq k$, set $d:= i+j+k$, and fix $n\geq d$. 
Consider $\omega := \omega_i + \omega_j + \omega_k \in \Lambda(n,d)_3$, where 
\[
\omega_r = (\underbrace{1,\ldots, 1}_r, \underbrace{0,\ldots, 0}_{n-r})
\]
is the $r$-th fundamental weight of $\gl_n$. For the remainder of this section, we also fix the notation 
\[
P := (2^{(k-j)}, 1^{(j-i)}),
\]
the sign string with $(k-j)$ $2$'s (downward oriented points) followed by $(j-i)$ $1$'s (upward oriented points). Define
\[
W_{\omega} := \bigoplus_{S\in \Lambda(n,d)_3} W^{S,P}.
\]
Following \cite[Section 5.2]{MPT}, define an action of $S_q(n,d)$ on $W_{\omega}$ as follows.

\begin{definition}
The action $
\phi: S_q(n,d) \to \End_{\Q(q)}(W_{\omega})$
is given in \eqref{eq:Schur action}. 
\begin{equation}
\label{eq:Schur action}
    \begin{aligned}
        \includestandalone{Schur_action}
    \end{aligned}
\end{equation}
We glue the depicted webs atop elements of $W_\omega$. Only the part of the web involving the non-platform points is shown, and we draw parallel vertical strands above the platform points. A generator whose starting or ending labels are not in $\Lambda(n,d)_3$ acts as zero.   
Vertical edges labeled $0$ and $3$ are erased, while vertical edges labeled $1$ are pointing upwards and vertical edges labeled $2$ are pointing downwards. The orientations of horizontal edges are then uniquely determined. 
\end{definition}

That $\phi$ is well-defined follows from \cite[Lemma 5.4]{MPT} and the fact that gluing any of the webs in \eqref{eq:Schur action} atop a convex web produces another convex web. We  record in \eqref{eq:some reorderings} the images under $\phi$ of some elements of $S_q(n,d)$. We write $E_\pm =E_{\pm r}$ and depict only the $r$-th and $(r+1)$-th strands. 
\begin{equation}
    \label{eq:some reorderings}
    \begin{aligned}
        \includestandalone{some_reorderings}
    \end{aligned}
\end{equation}

Let $P^*$ be the sign string with $(j-i)$ $2$'s followed by $(k-j)$ $1$'s. Consider the web $h\in B^{P^*, P}$ shown in \eqref{eq:highest weight web}.
\begin{equation}
    \label{eq:highest weight web}
    \begin{aligned}
        \includestandalone{highest_weight_vector}
    \end{aligned}
\end{equation}
Note that \eqref{eq:cardinality of B} implies that $B^{P^*,P} = \{h\}$. 

We will add $i$ $3$'s to the left of $P^*$ and $(n-k)$ $0$'s to the right of $P^*$ to obtain an enhanced sign string 
\[
\til{P}^* = (3^i, P^*, 0^{n-k}).
\]
Note that  $\til{P}^* \in \Lambda(n,d)_3$. We view $h$ as an element of $W^{\til{P}^*, P} = W^{P^*, P}$. The following says that $h$ is a highest weight vector.

\begin{lemma}
\label{lem:highest weight vector}
    We have $\phi(E_r 1_{\til{P}^*})(h)= 0$ for each $1\leq r \leq n-1$.
\end{lemma}
\begin{proof}
    This is immediate for $1\leq r \leq i$ and for $k\leq r \leq n-1$. For the remaining cases, this follows from observing that gluing
    \begin{center}
        \begin{tikzpicture}[decoration={
    markings,
    mark=at position 0.5 with {\arrow{stealth}}}
    ] 
            \draw (0,0) -- (0,1);
            \draw (1,0) -- (1,1);
            \draw (0,.5)--(1,.5);
            \node[below] at (0,0) {$\mathsmaller{2}$};
            \node[below] at (1,0) {$\mathsmaller{2}$};
\node[above] at (0,1) {$\mathsmaller{3}$};
\node[above] at (1,1) {$\mathsmaller{1}$};

\node at (1.5,.5) {$=$};

\begin{scope}[shift={(2,0)}]

\draw[postaction={decorate}] (1,.5) -- (1,0);
\draw[postaction={decorate}] (1,.5) -- (1,1);
\draw[postaction={decorate}] (1,.5) -- (0,0);

\end{scope}
\node at (4,.5) {or};
       \begin{scope}[shift={(5,0)}]
            \draw (0,0) -- (0,1);
            \draw (1,0) -- (1,1);
            \draw (0,.5)--(1,.5);
            \node[below] at (0,0) {$\mathsmaller{2}$};
            \node[below] at (1,0) {$\mathsmaller{1}$};
\node[above] at (0,1) {$\mathsmaller{3}$};
\node[above] at (1,1) {$\mathsmaller{0}$};

\node at (1.5,.5) {$=$};

\begin{scope}[shift={(2,0)}]

\draw[postaction={decorate}] (1,0) arc (0:180:.5 and .5);
\end{scope}
\end{scope}
\node at (9,.5) {or};
\begin{scope}[shift={(10,0)}]
    \draw (0,0) -- (0,1);
    \draw (1,0) -- (1,1);
    \draw (0,.5) -- (1,.5);
    \node[below] at (0,0) {$\mathsmaller{1}$};
    \node[below] at (1,0) {$\mathsmaller{1}$};
    \node[above] at (0,1) {$\mathsmaller{2}$};
    \node[above] at (1,1) {$\mathsmaller{0}$};

    \node at (1.5,.5) {$=$};

    \begin{scope}[shift={(2,0)}]
        \draw[postaction={decorate}] (0,0) -- (0,.5);
        \draw[postaction={decorate}] (1,0) -- (0,.5);
        \draw[postaction={decorate}] (0,1) -- (0,.5);
    \end{scope}
\end{scope}
        \end{tikzpicture}
    \end{center}
    on top of $h$ produces a convex web.
\end{proof}

\begin{lemma}
    \label{lem:nonelliptic platform web has a U Y or H}
    Let $R$ consist of some number of minuses followed by some number of pluses, let $S$ be any sign string, and let $w\in B^{S,R}$. Then either $w=h$ or $w$ contains an outer face which is disjoint from the platform and which is a $\Uface$, a $\Yface$, or an $\Hface$. 
\end{lemma}
\begin{proof}
Let $n$ and $m$ be the lengths of $S$ and $R$, respectively. View $w$ as a web in a disk $\mathbb{D}^2$ with boundary in $\partial \mathbb{D}^2$. Let $f_i$ and $f_o$ be the number of inner and outer faces of $w$ (Definition \ref{def:inner and outer faces}), including the unbounded (outer) face. The vertices of $w$ which lie in $\partial \mathbb{D}^2$ are called \emph{outer}, and the other vertices are called \emph{inner}. Each outer (resp. inner) vertex is degree $1$ (resp. $3$), and we denote their number by $v_o$ (resp. $v_i$). Let $e_i$ denote the number of edges of $w$ which are contained in the interior of $\mathbb{D}^2$ (each such edge connects two inner vertices). For a face $f$ of $w$, let $s(f)$ be its number of sides, including the side on $\partial \mathbb{D}^2$ if $f$ is outermost. We may assume that $w$ is connected by taking an innermost component among those which are not arcs connecting a platform point to a non-platform point (such a component exists unless $w=h$). If $w$ is an arc then it forms an outer $\Uface$ face disjoint from the platform. Otherwise, $w$ contains a trivalent vertex and we have 
\begin{align}
e_i &= f_o +3f_i - 3, \label{eq:number of inner edges} \\
\sum_{f} s(f) &= 2e_i + 3f_o \label{eq:sum of sides}.
\end{align}
See \cite[Equations (20) --- (23)]{AKZ}, where the notation $f_b$ was used in place of $f_o$. 

If $m=0$ then this follows from \cite[Lemma 3.4]{AKZ}. Assume that $m>0$ and label the outer faces of $w$ left-to-right by $F_0, F_1, \ldots, F_{n-1}, F_n, F_{n+1}, \ldots, F_{n+m-1}$, where $F_1, \ldots, F_{n-1}$ are between points in $S$, $F_n$ is between the last point of $S$ and the first point of $R$, and $F_{n+1}, \ldots, F_{n+m-1}$ are between points of $R$, and $F_0$ corresponds to the unbounded face. We want to show that $s(F_r)\leq 4$ for at least one $1\leq r \leq n-1$. Assume to the contrary that $s(F_r) \geq 5$ for $1\leq r \leq n-1$.

Each inner face $f$ satisfies $s(f) \geq 6$ since $w$ is non-elliptic and each inner face has an even number of sides. Number the points of $R$ as $(s_1', \ldots, s_m')$ from left to right. Each outer face $F_r$ for $n+1\leq r \leq n+m-1$ satisfies $s(F_r) \geq 4$ (Lemma \ref{lem:non elliptic implies to U or Y}). In fact, $s(F_r) \geq 5$ except for at most one of these (one that is between a $-$ and a $+$ in $R$). We may also assume that $s(F_0), s(F_n) \geq 3$, since otherwise in a connected $w$  we would have that $w$ is a single arc joining a point of $S$ to a point in $R$. Then  \eqref{eq:sum of sides} gives
\begin{align*}
2e_i + 3f_o = \sum_f s(f) & \geq \underbrace{6}_{r=0,n} + \underbrace{5(n-1)}_{1\leq r \leq n-1} + \underbrace{5(m-2) + 4}_{n+1\leq r \leq n+m-1} + 6f_i \\
& = 5(n+m) + 6f_i-5,
\end{align*}
where we have indicated which terms come from which outer faces. Note that $f_o = n+m$, which yields $2e_i \geq 2f_o + 6f_i-5$, contradicting \eqref{eq:number of inner edges}.
\end{proof}

Recall the \emph{divided powers} $
E_{\pm r}^{(a)} := \dfrac{E_{\pm r}^a}{[a]!}$,
where $
[a] := \frac{q^a-q^{-a}}{q-q^{-1}}$ and $[a]! = [a][a-1]\cdots [2][1]$.
We record in \eqref{eq:divided powers reordering} the images of some divided powers under $\phi$. We write $E_\pm =E_{\pm r}$ and depict only the $r$-th and $(r+1)$-th strands. 
\begin{equation}
\label{eq:divided powers reordering}
    \begin{aligned}
        \includestandalone{divided_powers}
    \end{aligned}
\end{equation}
These can be deduced using the $\SL(3)$ web relations \eqref{eq:sl3 web relations} as in \cite[Section 5.2]{MPT}.

\begin{lemma}
    \label{lem:w_h generates}
    Let $S\in \Lambda(n,d)_3$, and let $w\in B^{S,P}$. There is a product $x$ of divided powers such that 
    \[
    \phi(x 1_{\til{P}^*})(h) = w.
    \]
\end{lemma}

\begin{proof}
    By Lemma \ref{lem:nonelliptic platform web has a U Y or H}, we can write $w$ as a composition
    \[
w = w_1 \cdots w_\ell h
    \]
    where each $w_r$ for $1\leq r\leq \ell$ is a $\Uface$, $\Yface$, or $\Hface$  disjoint from the platform, together with some number of parallel vertical strands. It may be that $w=h$, corresponding to $\ell=0$. The argument in the proof of \cite[Lemma 5.8]{MPT} expresses $w_1 \cdots w_k$ as a product of divided powers, with $0$'s and $3$'s placed throughout. In the bottom-most state $\mu \in \Lambda(n,d)_3$, each $2$ is necessarily to the left of each $1$. We may use divided powers as shown in \eqref{eq:some reorderings} and \eqref{eq:divided powers reordering} to reorder this state by pushing all $3$'s to the left and all $0$'s to the right to arrive at $\til{P}^*$.
\end{proof}

Recall that $V_\lambda$ is the irreducible $\U_q(\gl_n)$-module with highest weight $\lambda\in \Lambda^+(n,d)$. We may also view $V_\lambda$ as an $S_q(n,d)$-module.

\begin{proposition}
\label{ref:prop decategorified representations agree}
    There is an isomorphism of $S_q(n,d)$-modules  $V_\omega \cong W_\omega$.
\end{proposition}

\begin{proof}
    As in the proof of \cite[Lemma 5.5]{MPT} and using \eqref{eq:highest weight rep as quotient of Schur}, the map $\phi$ gives an injective homomorphism $V_\omega \to W_\omega$. For $S\in \Lambda(n,d)_3$, let $V^S$ be the $S$-weight space of $V_\omega$. We have 
     \[
\dim V^S = \vert B^{S, P} \vert = \dim W^{S,P},
    \]
    completing the proof. 
\end{proof}

\subsection{The categorified version}
\label{sec:categorified version}

As in Section \ref{sec:decategorified version}, we have fixed integers $1\leq i \leq j \leq k$, $d:= i+j+k$, and $n\geq d$. We consider the $\gl_n$ weight $\omega := \omega_i + \omega_j +\omega_k \in \Lambda(n,d)_3$ and $P:= (2^{(k-j)}, 1^{(j-i)})$. Throughout this section, we set $\alpha_0=\alpha_1=\alpha_2 = 0$, extend scalars from $\Z$ to $\C$, and denote by $\b{A}^{S, P} = A^{S,P} \o_{R_\alpha} \C$ the resulting platform algebra. For an enhanced sign string $S$ we use the convention $A^{S,P}:=A^{\widehat S,P}$ as in \eqref{eq:web space for enhanced sign string}. 
Let $\W^S = \b{A}^{S,P}\pmodgr$ be the category of finitely generated projective graded left $\b{A}^{S,P}$-modules and degree-preserving homomorphisms between them, and set $\W_\omega = \bigoplus_{S\in \Lambda(n,d)_3} \W^S$. We write
\[
\Hom^\bullet(M,N):=\bigoplus_{t\in\Z}\Hom(M\{t\},N).
\]

We first use the bimodules associated to webs to define an action of categorified quantum $\sl_n$ on $\W_\omega$. The role of the empty web in \cite{MPT} will be played by the web $h$ in \eqref{eq:highest weight web}.

For $S\in\Lambda(n,d)_3$, set $d_S:=\vert\widehat S\vert-\vert P\vert$. Given any web $u$ with boundary $(\widehat S,P)$, consider the graded left $\b A^{S,P}$-module
\[
P_u:=\bigoplus_{v\in B^{S,P}}\brak{\b v u}'_{\C}\{d_S\},
\qquad
\brak{-}'_{\C}:=\brak{-}'\o_{R_\alpha}\C.
\]
The action is given by the same foams as in the definition of multiplication. In particular, for $u\in B^{S,P}$ we have $P_u=\b A^{S,P}1_u$ and
\begin{equation}\label{eq:platform regular module}
\b A^{S,P}=\bigoplus_{u\in B^{S,P}}P_u,
\end{equation}
so each $P_u$ for $u\in B^{S,P}$ is projective. 

Let $R,S\in\Lambda(n,d)_3$ and let $w$ be an $(\widehat R\text{-}\widehat S)$-web. Set $\b{A}^P(w):=A^P(w)\o_{R_\alpha}\C$. For a left $\b{A}^{S,P}$-module $M$, define
\[
\F_w(M):=\b{A}^P(w)\{d_R-d_S\}\o_{\b A^{S,P}}M.
\]
Recall that the shift in the definition of $A^P(w)$ is $d_S$, so the additional shift above makes the total shift $d_R$.

\begin{lemma}\label{lem:platform projectives}
For any web $u$ with boundary $(\widehat S,P)$, $P_u$ is projective. If $u\in B^{S,P}$ then there is an isomorphism of graded left $\b A^{R,P}$-modules
\begin{equation}\label{eq:platform action on a projective}
\F_w(P_u)\cong P_{wu}.
\end{equation}
The above restricts to a functor $\F_w: \W^S\to\W^R$.
\end{lemma}

\begin{proof}
If $u$ is convex then $P_u=0$ by Lemma \ref{lem:convex always pairs to zero} and Theorem \ref{thm:two functors agree}. We may use Lemma \ref{lem:sl3 web relations} to simplify elliptic faces in $u$, discarding any convex web that appears, and write $P_u$ as a direct sum of projective modules of the form $P_v\{k\}$ for $v\in B^{S,P}$ and $k\in \Z$.
The second statement follows from
Proposition \ref{prop:composition of webs}.
The last statement follows since any object of $\W^S$ is a direct summand of a finite direct sum of grading shifts of $\b A^{S,P}$.
\end{proof}

For composable webs $w_1$ and $w_2$, Proposition~\ref{prop:composition of webs} gives a natural isomorphism
\begin{equation}\label{eq:platform composition of functors}
\F_{w_2}\F_{w_1}\cong\F_{w_2w_1}.
\end{equation}
A foam $F:w_0\to w_1$ of degree $t$ between $(\widehat R\text{-}\widehat S)$-webs induces a natural transformation $\F_{w_0}(-)\{t\}\to\F_{w_1}(-)$. On the summand of the bimodule indexed by $u\in B^{S,P}$ and $v\in B^{R,P}$ we glue the identity foams on $u$ and $\b v$ to $F$ and close up using the identity on the $\vert P\vert$ vertical intervals. These maps commute with the isomorphisms in \eqref{eq:platform composition of functors} by far-commutativity of the foams involved.

Let $w_{\pm r,S}$ be the web assigned to $E_{\pm r}1_S$ in \eqref{eq:Schur action}. For $1\leq r\leq n-1$, set $\beta_r:=\varepsilon_r-\varepsilon_{r+1}$, where $\varepsilon_1,\ldots,\varepsilon_n$ denote the standard basis vectors of $\Z^n$. Define
\[
\mathcal E_{\pm r}1_S:=\F_{w_{\pm r,S}}:\W^S\longrightarrow\W^{S\pm\beta_r},
\]
with the convention that the functor is zero if $S\pm\beta_r\notin\Lambda(n,d)_3$.

We recall some notation regarding categorified quantum algebras. 
We follow the conventions in
\cite[Sections 2.3.3 and 2.3.4]{MPT} and refer the reader there for details. Let $\cU(\sl_n)$ denote
the diagrammatic $2$-category from \cite{KL3} categorifying
the idempotented quantum group $\dot{\U}_q(\sl_n)$, let
$\cU(\gl_n)$ denote its $\gl_n$ analogue~\cite{MSVSchur}, and let $\Schur(n,d)$ be the $q$-Schur $2$-algebra, also introduced in \cite{MSVSchur} and realized there as a quotient of $\cU(\gl_n)$.

\begin{proposition}\label{prop:platform categorical action}
The functors $\mathcal E_{\pm r}1_S$ extend to a well-defined
graded functorial action of $\Schur(n,d)$ on $\W_\omega$.

\end{proposition}
\begin{proof}
Generating $2$-morphisms are assigned the same foams as in \cite[Definition 5.14]{MPT}. The case of the empty platform was established in \cite[Proposition 5.15]{MPT}. In the presence of a platform, all the checks remain local and away from the platform. The statement then follows from Lemma \ref{lem:usual sl3 relations} and Theorem \ref{thm:two functors agree}.

\end{proof}

Recall that $\omega=(3^i,2^{j-i},1^{k-j},0^{n-k})=\til P^*$ and $\widehat\omega=P^*$. In particular $B^{\omega,P}=\{h\}$, where $h$ is shown in \eqref{eq:highest weight web}.

\begin{lemma}\label{lem:platform highest weight object}
We have $\End^\bullet(P_{h})\cong\C$, and $\mathcal E_r P_{h}=0$ for each $1\leq r\leq n-1$.
\end{lemma}

\begin{proof}
For the first statement, observe $\End^\bullet(P_{h}) \cong \brak{\b{h}h}'_{\C} \cong \C$, where the second isomorphism follows from Lemma~\ref{lem:removing circle intersecting once} and Theorem~\ref{thm:two functors agree}. Lemma \ref{lem:platform projectives} and the proof of Lemma \ref{lem:highest weight vector} give the second statement.
\end{proof}

\begin{lemma}\label{lem:platform generation}
Every object of $\W_\omega$ is a direct summand of a finite direct sum of grading shifts of objects of the form
\begin{equation}\label{eq:platform lowering words}
\mathcal E_{-r_1}\cdots\mathcal E_{-r_\ell}P_{h}.
\end{equation}
Here we allow $\ell=0$.
\end{lemma}

\begin{proof}
Fix $S\in\Lambda(n,d)_3$. By \eqref{eq:platform regular module}, it suffices to consider $P_u$ for $u\in B^{S,P}$. By Proposition \ref{ref:prop decategorified representations agree}, $W_\omega\cong V_\omega$ with highest weight vector $h$. Since $V_\omega$ is generated by its highest weight vector under the action of the $E_{-r}$, $W^{S,P}$ is spanned by the elements
\begin{equation}\label{eq:platform lowering webs}
\phi(E_{-r_1}\cdots E_{-r_\ell}1_\omega)(h),\qquad
\sum_{a=1}^{\ell}\beta_{r_a}=\omega-S.
\end{equation}

Recall that $W^{S,P}$ is spanned by all webs with boundary $(\widehat{S},P)$, modulo $\SL(3)$ web relations \eqref{eq:sl3 web relations} and setting any convex web to zero. As discussed earlier, $B^{S,P}$ is a basis for $W^{S,P}$. Consequently, for at least one of the products in \eqref{eq:platform lowering webs} the coefficient of $u$ is nonzero.

Let $w$ be the composition of the webs in \eqref{eq:Schur action} corresponding to this product. We can simplify $wh$ using \eqref{eq:sl3 web relations} and discarding convex webs. Write the result as
\[
wh=\sum_{v\in B^{S,P}}\sum_{t\in\Z} c_{v,t}q^t v,
\]
where $c_{v,t}$ are nonnegative integers. By \eqref{eq:platform composition of functors} and \eqref{eq:platform action on a projective}, the object in \eqref{eq:platform lowering words} corresponding to the same product is isomorphic to $P_{wh}$. Applying the isomorphisms from the proof of Lemma~\ref{lem:platform projectives} in the same order in which  $wh$ was simplified results in an isomorphism 
\[
\mathcal E_{-r_1}\cdots\mathcal E_{-r_\ell}P_{h}
\cong \bigoplus_{v\in B^{S,P}}\bigoplus_{t\in\Z}
      \big(P_v\{t\}\big)^{\oplus c_{v,t}}.
\]
Since $c_{u,t}\neq 0$ for some $t$, this proves the lemma.
\end{proof}

Lemma~\ref{lem:w_h generates} can be compared to Lemma~\ref{lem:platform generation} above, where one considers both up and down functors $\mathcal{E}_{\pm}$ versus just $\mathcal{E}_-$ in the latter result. 

\vspace{0.07in}

We briefly recall the notation for cyclotomic KLR algebras from \cite[Section~2.3.5]{MPT}. Write $\omega=(\lambda_1,\ldots,\lambda_n)$ and set
\[
h_r:=\lambda_r-\lambda_{r+1}=\delta_{r,i}+\delta_{r,j}+\delta_{r,k}
\qquad (1\leq r\leq n-1).
\]
For $\nu=-\sum_{r=1}^{n-1}m_r\beta_r$, with $m_r\in\Z_{\geq 0}$, let $\operatorname{Seq}(\nu)$ be the set of sequences $\mathbf r=(r_1,\ldots,r_\ell)$ in which $r$ occurs $m_r$ times. We use downward oriented strands, so that $\mathbf r$ corresponds to the product $E_{-r_1}\cdots E_{-r_\ell}$.

Let $R^\nu$ be the KLR algebra of type $A_{n-1}$ over $\C$ for the weight $-\nu$, and let $e(\mathbf r)$ be the idempotent given by the identity diagram on $\mathbf r$. Following \cite[Definition~2.21]{MPT}, we impose the cyclotomic relation on the rightmost strand. For $\ell>0$, $R_\omega^\nu$ is the quotient of $R^\nu$ by the two-sided ideal generated by
\[
x_\ell^{h_{r_\ell}}e(\mathbf r),
\qquad \mathbf r\in\operatorname{Seq}(\nu),
\]
where $x_\ell$ denotes a dot on the last strand. If $h_{r_\ell}=0$, this sets the idempotent $e(\mathbf r)$ equal to zero. For the empty sequence we set $R_\omega^0=\C$. Note that only the differences $h_r$ enter in the definition, so the assumption $d=n$ in \cite[Definition~2.21]{MPT} is immaterial here. Let
\[
R_\omega:=\bigoplus_\nu R_\omega^\nu,\qquad
\mathcal V_\omega:=R_\omega\pmodgr.
\]
Recall that $\mathcal V_\omega$ is a  graded $2$-representation of categorified quantum $\mathfrak{sl}_n$ in which $R_\omega^\nu\pmodgr$ is the summand of weight $\omega+\nu$ \cite[Section~2.3.5]{MPT}. In particular, given 
\[S=(s_1,\ldots,s_n)\in\Lambda(n,d)_3,
\]
the corresponding summand is indexed by
\begin{equation}\label{eq:platform KLR content}
\nu_S:=S-\omega=-\sum_{r=1}^{n-1}m_r\beta_r,\qquad
m_r=\sum_{a=1}^r(\lambda_a-s_a).
\end{equation}
If some $m_r$ is negative, we set $R_\omega^{\nu_S}=0$.

Recall that $\cU(\sl_n)$ denotes categorified (idempotented) quantum $\sl_n$. A $2$-functor
\[\Psi_{n,d}:\cU(\sl_n)\to\Schur(n,d)
\]
was defined in
\cite[Definition~4.1]{MSVSchur}. We may pull back the action in Proposition \ref{prop:platform categorical action} along $\Psi_{n,d}$ to obtain a functorial action of $\cU(\sl_n)$ on $\W_\omega$.

\begin{theorem}\label{thm:platform 2-representation}
There is an equivalence of graded $2$-representations of categorified quantum $\sl_n$
\[
\Phi:\mathcal V_\omega\xrightarrow{\sim}\W_\omega
\]
taking the irreducible $R_\omega^0$-module to $P_{h}$.  
\end{theorem}

\begin{proof}
We apply Rouquier's result \cite{Rouquier} in the form stated in \cite[Proposition~2.23]{MPT}, as in the proof of \cite[Theorem~5.16]{MPT}. It says that for an integrable $\cU(\sl_n)$ 2-action on an additive, idempotent complete category, it suffices to exhibit a highest weight object $X$ of weight $\omega$ with $\End^\bullet(X)\cong\C$ such that the objects $Y X$, over $1$-morphisms $Y$ in $\mathcal U(\sl_n)$, generate the category under finite direct sums, grading shifts and direct summands.

The category $\W_\omega$ is additive and idempotent complete, since a graded direct summand of a finitely generated projective graded module is again such a module. Proposition~\ref{prop:platform categorical action} gives the integrable 2-action of the Schur 2-category on $\W_{\omega}$. Lemma~\ref{lem:platform highest weight object} shows that $P_{h}$ is a highest weight object with the required endomorphism algebra, and Lemma~\ref{lem:platform generation} verifies the remaining hypothesis. This gives the desired equivalence $\Phi$.
\end{proof}

\begin{corollary}\label{cor:platform Morita equivalence}
For each $S\in\Lambda(n,d)_3$, the platform algebra $\b A^{S,P}$ is graded Morita equivalent to the block $R_\omega^{\nu_S}$ of the cyclotomic KLR algebra of type $A_{n-1}$ and highest weight $\omega$, where $\nu_S$ is given by \eqref{eq:platform KLR content}.
\end{corollary}

\begin{proof}
Restricting $\Phi$ to the weight $S$ gives an equivalence
\[
\Phi_S:R_\omega^{\nu_S}\pmodgr\xrightarrow{\sim}\b A^{S,P}\pmodgr.
\]
Here the $\sl_n$-weight determines $S$ uniquely since the sum of its entries is fixed. If some $m_r$ in \eqref{eq:platform KLR content} is negative, there are no products in \eqref{eq:platform lowering webs} of weight $S$. Hence $B^{S,P}=\varnothing$ and both algebras are zero. We may therefore assume $m_r\geq 0$ for all $r$.

As in the proof of \cite[Proposition~5.18]{MPT}, we describe a projective generator giving the equivalence. Set
\[
\Theta_S:=\Phi_S(R_\omega^{\nu_S}).
\]
We use the normalization in which the lowering functors on $\mathcal V_\omega$ are given by induction with no grading shift. Since we impose the cyclotomic relation on the right, we add each new strand on the left. Thus applying $\mathcal E_{-r_1}\cdots\mathcal E_{-r_\ell}$ to $R_\omega^0$ gives the left ideal $R_\omega^{\nu_S}e(\mathbf r)$. Since $\Phi$ intertwines the actions, decomposing the regular module using the idempotents $e(\mathbf r)$ gives
\[
\Theta_S\cong\bigoplus_{\mathbf r\in\operatorname{Seq}(\nu_S)}
\mathcal E_{-r_1}\cdots\mathcal E_{-r_\ell}P_{h}.
\]
By Lemma~\ref{lem:platform generation}, every object of $\W^S$ is a direct summand of a finite direct sum of shifts of $\Theta_S$. In particular, this holds for the regular module $\b A^{S,P}$, so $\Theta_S$ is a graded projective generator. Since $\Phi_S$ is fully faithful and commutes with grading shifts,
\[
\End^\bullet_{\b A^{S,P}}(\Theta_S)
\cong \End^\bullet_{R_\omega^{\nu_S}}(R_\omega^{\nu_S})
\cong (R_\omega^{\nu_S})^{\mathrm{op}}.
\]
The opposite algebra occurs since endomorphisms of the regular left module are given by right multiplication. Thus $\Theta_S$ is a graded $(\b A^{S,P},R_\omega^{\nu_S})$-bimodule, and the functors
\[
\Theta_S\o_{R_\omega^{\nu_S}} - \qquad\text{and}\qquad
\Hom^\bullet_{\b A^{S,P}}(\Theta_S,-)
\]
give mutually inverse equivalences of the categories of graded left modules.
\end{proof}

\begin{remark}
When $i=j=k$ the platform is empty. Taking $n=d=3k$ recovers \cite[Proposition~5.18]{MPT}. More generally, the order of the entries of $P$ does not affect the conclusion of Corollary~\ref{cor:platform Morita equivalence} by Theorem \ref{thm:switching platform points}.
\end{remark}

\begin{remark}
The hypothesis $n\geq d$ can be weakened to $n>k$ in Corollary~\ref{cor:platform Morita equivalence}. Indeed, if $k<n<d$, append $d-n$ zeros to both $S$ and $\omega$. This does not change $\widehat S$ or $P$. Moreover, all the new multiplicities $m_n,\ldots,m_{d-1}$ in \eqref{eq:platform KLR content} are zero. Hence none of the new colors occur in the diagrams, and there is no change in the construction. 
\end{remark}

We conclude with some examples. 

\begin{example}
\label{ex:platform Morita equivalence}
Let $i=j=1$, $k=2$ and $n=d=4$, so that
\[
\omega=2\omega_1+\omega_2=(3,1,0,0),\qquad P=(2).
\]
This is the smallest value of $d$ for which the platform is nonempty.
Let $S=(1,3,0,0)$. Since $\widehat S=\widehat\omega=(1)$,
the set $B^{S,P}$ consists of a single arc $u$, whose double
is a circle intersecting $H_0$ once. Thus $\b A^{S,P}\cong\C$
in degree zero, as in the proof of
Lemma~\ref{lem:platform highest weight object}.

Since $\nu_S=-2\beta_1$, the only sequence contributing to
$\Theta_S$ is $(1,1)$. Starting with $h$ and gluing
the web for $E_{-1}$ in \eqref{eq:Schur action} twice,
we obtain
\[
\begin{tikzpicture}[decoration={
    markings,
    mark=at position .5 with {\arrow[scale=1.2]{stealth}}}
    ]

    \draw[very thick,red] (.26,0) -- (1.26,0);
    \draw[postaction={decorate}]
        (.76,0) arc (0:-180:.76 and .95);
    \node at (0,-1.77) {$(3,1,0,0)$};

    \node at (2.2,-.54) {$\xrightarrow{\ E_{-1}\ }$};

    \begin{scope}[shift={(4.25,0)}]
        \draw[very thick,red] (.26,0) -- (1.26,0);
        \draw[postaction={decorate}]
            (-1.04,0) .. controls (-1.04,-.35)
            and (-.85,-.53) .. (-.60,-.64);
        \draw[postaction={decorate}]
            (-.16,0) .. controls (-.16,-.35)
            and (-.35,-.53) .. (-.60,-.64);
        \draw[postaction={decorate}]
            (.76,0) .. controls (.76,-1.38)
            and (-.60,-1.38) .. (-.60,-.64);
        \node at (0,-1.77) {$(2,2,0,0)$};
    \end{scope}

    \node at (6.45,-.54) {$\xrightarrow{\ E_{-1}\ }$};

    \begin{scope}[shift={(8.5,0)}]
        \draw[very thick,red] (.26,0) -- (1.26,0);
        \draw[postaction={decorate}]
            (-.66,-.42) -- (-.66,0);
        \draw[postaction={decorate}]
            (-.66,-.42) .. controls (-1.15,-.59)
            and (-1.15,-.89) .. (-.66,-1.06);
        \draw[postaction={decorate}]
            (-.66,-.42) .. controls (-.17,-.59)
            and (-.17,-.89) .. (-.66,-1.06);
        \draw[postaction={decorate}]
            (.76,0) .. controls (.76,-1.52)
            and (-.66,-1.52) .. (-.66,-1.06);
        \node at (0,-1.77) {$(1,3,0,0)$};
    \end{scope}

\end{tikzpicture}
\]
Removing the bigon in the last web gives $u$.
Hence, by Lemma~\ref{lem:platform projectives},
\[
\Theta_S=\mathcal E_{-1}^2 P_{h}
\cong P_u\{-1\}\oplus P_u\{1\}.
\]
Since $P_u=\b A^{S,P}$, the proof of
Corollary~\ref{cor:platform Morita equivalence} gives
\[
R_\omega^{-2\beta_1}\cong
\End^\bullet_{\C}\big(\C\{-1\}\oplus\C\{1\}\big)^{\mathrm{op}}.
\]
Thus $\b A^{S,P}$ and $R_\omega^{-2\beta_1}$ have dimensions
$1$ and $4$, respectively. They are Morita equivalent but not isomorphic: one is the ground field, the other is the $2\times 2$ matrix algebra.

$R_\omega^{-2\beta_1}$ is the cyclotomic nilHecke algebra on two strands, with the cyclotomic relation $x_2^2=0$, and its isomorphism with $\operatorname{Mat}_2(\C)$ can be established directly. 
\end{example}

\begin{example}\label{ex:platform Morita 123}
Let $n=d=6$, $\omega=\omega_1+\omega_2+\omega_3=(3,2,1,0,0,0)$ and $P=(2,1)$. Consider the enhanced sign strings
\[
T=(3,1,1,1,0,0),\qquad S=(3,1,1,0,1,0).
\]
Since $\widehat T=\widehat S=(1,1,1)$, we have the same platform algebra $A:=\b A^{T,P}=\b A^{S,P}$. The adjoint representation of $\SL(3)$ occurs twice in $V^{\o 3}$, so \eqref{eq:cardinality of B} implies that $B^{T,P}=B^{S,P}$ consists of the two webs $u$ and $v$ below. We also depict the highest weight web $h$.
\[
\begin{tikzpicture}[scale=.81,decoration={markings,mark=at position .5 with {\arrow[scale=1.15]{stealth}}}]
    \draw[very thick,red] (0,0) -- (2,0);
    \draw[postaction={decorate}] (.5,0) arc (0:-180:.5 and .5);
    \draw[postaction={decorate}] (-1.5,0) arc (180:360:1.5 and 1.5);
    \node at (0,-2.48) {$h$};
    \begin{scope}[shift={(5.6,0)}]
        \draw[very thick,red] (0,0) -- (2,0);
        \draw[postaction={decorate}] (-2.5,-1.24) -- (-2.5,0);
        \draw[postaction={decorate}] (-2.5,-1.24) -- (-1,-1.24);
        \draw[postaction={decorate}] (-2.5,-1.24) .. controls (-2.5,-2.54) and (1.5,-2.64) .. (1.5,0);
        \draw[postaction={decorate}] (-1,-.55) .. controls (-1.35,-.43) and (-1.5,-.34) .. (-1.5,0);
        \draw[postaction={decorate}] (-1,-.55) .. controls (-.65,-.43) and (-.5,-.34) .. (-.5,0);
        \draw[postaction={decorate}] (-1,-.55) -- (-1,-1.24);
        \draw[postaction={decorate}] (.5,0) .. controls (.5,-.87) and (-.05,-1.24) .. (-1,-1.24);
        \node at (-.5,-2.48) {$u$};
    \end{scope}
    \begin{scope}[shift={(11.2,0)}]
        \draw[very thick,red] (0,0) -- (2,0);
        \draw[postaction={decorate}] (-2,-.62) .. controls (-2.35,-.47) and (-2.5,-.32) .. (-2.5,0);
        \draw[postaction={decorate}] (-2,-.62) .. controls (-1.65,-.47) and (-1.5,-.32) .. (-1.5,0);
        \draw[postaction={decorate}] (-2,-.62) .. controls (-2,-2.54) and (1.5,-2.54) .. (1.5,0);
        \draw[postaction={decorate}] (.5,0) arc (0:-180:.5 and .5);
        \node at (-.5,-2.48) {$v$};
    \end{scope}
\end{tikzpicture}
\]
To simplify $\b u u$,  we remove a bigon and then convert a square into two parallel lines. In $\b v v$ we remove a bigon, and in each of $\b u v$ and $\b v u$  simplify a square. In each square simplification one summand vanishes by Lemma~\ref{lem:U or Y}. In all four cases we are left with two nested circles, each intersecting $H_0$ once. Taking into account the shift $d_S=1$, we obtain the graded Cartan matrix
\[
C:=\big(\dim_q(1_a A1_b)\big)_{a,b\in\{u,v\}}
=\begin{pmatrix}1+q^2&q\\ q&1+q^2\end{pmatrix}.
\]
In particular, $\dim_q A=2+2q+2q^2$.

Set $X=P_{h}$. Since $\nu_T=-\beta_2-\beta_3$, there are two summands in $\Theta_T$. Gluing the webs in \eqref{eq:Schur action} atop $h$ gives
\[
\mathcal E_{-3}\mathcal E_{-2}X\cong P_u,\qquad
\mathcal E_{-2}\mathcal E_{-3}X\cong P_v.
\]
Thus $\Theta_T\cong P_u\oplus P_v=A$, so $R_\omega^{\nu_T}\cong A$ by the proof of Corollary~\ref{cor:platform Morita equivalence}, and in weight $T$ the platform web algebra and the KLR algebra are isomorphic. 

Note that $A$ is the path algebra of the quiver $u\rightleftarrows v$ modulo all paths of length three, graded by path length (the zigzag algebra on two vertices).

Now $\nu_S=-\beta_2-\beta_3-\beta_4$. The fourth entry of $\omega$ is zero, so $\mathcal E_{-4}$ must act after $\mathcal E_{-3}$. Its web simply moves the point in the fourth position to the fifth. The only sequences contributing to $\Theta_S$ are therefore
\[
(4,3,2),\qquad (4,2,3),\qquad (2,4,3).
\]
The first gives $u$ and the last two both give $v$, since $\mathcal E_{-2}$ and $\mathcal E_{-4}$ commute. Writing $R=R_\omega^{\nu_S}$ and using $R\cong\End^\bullet_A(\Theta_S)^{\mathrm{op}}$, we obtain
\[
\Theta_S\cong P_u\oplus P_v^{\oplus 2},\qquad
\dim_q R=\begin{pmatrix}1&2\end{pmatrix}C\begin{pmatrix}1\\2\end{pmatrix}
=5+4q+5q^2.
\]
This gives another example of matching blocks of $\SL(3)$ platform algebras and level $3$ KLR algebras that are Morita equivalent but not isomorphic as algebras, with the KLR algebra strictly bigger than the corresponding web algebra (which is basic in this example). 
\end{example}

\bibliographystyle{amsalpha}
\bibliography{main}

\end{document}

%% file: commands.tex
\usepackage[margin=1in,marginparwidth=.7in]{geometry}

\usepackage[dvipsnames]{xcolor}
\usepackage{bbm}
\usepackage{tikz}
\usetikzlibrary{arrows}
\usetikzlibrary{shapes.geometric}
\usepackage{tikz-cd}
\usepackage{pgffor}
\usepackage{amssymb,amsmath,amsfonts,mathrsfs,amsthm}
\usepackage{enumitem}
\usepackage{adjustbox}
\usepackage{hyperref}
\usepackage{relsize}
\usepackage{graphicx}
\usepackage[font={small}]{caption}
\usepackage{float}
\usepackage[labelformat=simple]{subcaption}

\usepackage{changepage}
\usepackage[toc]{appendix}
\usepackage{pgfplots}
\pgfplotsset{compat=1.7}
\usepackage{adjustbox}
\usepackage{varwidth}
\usepackage{chngcntr}
\usepackage{standalone}
\usepackage{tcolorbox}
\usepackage{mathtools}
\usepackage{rotating}
\usepackage{makecell}
\usepackage{stmaryrd}
\usepackage{wasysym}  
\usepackage[normalem]{ulem}
\usepackage{tikz}
\usetikzlibrary{knots}
\usetikzlibrary{arrows,decorations.markings}

\usepackage{subfiles}
\graphicspath{{images/}}

\definecolor{lightgray}{rgb}{.85,.85,.85}

\newtheorem{theorem}{Theorem}[section]
\newtheorem{lemma}[theorem]{Lemma}
\newtheorem{proposition}[theorem]{Proposition}
\newtheorem{corollary}[theorem]{Corollary}

\theoremstyle{remark}
\newtheorem{example}[theorem]{Example}

\theoremstyle{remark}
\newtheorem{remark}[theorem]{Remark}

\theoremstyle{definition}
\newtheorem{definition}[theorem]{Definition}

\theoremstyle{remark}
\newtheorem{rmk/}{Remark}

\usetikzlibrary{arrows.meta,calc,decorations.markings,math,arrows.meta}

\newcommand{\R}{\mathbb{R}}
\newcommand{\Q}{\mathbb{Q}}
\newcommand{\Z}{\mathbb{Z}}
\newcommand{\C}{\mathbb{C}}

\newcommand{\Hom}{\operatorname{Hom}}
\newcommand{\End}{\operatorname{End}}
\newcommand{\id}{\operatorname{id}}
\newcommand{\col}{\operatorname{col}}

\newcommand{\F}{\mathcal{F}}

\newcommand{\rar}[1]{\xrightarrow{#1}}

\renewcommand{\b}[1]{\overline{#1}}
\newcommand{\til}[1]{\widetilde{#1}}
\renewcommand{\o}{\otimes}
\newcommand{\gmod}{{\text -}\operatorname{gmod}}

\newcommand{\brak}[1]{\ensuremath{\left\langle #1\right\rangle}}
\newcommand{\Fr}{\operatorname{Fr}}
\newcommand{\plane}{H}

\newcommand{\adm}{\operatorname{adm}}
\newcommand{\Hfoam}
{\operatorname{\mathbf{HFoam}}}
\newcommand{\Hcob}
{\operatorname{\mathbf{HCob}}}
\newcommand{\Web}
{\operatorname{\mathbf{Web}}}
\newcommand{\Tan}
{\operatorname{\mathbf{Tan}}}
\newcommand{\gBimod}{\operatorname{\mathbf{gBimod}}}
\newcommand{\cut}{\mathsf{cut}}
\newcommand{\grank}{\mathsf{grank}}
\newcommand{\comp}{\operatorname{comp}}
\newcommand{\SL}{\mathsf{SL}}
\newcommand{\gl}{\mathfrak{gl}}
\renewcommand{\sl}{\mathfrak{sl}}

\newcommand*\circled[1]{\tikz[baseline=(char.base)]{
            \node[shape=circle,draw,inner sep=1pt] (char) {$\mathsmaller{{#1}}$};}} 

\newcommand{\Uface}{\mathbb{U}}
\newcommand{\Yface}{\mathbb{Y}}
\newcommand{\Hface}{\mathbb{H}}

\newcommand{\U}{\mathbf{U}}
\newcommand{\cU}{\mathcal{U}}

\newcommand{\W}{\mathcal{W}}

\newcommand{\pmodgr}{\text{-}\operatorname{pMod}_{gr}}

\newcommand{\Schur}{\mathcal{S}}